\documentclass[leqno,11pt]{amsart}

\usepackage[letterpaper,margin=1in]{geometry}
\usepackage{arydshln}
\usepackage[all]{xy} 
\usepackage{amsmath, amssymb, amsfonts, latexsym, mdwlist, amsthm, amscd,mathabx,braket}
\usepackage{subfig}
\usepackage{graphicx}
\usepackage{wrapfig}
\usepackage{etex}
\usepackage{tikz-cd}
\usepackage[colorlinks=true, citecolor=blue, urlcolor=blue, linkcolor=blue, pagebackref]{hyperref}

\usepackage{tikz}
\usetikzlibrary{calc,trees,positioning,arrows,chains,shapes.geometric,%
    decorations.pathreplacing,decorations.pathmorphing,shapes,%
    matrix,shapes.symbols}

\tikzset{
>=stealth',
  punktchain/.style={
    rectangle,
    rounded corners,
    draw=black, thick,
    minimum height=3em,
    text centered,
    on chain},
  line/.style={draw, thick, <-},
  eLement/.style={
    tape,
    top color=white,
    bottom color=blue!50!black!60!,
    minimum width=8em,
    draw=blue!40!black!90, very thick,
    text width=10em,
    minimum height=3.5em,
    text centered,
    on chain},
  every join/.style={->, thick,shorten >=1pt},
  decoration={brace},
  tuborg/.style={decorate},
  tubnode/.style={midway, right=2pt},
}

\usepackage{paralist}
\usepackage{enumitem} 
\usepackage{dsfont}
\setdefaultenum{(1)}{(a)}{(i)}{}
\setlist[enumerate,1]{label={\upshape(\arabic*)}}
\setlist[enumerate,2]{label={\upshape(\alph*)},ref=\theenumi\upshape(\alph*)}
\setlist[enumerate,3]{label={\upshape(\roman*)},ref=\theenumi\theenumii\upshape(\roman*)}
\usepackage[capitalize]{cleveref}
\crefname{Prop}{Proposition}{Propositions}
\crefname{Thm}{Theorem}{Theorems}
\crefname{Lem}{Lemma}{Lemmas}
\crefname{enumi}{Case}{Cases}

\def\P{\ensuremath{\mathbb{P}}}

\def\deg{\mathop{\mathrm{deg}}}

\def\dim{\mathop{\mathrm{dim}}\nolimits}

\def\Hom{\mathop{\mathrm{Hom}}\nolimits}

\def\min{\mathop{\mathrm{min}}\nolimits}

\def\Tr{\mathop{\mathrm{Tr}}\nolimits}

\def\MG13{\ensuremath{{\mathcal M}_{\Gamma_1(3)}}}
\def\tildeMG13{\ensuremath{\widetilde{\mathcal M}_{\Gamma_1(3)}}}

\newcommand\TFILTB[3]{%
\xymatrix@=1pc{
{0 = {#1}_0} \ar[rr]&&
{{#1}_1} \ar[rr]\ar[ld] &&
{{#1}_2} \ar[r]\ar[ld] &
{\cdots} \ar[r] & { {#1}_{#3-1}} \ar[rr] &&
{{#1}_{#3} = {#1}} \ar[ld]
\\
& *{{#2}_1} \ar@{.>}[ul] &&
{{#2}_2} \ar@{.>}[ul] & &&&
{{#2}_{{#3}}} \ar@{.>}[ul]
}}

\makeatletter
\newtheorem*{rep@theorem}{\rep@title}
\newcommand{\newreptheorem}[2]{%
\newenvironment{rep#1}[1]{%
 \def\rep@title{#2 \ref{##1}}%
 \begin{rep@theorem}}%
 {\end{rep@theorem}}}
\makeatother

\newtheorem{Thm}{Theorem}[section]
\newreptheorem{Thm}{Theorem}
\newtheorem{Prop}[Thm]{Proposition}

\newtheorem{Lem}[Thm]{Lemma}

\newtheorem{Cor}[Thm]{Corollary}
\newreptheorem{Cor}{Corollary}
\newtheorem{Con}[Thm]{Conjecture}
\newreptheorem{Con}{Conjecture}

\newtheorem*{theorem*}{Theorem}
\newtheorem*{lemma*}{Lemma}
\newtheorem*{proposition*}{Proposition}
\newtheorem*{conjecture*}{Conjecture}
\newtheorem*{corollary*}{Corollary}
\newtheorem*{problem*}{Problem}

\newtheorem{Thm-int}{Theorem}

\theoremstyle{definition}
\newtheorem{Def-s}[Thm]{Definition}
\newtheorem{Def}[Thm]{Definition}
\newtheorem{Rem}[Thm]{Remark}

\newtheorem{Ex}[Thm]{Example}

\def\P{\ensuremath{\mathbb{P}}}

\newcommand{\ignore}[1]{}
\begin{document}

\title[Richardson varieties and Cycle Stability]{Flexibility of Richardson varieties and cycle-theoretic stability conditions in the Chow group}
\author{Yuxiang Liu ${}^{1}$, Artan Sheshmani${}^{1,2,3}$ and  Shing-Tung Yau$^{2,4}$}

\address{${}^1$ Beijing Institute of Mathematical Sciences and Applications, No. 544, Hefangkou Village, Huaibei Town, Huairou District, Beijing 101408}

\address{${}^2$  Massachusetts Institute of Technology, IAiFi Institute, 77 Massachusetts Ave, 26-555. Cambridge, MA 02139, artan@mit.edu}

\address{${}^3$ National Research University Higher School of Economics, Russian Federation, Laboratory of Mirror Symmetry, NRU HSE, 6 Usacheva str.,Moscow, Russia, 119048}
\address{${}^4$ Yau Mathematical Sciences Center, Tsinghua University, Haidian District, Beijing, China}


\begin{abstract}
Let $G(k,n)$ denote the Grassmannian of $k$-planes in $\mathbb C^n$.
We study the rigidity of Richardson classes in Grassmannians. We prove that every
Richardson class with at least two distinct Schubert terms is non-rigid
in $G(2,n)$, $G(3,n)$, and $G(4,n)$ with $n\leq12$. The same conclusion holds in arbitrary Grassmannians $G(k,n)$ for products with a special factor and for products of two classes each indexed by a partition with at
most two nonzero parts. We construct non-Richardson representatives explicitly in such cases, and many of them are not even projected Richardson varieties. We conjecture that every
Richardson class with at least two distinct Schubert terms is non-rigid
in arbitrary $G(k,n)$. We also propose a weaker notion of rigidity
by allowing three-point curve neighborhoods of arbitrary nonnegative
degree with Schubert inputs defined by pairwise opposite flags.
In this sense there are non-trivial Richardson classes that are rigid.
\end{abstract}

\maketitle
\tableofcontents

\section{Introduction}

Schubert varieties form a distinguished family of subvarieties of a
rational homogeneous space, and their classes form an additive basis
of its Chow group. The rigidity problem asks how much of a Schubert
variety is determined by its class. A Schubert class is called \emph{rigid} if every irreducible
representative of the class is a Schubert variety. The rigid Schubert
classes in ordinary Grassmannians were classified by Coskun
\cite{nrCoskunRigid}. Rigidity has also been studied in orthogonal
Grassmannians and partial flag varieties \cite{Coskun2014RigidityOS,YL3}.
If every effective cycle representing a positive multiple of the class
is a sum of Schubert varieties of that class, then the class is called
\emph{Schur rigid}, or \emph{multi-rigid}.
This stronger condition has been classified in cominuscule homogeneous
spaces \cite{nrRoblesThe,nrRoblesFlex}.

In this paper, we ask the analogous question for Richardson classes in Grassmannians. Let $V$ be a complex vector space of dimension $n$, and write $G(k,n)$ for its Grassmannian of $k$-planes. Let $\lambda,\mu$ denote partitions indexing Schubert varieties in $G(k,n)$. Write $\Sigma_\lambda(F_\bullet)$ for the Schubert variety of type $\lambda$ with respect to a complete flag $F_\bullet$ and $\sigma_\lambda$ for its cohomology class. We give the incidence definition in Section~\ref{sec-prelim}. A Richardson variety is a nonempty intersection of two Schubert varieties defined by a transverse pair of complete flags $(F_\bullet,G_\bullet)$ in $V$:
$$R_{\lambda}^{\mu}(F_\bullet,G_\bullet)
 :=\Sigma_{\lambda}(F_\bullet)\cap\Sigma_{\mu}(G_\bullet)
 \subset G(k,n).$$
We write $[X]$ for the cohomology class of a subvariety $X$.
The variety $R_\lambda^\mu$ is irreducible with class
$r_\lambda^\mu:=[R_\lambda^\mu]=\sigma_\lambda\sigma_\mu$.
We call this product a Richardson class. 

Buch, Chaput, and Perrin proved that a torus-stable Richardson variety
in a flag variety is determined among torus-stable subvarieties by
its equivariant cohomology class
\cite[Theorem~6.3]{BuchChaputPerrinEquivariantRigidity}. We work instead
with ordinary cohomology classes, and we do not impose torus invariance on
the representative. We call a Richardson class \emph{rigid} if every
irreducible representative is a Richardson variety for
some pair of opposite flags.

We call the expression of a class in the Schubert basis its
\emph{Schubert expansion}. A special Schubert class is a class whose
partition has a single positive part.
If the Schubert expansion of a Richardson class has a single
nonzero term, that term has coefficient one, and the Richardson
variety itself is Schubert for a suitable flag. This follows from the
description by a complementary skew diagram and the straight or
rotated-straight criterion for a skew Schur function to be a Schur
function \cite[Theorem~2.1]{nrVanWilligenburg}. In this case Richardson
rigidity reduces to Schubert rigidity. We conjecture that there are
no further rigid Richardson classes.

\begin{Con}\label{nr:multiterm-conjecture}
Every Richardson class in $G(k,n)$ whose Schubert expansion has at
least two nonzero terms is non-rigid.
\end{Con}

\begin{Thm}
Assume $r_{\lambda}^{\mu}=\sigma_{\lambda}\sigma_{\mu}$ is a Richardson class in $G(k,n)$ with at least two distinct Schubert terms. It is not rigid if one of the following holds:
\begin{enumerate}
\item $k=2$ or $n-k=2$;
\item $k=3$ or $n-k=3$;
\item $k=4$ and $n\leq 12$;
\item Either $\sigma_{\lambda}$ or $\sigma_{\mu}$ is a special Schubert class;
\item Both $\lambda$ and $\mu$ have at most two positive parts.
\end{enumerate} 
\end{Thm}

The five cases are treated, respectively, in
Theorems~\ref{thm:multiterm-richardson-nonrigid},
\ref{nr:rank-three}, \ref{nr:rank-four-finite}, \ref{nr:pieri},
and~\ref{nr:two-row-products}. In rank two, the stronger conclusion
follows by combining the reduction to two special classes with
Theorem~\ref{nr:pieri} and Lemma~\ref{nr:transfers}. Grassmannian duality
gives the corresponding corank statements and exchanges single-row
and single-column factors. We also obtain nonprojected representatives
when one factor is a rectangle whose length is at least the length of
the other factor (Theorem~\ref{nr:tall-rectangle}).
In $G(4,13)$, the constructions in this paper prove non-rigidity for
$12{,}035$ of the $12{,}038$ distinct Richardson classes with at least
two terms (Remark~\ref{nr:rank-four-width-nine}).

We also consider a weaker notion of rigidity in
Section~\ref{sec:quantum-applications}. A class is curve-neighborhood
rigid if every integral representative is a three-point curve
neighborhood of some degree $d\geq0$, defined by Schubert varieties
with pairwise opposite flags. Since degree zero recovers Richardson
varieties, usual Richardson rigidity implies curve-neighborhood
rigidity. The converse fails: the class $\sigma_1\sigma_2$ in $G(2,5)$
is curve-neighborhood rigid although it is not Richardson-rigid
(Theorem~\ref{pw:positive}). On the other hand, the class $\sigma_1^2$
in $G(3,7)$ has representatives that are not three-point curve
neighborhoods in any degree (Theorem~\ref{pw:negative}).

\subsection*{Organization of the paper}
Section~\ref{sec-prelim} fixes notation and discusses decompositions of
Richardson classes. Section~\ref{sec:lines} treats the rank-two
Grassmannian. Section~\ref{sec:nr-general} studies non-transverse intersections
and gives constructions in arbitrary rank. Sections~\ref{nr:rank-three-section}
and~\ref{nr:rank-four-section} treat ranks three and four, respectively.
Section~\ref{sec:quantum-applications} relaxes Richardson rigidity by
allowing three-point curve neighborhoods of arbitrary degree.

\section{Preliminaries}\label{sec-prelim}
In this section, we review the basic facts and introduce our notation
for Schubert and Richardson varieties on Grassmannians.

\subsection{Grassmannians}

We begin with the basic geometry of the Grassmannian and the
incidence conditions that define its Schubert varieties.

Fix a complex vector space $V$ of dimension $n$.
The Grassmannian $G(k,V)=G(k,n)$ parametrizes $k$-dimensional vector
subspaces of $V$. It is smooth and irreducible of dimension $k(n-k)$.
We call $k$ the rank and $m=n-k$ the width, or corank, of $G(k,n)$.
We use $\Lambda$ for a point of a Grassmannian, with indices or primes
when several planes are considered. For a fixed incidence subspace,
an index on $F_i$ gives its dimension; we use $H$ for a subspace
specified by codimension or as a complement. A prime or a superscript
distinguishes subspaces from different choices or flags. We generally
use $X,Y,Z$ for representatives of classes.
For any algebraic variety $Y$, write $A_r(Y)$ for the group of
$r$-dimensional algebraic cycles modulo rational equivalence,
$A_*(Y)=\bigoplus_r A_r(Y)$, and, when $Y$ is smooth, $A^i(Y)$
for the codimension-$i$ group in the intersection ring $A^*(Y)$.
For a vector space $W$, $\mathbb P(W)=G(1,W)$ parametrizes the one-dimensional subspaces of $W$, viewed as points of $\mathbb P(W)$.
We reserve the term \emph{line} for a projective linear subspace of
dimension one. A line in a Grassmannian under the Pl\"ucker embedding
is called a \emph{Pl\"ucker line}.

The \emph{tautological bundle} $\mathcal S$ on $G(k,V)$ is the
rank-$k$ subbundle of $V\otimes\mathcal O_{G(k,V)}$ with fiber
$\Lambda$ at a point $\Lambda\in G(k,V)$. The \emph{Pl\"ucker embedding}
sends $\Lambda$ to the point corresponding to $\bigwedge^k\Lambda$ in
$\mathbb P(\bigwedge^k V)$. The pullback of the hyperplane line bundle
under this embedding is the \emph{Pl\"ucker line bundle}
$\mathcal O_{G(k,V)}(1)=\det\mathcal S^*$. Its first Chern class is
$\sigma_1$, the one-row Schubert class defined below.
For vectors $v_1,\ldots,v_j$, write $\langle v_1,\ldots,v_j\rangle$
for their linear span. We use $e_1,\ldots,e_n$ for a fixed basis of $V$ and
use $u_i$ and $v_i$ for other vectors. We write $\delta_{ij}$ for $1$ if $i=j$ and $0$
otherwise. We use $U^\perp$ for the annihilator of a subspace
$U\subset W$ in $W^*$. For a scheme $Y$, $Y_{\rm red}$ denotes its
underlying reduced scheme. We write $\mathrm{GL}(W)$ for the group
of linear automorphisms of $W$; a maximal torus is the group of
invertible diagonal matrices in some basis of $W$.

\begin{Def}
A \emph{partition} $\lambda$ is a finite weakly decreasing sequence of
nonnegative integers, called its \emph{parts}. We identify sequences
that differ only by trailing zeros. The length $\ell(\lambda)$ of $\lambda$ is
the number of positive parts, and the size is
$|\lambda|=\sum_i\lambda_i$. We use $(r^l)$ for the partition with
$l$ parts equal to $r$. The partition with no positive parts is the
empty partition. For example, we write $(1,\ldots,1)$ as $1^k$ when
there are $k$ parts, and write $(\lambda_1,\ldots,\lambda_l,0,\ldots,0)$ as
$(\lambda_1,\ldots,\lambda_l)$ when $\lambda$ has length $l$.
A partition is \emph{strict} if its positive parts are strictly
decreasing. We call $(c^l)$ with $c,l>0$ a \emph{rectangle} of
width $c$ and length $l$. A \emph{constant block} is a maximal
consecutive sequence of equal positive parts. The block containing
the last positive part is the \emph{terminal constant block}.

The \emph{Young diagram} of $\lambda$ is the set of boxes
$\{(i,j):1\leq j\leq\lambda_i\}$, with rows numbered from top to
bottom and columns from left to right. Thus the $i$th row has
$\lambda_i$ boxes, starting at column one. We write
$\mu\subseteq\lambda$ if the diagram of $\mu$ is contained in that
of $\lambda$, or equivalently if $\mu_i\leq\lambda_i$ for all $i$.
The \emph{skew diagram} $\lambda/\mu$ is obtained by deleting the
boxes of $\mu$ from those of $\lambda$. A straight diagram is one
with $\mu$ empty.
\end{Def}

For example, the Young diagram of $(3,2)$ and the skew diagram
$(3,2)/(1)$ are
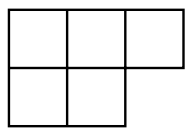
\[
 \begin{tikzpicture}[x=1em,y=1em,baseline={([yshift=-.5ex]current bounding box.center)},line width=.45pt]
   \draw (0,0)--(2,0)--(2,1)--(3,1)--(3,2)--(0,2)--cycle
         (0,1)--(2,1) (1,0)--(1,2) (2,1)--(2,2);
 \end{tikzpicture}
 \qquad\text{and}\qquad
 

\begin{tikzpicture}[x=1em,y=1em,baseline={([yshift=-.5ex]current bounding box.center)},line width=.45pt]
   \draw (0,0)--(2,0)--(2,1)--(3,1)--(3,2)--(1,2)--(1,1)--(0,1)--cycle
         (1,1)--(2,1) (1,0)--(1,1) (2,1)--(2,2);
 \end{tikzpicture},
\]
respectively. A Schubert index in $G(k,n)$ is a partition
$\lambda$ fitting in the $k\times m$ rectangle. Padding with zeros, we
write it as $\lambda=(\lambda_1,\dots,\lambda_k)$ with
\[
 m\geq \lambda_1\geq\cdots\geq \lambda_k\geq 0.
\]
\begin{Def}
A \emph{complete flag} in $V$ is a chain
$F_\bullet:0=F_0\subset F_1\subset\cdots\subset F_n=V$
with $\dim F_i=i$. For a Schubert index $\lambda$, let
$a=(a_1,\ldots,a_k)$ be its increasing sequence, given by
$a_i=m+i-\lambda_i$. Its entries are called the \emph{pivots} of
$\lambda$. For a second partition $\mu$, we write
$b=(b_1,\ldots,b_k)$, with $b_i=m+i-\mu_i$.
Given a complete flag, we define the \emph{Schubert variety} by
\[
 \Sigma_\lambda(F_\bullet)
 =\{\Lambda\in G(k,n):\dim(\Lambda\cap F_{a_i})\geq i,\ 1\leq i\leq k\}.
\]
The variety has complex codimension $|\lambda|$. Its cohomology class,
denoted by $\sigma_\lambda$, lies in $H^{2|\lambda|}(G(k,n),\mathbb Z)$ and is
independent of the choice of $F_\bullet$. We write $\sigma_r$ for
the class indexed by the one-part partition $(r)$. The empty partition gives the class
$1$ of the entire Grassmannian.
The Schubert classes form a basis both for integral even cohomology
and for the ring of algebraic cycles modulo rational equivalence.
The cycle class map identifies these rings. We write $[X]$ for the
class of a subvariety $X$ (the Poincar\'e dual of its fundamental
homology class) and use rational equivalence when working with cycles.
A subvariety $X$ \emph{represents} a class $\gamma$ if $[X]=\gamma$.

The \emph{Schubert cell} $\Sigma_\lambda(F_\bullet)^\circ$ is the
locus where $\dim(\Lambda\cap F_j)$ equals the number of entries of
$a$ at most $j$
for every $j$.
If $\lambda_i=\lambda_{i+1}$ for $i<k$, the two pivots differ by one,
so the condition at row $i+1$ implies the one at row $i$.
The conditions in rows with $\lambda_i=0$ hold automatically by
dimension count. Thus it suffices to impose the conditions in rows
with $\lambda_i>\lambda_{i+1}$, with $\lambda_{k+1}=0$. We call
these the \emph{essential conditions} and the corresponding flag
subspaces the \emph{essential flag steps}.
\end{Def}

\begin{Def}\label{transverse flag}
We call a pair of complete flags $(F_\bullet,F_\bullet')$
\emph{opposite}, or \emph{transverse}, if it satisfies any of the
following equivalent conditions:
\begin{enumerate}
    \item $F_i\cap F'_{n-i}=0$ for all $i$;
    \item $\dim(F_i\cap F'_j)=\max(0,i+j-n)$ for all $i,j$;
    \item There exists a basis $e_1,...,e_n$ for $V$ in terms of which
    $$F_i=\text{span}(e_1,...,e_i)\text{ and }F'_j=\text{span}(e_{n+1-j},...,e_n).$$
\end{enumerate}
\end{Def}
The transverse pairs form a dense open subset of the space of pairs
of flags. By Kleiman's Transversality Theorem, two Schubert varieties
defined with respect to a transverse pair intersect generically
transversely.
\begin{Def}
Let $\lambda,\mu$ be Schubert indices such that $\sigma_\lambda\cdot\sigma_\mu\neq0$.
Given a transverse pair $(F_\bullet,F'_\bullet)$, we define the
Richardson variety by
    $$R_\lambda^\mu(F_\bullet, F'_\bullet):=\Sigma_\lambda(F_\bullet)\cap\Sigma_\mu(F_\bullet').$$
\end{Def}
A nonempty Richardson variety is irreducible
of codimension $|\lambda|+|\mu|$ and has rational singularities. 

We call $r_\lambda^\mu:=[R_\lambda^\mu]=\sigma_\lambda\cdot\sigma_\mu$ a Richardson class.
The class does not depend on the choice of opposite flags. If the
intersection is empty, the product is zero. We consider rigidity only
for nonzero classes.

For any pair of flags, the intersection of Schubert varieties of types
$\lambda$ and $\mu$ has \emph{expected codimension} $|\lambda|+|\mu|$.
We call the intersection \emph{proper} if every irreducible component
has this codimension.

\subsection{Schur functions and Schubert products}

We now describe how to multiply Schubert classes. We first recall
Schur and skew Schur functions, and then use the Littlewood--Richardson
rule to expand a product in the Schubert basis.

\begin{Def}
A \emph{semistandard tableau} of shape $\lambda/\mu$ is a filling
of the boxes of this skew diagram with positive integers, weakly
increasing from left to right along rows and strictly increasing from
top to bottom down columns. For such a tableau $T$, its \emph{content} is the sequence
$\alpha(T)=(\alpha_1(T),\alpha_2(T),\ldots)$, where $\alpha_i(T)$
is the number of entries equal to $i$.

The \emph{skew Schur function} is the generating function
\[
 s_{\lambda/\mu}(x_1,x_2,\ldots)
   =\sum_T \prod_{i\geq 1} x_i^{\alpha_i(T)},
\]
where the sum is over all semistandard tableaux of shape
$\lambda/\mu$. For a straight diagram we write $s_\lambda$ and
call it the \emph{Schur function} of $\lambda$. The empty diagram
gives the function $1$. Setting $x_i=0$ for $i>N$ restricts the
sum to tableaux with entries at most $N$ and gives the corresponding
Schur or skew Schur polynomial in $N$ variables.
\end{Def}

These functions are symmetric, and the straight Schur functions
form a basis of the ring of symmetric functions. The term
\emph{function} refers to the compatible family of polynomials in
finitely many variables. In $N$ variables, the Schur polynomials of
length at most $N$ form a basis, and those of greater length vanish.

We write $s_\lambda(\mathcal S^*)$ for the Schur polynomial in the
Chern roots of $\mathcal S^*$. Its value is the Schubert class
$\sigma_\lambda$ on $G(k,V)$.

\begin{Def}
Read a tableau from right to left in each row, starting with the
top row. This gives its \emph{reading word}. It is a \emph{lattice
word} if in every initial segment and for every $i\geq 1$ there are
at least as many $i$'s as $(i+1)$'s. A \emph{Littlewood--Richardson
tableau} is a semistandard tableau with a lattice reading word.
Its content is a partition.
\end{Def}

For partitions $\lambda,\mu,\nu$, define the
\emph{Littlewood--Richardson coefficient} $c_{\mu,\nu}^{\lambda}$
to be the number of Littlewood--Richardson tableaux of shape
$\lambda/\mu$ and content $\nu$, or zero if $\mu\not\subseteq\lambda$.

\begin{Thm}[Littlewood--Richardson rule, {\cite{nrFultonYT}}]\label{nr:lr}
With these coefficients one has
\[
 s_{\lambda/\mu}=\sum_\nu c_{\mu,\nu}^{\lambda}s_\nu,
 \qquad
 s_\mu s_\nu=\sum_\lambda c_{\mu,\nu}^{\lambda}s_\lambda.
\]
The product of Schubert classes in $G(k,n)$ is given by the same
coefficients, keeping only the output partitions that fit in the
$k\times m$ rectangle:
\[
 \sigma_\mu\sigma_\nu
 =\sum_{\lambda\subseteq(m^k)} c_{\mu,\nu}^{\lambda}\sigma_\lambda .
\]
We call this last expression the \emph{Schubert expansion} of the
product.
If $\mu,\nu$ have lengths $l,s$, respectively, every term
of $\sigma_\mu\sigma_\nu$ is indexed by a partition of length at most $l+s$.
\end{Thm}

Commutativity gives $c_{\mu,\nu}^{\lambda}=c_{\nu,\mu}^{\lambda}$.
In particular, a nonzero coefficient requires that both $\mu$ and
$\nu$ be contained in $\lambda$.

For a partition $\lambda\subseteq(m^k)$, set
\[
 \lambda^\vee=(m-\lambda_k,\ldots,m-\lambda_1).
\]
Its diagram is obtained by rotating the complement of $\lambda$
in the rectangle by $180^\circ$. We call $\lambda^\vee$ the
\emph{complementary partition}. This operation is different from
transposition, which interchanges the rows and columns of a diagram.

The \emph{annihilator duality} is the isomorphism
$G(k,V)\to G(n-k,V^*)$ taking $\Lambda$ to its annihilator
$\Lambda^\perp$. It carries the Schubert variety of type $\lambda$
for $F_\bullet$ to that of transposed type for the dual flag with
$j$th step $F_{n-j}^\perp$. In particular, it exchanges rank and
width and preserves Richardson varieties.

\begin{Prop}[Schubert duality]
For partitions $\lambda,\eta\subseteq(m^k)$ with
$|\lambda|+|\eta|=km$, the coefficient of the point class in
$\sigma_\lambda\sigma_\eta$ is one if $\eta=\lambda^\vee$ and
zero otherwise. Thus $\sigma_{\lambda^\vee}$ is the Poincar\'e
dual Schubert class to $\sigma_\lambda$.
\end{Prop}
\begin{proof}
Use opposite flags and let $a,b$ be the increasing sequences of
$\lambda,\eta$, respectively. For each $i$, a plane in the intersection
must meet $F_{a_i}$ in dimension at least $i$ and $F'_{b_{k+1-i}}$
in dimension at least $k+1-i$. These
intersections in the plane must meet in positive dimension. Since the
flags are opposite, this requires
$\lambda_i+\eta_{k+1-i}\leq m$. Their sum over $i$ is $km$,
so equality is necessary at each $i$. If equality holds, each pair
of flag steps meets in a one-dimensional coordinate subspace. These $k$ subspaces are distinct
and must all lie in the plane. Their span satisfies the incidence
conditions and is the unique point of the intersection. Opposite
Schubert varieties are generically transverse, so the point has
multiplicity one.
\end{proof}

\begin{Ex}
The two boxes of $(2,1)/(1)$ lie in different rows and columns.
The lattice reading words are $11$ and $12$, of contents $(2)$
and $(1,1)$, respectively. Thus
$s_{(2,1)/(1)}=s_{(2)}+s_{(1,1)}$. In $G(2,4)$, the same rule
gives $\sigma_1^2=\sigma_{2}+\sigma_{1,1}$. The complement of
$(1)$ in the $2\times2$ rectangle is $(2,1)$, and taking complements
interchanges $(2)$ and $(1,1)$. This illustrates the correspondence
between the two expansions used below.
\end{Ex}

A \emph{horizontal strip} is a skew diagram with at most one box
in each column. The one-row classes $\sigma_p$ are
called \emph{special Schubert classes}. We use the following
case of the Littlewood--Richardson rule.

\begin{Thm}[Pieri's rule]\label{thm:pieri-prelim}
For $\lambda\subseteq(m^k)$ and $p\geq 0$,
\[
 \sigma_p\sigma_\lambda
   =\sum_\nu\sigma_\nu,
\]
where the sum is over partitions $\nu\subseteq(m^k)$ containing
$\lambda$ for which $\nu/\lambda$ is a horizontal strip of size $p$.
\end{Thm}
\begin{proof}
The content $(p)$ forces every entry of a Littlewood--Richardson
tableau to be $1$. This filling is allowed exactly when no column
has two boxes, and is then unique.
\end{proof}

\subsection{Projected Richardson varieties}\label{sec:projected-richardson}

We will also ask whether a representative is the image of a
Richardson variety under a flag projection. We recall this definition
and give an example that distinguishes it from the Richardson
condition on the Grassmannian.

Let $\operatorname{Fl}(V)$ denote the variety of complete flags
$E_\bullet$ in $V$. For a complete flag $F_\bullet$ and a permutation
$w$ of $\{1,\ldots,n\}$, the Schubert variety in $\operatorname{Fl}(V)$
defined by $F_\bullet$ and $w$ is the locus of flags satisfying
\[
 \dim(E_i\cap F_j)\geq \#\{h\leq i\mid w(h)\leq j\}
 \qquad (1\leq i,j\leq n).
\]
A Richardson variety in $\operatorname{Fl}(V)$ is a nonempty
intersection of two such Schubert varieties defined by opposite
complete flags. The projection
$\pi_k:\operatorname{Fl}(V)\to G(k,V)$ sends $E_\bullet$ to $E_k$.

\begin{Def}
A \emph{projected Richardson variety} in $G(k,V)$ is the reduced
image under $\pi_k$ of a Richardson variety in $\operatorname{Fl}(V)$.
\end{Def}

For a basis $e_1,\ldots,e_n$ of $V$, write $e_1^*,\ldots,e_n^*$
for the dual basis. The homogeneous Pl\"ucker coordinates $p_I$,
indexed by increasing $k$-element subsets $I$ of $\{1,\ldots,n\}$,
are the corresponding maximal minors of the matrix whose rows are a
basis for $\Lambda$. More generally, $\operatorname{Fl}(i_1,\ldots,i_s;V)$
parametrizes nested subspaces of dimensions $i_1<\cdots<i_s$ in $V$.

For a nonempty subvariety $X\subset G(k,V)$, the span of its planes
is the vector subspace $\sum_{\Lambda\in X}\Lambda$ of $V$. Their
common intersection is the subspace $\bigcap_{\Lambda\in X}\Lambda$.
The \emph{Pl\"ucker span} of $X$ is the projective linear span
of its image in $\mathbb P(\bigwedge^k V)$.
For an integral subvariety $X\subset G(k,V)$, let $I_1(X)$ denote
its space of linear Pl\"ucker equations:
\[
 I_1(X)=\{\omega\in\textstyle\bigwedge^k V^*\mid
 \omega|_{\bigwedge^k\Lambda}=0\text{ for every }\Lambda\in X\}.
\]
A $k$-form is \emph{decomposable} if it is a wedge of $k$ covectors.
The support of a nonzero decomposable form is the span of its
covector factors.

If a rational map to a projective space is given by sections of a
line bundle, its \emph{base ideal} for this presentation is the ideal
generated by the sections in any local trivialization.

A collection
$\mathcal M$ of $k$-element subsets is a \emph{positroid} if it is the
set of nonzero maximal minors of a real rank-$k$ matrix whose
increasing maximal minors are all nonnegative.

\begin{Thm}[Knutson--Lam--Speyer {\cite[Theorems~5.9, 5.13, 5.15 and Corollary~5.12]{nrKLS}}]\label{nr:positroid}
Fix opposite coordinate flags in $\operatorname{Fl}(V)$. Their
projected Richardson varieties are precisely the positroid varieties.
For a positroid $\mathcal M$, its variety is the closure of the
locus where $p_I\neq 0$ exactly for $I\in\mathcal M$. It is
Cohen--Macaulay and is defined scheme-theoretically in $G(k,V)$ by
$p_I=0$ for $I\notin\mathcal M$. In particular, it is stable under
the group of invertible diagonal matrices in the chosen basis.
\end{Thm}

Every Richardson variety in $G(k,V)$ is projected Richardson:
the inverse image of each of its Schubert factors is a Schubert
variety in $\operatorname{Fl}(V)$ with respect to the same flag.
The following example shows that the converse does not hold.

\begin{Ex}
In $G(2,6)$, consider the locus
\[
 X=\{\Lambda\in G(2,6)\mid p_{12}(\Lambda)=p_{34}(\Lambda)
                              =p_{56}(\Lambda)=0\}.
\]
Use the matrix
\[
 \begin{pmatrix}
 1&1&1&1&1&1\\
 0&0&1&1&2&2
 \end{pmatrix}
\]
whose $2\times2$ minors are positive between distinct pairs and zero
minors on the three displayed pairs. Thus the nonzero minors form
a positroid, and Theorem~\ref{nr:positroid} identifies $X$ with its
positroid variety.

On the space of rank-two matrices with two rows and six columns,
the three equations impose one determinant condition on each of
three disjoint $2\times2$ blocks. This gives codimension three,
which is unchanged on passing to row spans. Hence the three
Pl\"ucker hyperplanes meet in the expected codimension, and their
(reduced) scheme-theoretic intersection has class
\[
 [X]=\sigma_1^3=\sigma_3+2\sigma_{2,1}.
\]
A Richardson class of codimension three is either a single
Schubert class or the product of $\sigma_1$ with $\sigma_2$ or
$\sigma_{1,1}$. Pieri's rule gives
$\sigma_1\sigma_2=\sigma_3+\sigma_{2,1}$ and
$\sigma_1\sigma_{1,1}=\sigma_{2,1}$ in $G(2,6)$. Thus $X$ is
not a Richardson variety.
\end{Ex}

\subsection{Rigidity and decompositions of a Richardson class}

We now formulate the rigidity problem for Richardson classes.
Since the same class may have different factorizations, we distinguish
properties of a class from properties of a chosen Richardson
representative.

\begin{Def}
    A Richardson class is called \emph{rigid} if every irreducible subvariety representing it is a Richardson variety.
\end{Def}

To study rigidity, we first describe a Richardson variety
$R=R_\lambda^\mu(F_\bullet,F'_\bullet)$ in terms of its two flags.
Choose a basis $e_1,\ldots,e_n$ of $V$ as in
Definition~\ref{transverse flag}. Let $a,b$ be the increasing
sequences of $\lambda,\mu$, respectively. In the order of the
chosen basis, write
\[
 \bar b_i=n+1-b_{k+1-i}=i+\mu_{k+1-i}\qquad (1\leq i\leq k).
\]
The two sets of incidence conditions on $\Lambda$ are
\[
 \dim\bigl(\Lambda\cap\langle e_1,\ldots,e_{a_i}\rangle\bigr)\geq i,
 \qquad
 \dim\bigl(\Lambda\cap\langle e_{\bar b_i},\ldots,e_n\rangle\bigr)\geq k+1-i .
\]
The sequences $\bar b_1<\cdots<\bar b_k$ and $a_1<\cdots<a_k$ are, respectively, the
\emph{lower and upper pivot bounds}: a coordinate plane
$\langle e_{j_1},\ldots,e_{j_k}\rangle$, with
$j_1<\cdots<j_k$, satisfies the incidences exactly when
$\bar b_i\leq j_i\leq a_i$ for all $i$. Any plane satisfying the
two incidences at index $i$ must contain a nonzero vector in the
intersection of the displayed coordinate subspaces, since the two
required ranks sum to $k+1$. Thus nonemptiness implies $\bar b_i\leq a_i$
for each $i$. Conversely, in that case we can take $j_i=\bar b_i$.

For a nonempty $R$, we call
$M_i=\langle e_{\bar b_i},\ldots,e_{a_i}\rangle$ its $i$th interval space
in the chosen basis.
\begin{Lem}\label{lem:richardson-interval-model}
Let $R$ be a nonempty Richardson variety with interval spaces $M_i$
in a basis adapted to its opposite flags. Then $R$ is the closure
of the locus of $k$-planes spanned by independent one-dimensional subspaces $L_i\subset M_i$
for $1\leq i\leq k$.
\end{Lem}
\begin{proof}
Write $a_i$ and $\bar b_i$ for the upper and lower pivot bounds of
$R$, respectively. The span of independent one-dimensional subspaces $L_i$ satisfies the two sets of
incidence conditions. Choose the one-dimensional subspaces generally, so that a generator
of each $L_i$ has nonzero coordinates at $\bar b_i,a_i$. In a nonzero linear combination of these
generators the first nonzero coordinate is the smallest $\bar b_j$ used,
and the last nonzero coordinate is the largest $a_j$ used. Both pivot
lists are strictly increasing. Thus the generators are independent, and
their span meets $M_i$ precisely in $L_i$. It follows that the map from the product of the projective spaces
$\mathbb P(M_i)$ is generically injective. The closure of the image has dimension
$\sum_i(a_i-\bar b_i)=k(n-k)-|\lambda|-|\mu|$. Since $R$ is irreducible of the
same dimension, the closure is $R$.
\end{proof}

\begin{Thm}[Van Willigenburg, {\cite[Theorem~2.1]{nrVanWilligenburg}}]
\label{thm:skew-one-term}
A skew Schur function is a Schur function $s_\nu$ if and only if
its diagram, up to translation, is the straight diagram of $\nu$
or its $180^\circ$ rotation.
\end{Thm}

\begin{Prop}
If the Schubert expansion of a nonzero Richardson class has one
term, that term has coefficient one, and every Richardson
variety representing it is a Schubert variety for a suitable flag.
Let $\bar b_i,a_i$ be the lower and upper pivot bounds of a positive-dimensional
Richardson variety. Its class has one term if and only if the indices
with $\bar b_i<a_i$ form a consecutive block on which either $\bar b_i-i$
or $a_i-i$ is constant. In particular,
a one-term Richardson class is rigid if and only if it is rigid as a
Schubert class.
\end{Prop}
\begin{proof}
Choose a Richardson representative $X=R_\lambda^\mu(F_\bullet,F'_\bullet)$
and an adapted basis $e_1,\ldots,e_n$; let $\bar b_i,a_i$ be its lower and upper
pivot bounds. The inequalities $\bar b_i\leq a_i$ give $\mu\subseteq \lambda^\vee$.
For a cohomology class of top degree, write $\int_{G(k,n)}$ for
its coefficient of the point class. For $|\nu|=km-|\lambda|-|\mu|$,
Schubert duality gives the coefficient of $\sigma_{\nu^\vee}$
in $\sigma_\lambda\sigma_\mu$ as
\[
 \int_{G(k,n)} (\sigma_\lambda\sigma_\mu)\sigma_\nu
 =\int_{G(k,n)} \sigma_\lambda(\sigma_\mu\sigma_\nu)
 =c_{\mu,\nu}^{\lambda^\vee},
\]
where the second equality uses the Littlewood--Richardson rule.
Thus the Schubert expansion of $\sigma_\lambda\sigma_\mu$ corresponds to
the Schur expansion of $s_{\lambda^\vee/\mu}$. No terms are discarded:
if $c_{\mu,\nu}^{\lambda^\vee}>0$, then $\nu\subseteq \lambda^\vee$ and hence
$\nu$ fits in the rectangle.

Fill each column of $\lambda^\vee/\mu$ with $1,2,\ldots$ from top to bottom.
The column tops weakly move up from left to right, so the rows
weakly increase. The reading word is lattice because each entry
$j+1$ has a distinct $j$ immediately above it. This tableau is the
unique semistandard tableau of its content: each entry in any such
tableau is at least its position in its column, and a strict increase
at any box changes the sum of all entries. Therefore some Schur term
occurs with coefficient one. In the one-term case this is the only
coefficient.

The empty skew diagram corresponds to a point, which is Schubert.
Otherwise, row $k+1-i$ of $\lambda^\vee/\mu$ consists of columns
$\bar b_i-i+1,\ldots,a_i-i$. Theorem~\ref{thm:skew-one-term} shows that the
nonempty rows are consecutive and their left or right endpoints
align; conversely these conditions give a straight or rotated
straight partition.

Let $p,\ldots,q$ be the active block of indices and $d=q-p+1$.
The intervals for the other indices are singletons. They span a fixed
coordinate space $H$ disjoint from
$F_{a_q-\bar b_p+1}=\langle e_{\bar b_p},\ldots,e_{a_q}\rangle$. By
Lemma~\ref{lem:richardson-interval-model}, $X$ consists of the
direct sums of $H$ with the smaller Richardson variety in $G(d,F_{a_q-\bar b_p+1})$
whose bounds are $\bar b_i-\bar b_p+1,a_i-\bar b_p+1$ for $p\le i\le q$.
If $\bar b_i-i$ is constant, the lower bounds are $1,\ldots,d$, so
the opposite flag imposes no condition. If $a_i-i$ is constant, the
upper bounds are the last $d$ positions of $F_{a_q-\bar b_p+1}$, so the forward flag
imposes no condition. In either case the smaller variety is Schubert.
Extend its defining flag by placing a flag in $H$ first and the
remaining complement last. The ambient Schubert conditions then
impose containment of $H$, containment in $H\oplus F_{a_q-\bar b_p+1}$, and the
specified incidences in $F_{a_q-\bar b_p+1}$. This realizes $X$ as a Schubert variety.
The argument applies to each Richardson representative of
the class, with no assumption about uniqueness of its factorization.
Since every Schubert variety is Richardson, the two rigidity
conditions agree.
\end{proof}

We use two inclusions of smaller Grassmannians. The
\emph{fixed-support inclusion} is $G(k,H)\hookrightarrow G(k,V)$
for a fixed subspace $H\subset V$. The \emph{inclusion with a fixed one-dimensional subspace}
sends a $(k-1)$-plane in $V/F_1$ to its inverse image in $V$, for
a fixed one-dimensional subspace $F_1\subset V$. Its image is the locus of $k$-planes
containing $F_1$. We use the corresponding names for their pushforwards
on rational equivalence classes.

\begin{Lem}
Let $V$ be an $n$-dimensional complex vector space and let $H$ be
a linear subspace of $V$ with $\dim H\geq k$. Let $Y\subset G(k,H)$ be
a nonempty subvariety and let $i:G(k,H)\hookrightarrow G(k,V)$ be
the inclusion. Then $Y$ is a Richardson variety in $G(k,H)$ if and
only if $i(Y)$ is a Richardson variety in $G(k,V)$. In particular,
if $Y$ is not Richardson, then $i(Y)$ is a non-Richardson
representative of $i_*[Y]$.
\end{Lem}
\begin{proof}
Suppose $i(Y)$ is Richardson in $G(k,V)$. Choose a basis adapted
to its opposite flags and let $M_1,\ldots,M_k$ be the corresponding
interval spaces. By Lemma~\ref{lem:richardson-interval-model},
the linear span $S$ of the planes parametrized by $i(Y)$ is
$\sum_{j=1}^k M_j$.
Indeed, the projective points occurring in the general tuple are dense in each
$\mathbb P(M_i)$. Thus $S$ is a coordinate subspace contained in $H$.
Restricting the two flags to the coordinate subspace $S$ gives opposite
flags on $S$. The rank conditions for planes in $S$ are exactly the
restricted conditions (after discarding repetitions or completing the
steps), giving a Richardson presentation in $S$.

For any extension $S\subset H$, extend the ordered basis of $S$
by a basis of a complement at the end. The initial flag still imposes
containment in $S$ through its last prescribed pivot, and the opposite
rank conditions on planes in $S$ are unchanged by including the
complement in the opposite steps. This gives a presentation in $H$.
The same extension construction gives the converse starting with
opposite flags on $H$.
\end{proof}

At a fixed width, two different unordered pairs of Schubert classes
may give the same Richardson class. We ask what follows if the
products agree for all sufficiently large widths. The proposition below
uses this stronger hypothesis, rather than equality in a single
Grassmannian.

We will use Schur polynomials in $k$ variables as characters. The
character of a linear representation is the trace of the action
of a group element. Taking a tensor product multiplies characters.
A representation is irreducible if it has no nonzero proper
invariant subspace.

\begin{Thm}[Schur characters, {\cite{nrFultonYT}}]
For a partition $\lambda$ of length at most $k$, the character of
the corresponding irreducible polynomial representation of
$\mathrm{GL}_k(\mathbb C)$ on a diagonal matrix
$\operatorname{diag}(x_1,\ldots,x_k)$ is $s_\lambda(x_1,\ldots,x_k)$.
On restriction to $\mathrm{SL}_k(\mathbb C)$ this representation
remains irreducible, and its isomorphism type is indexed by
$\bar\lambda=\lambda-\lambda_k(1^k)$. In particular, two such
restrictions are isomorphic if and only if their normalized partitions
are equal.
\end{Thm}

Here $\mathrm{SL}_k$ is the group of determinant-one matrices.
Adding the same integer to all $k$ parts twists the representation by
a power of the determinant, which is trivial on $\mathrm{SL}_k$.
For $k\geq 2$, the Lie algebra of $\mathrm{SL}_k(\mathbb C)$ is
the simple Lie algebra $\mathfrak{sl}_k$ of trace-zero matrices.
We use the following uniqueness theorem for its representations.

\begin{Thm}[Rajan, {\cite[Theorem~1]{nrRajan}}]\label{thm:rajan-tensor}
For a complex simple Lie algebra, a tensor product of a fixed number of
finite-dimensional irreducible representations determines the
multiset of its factors up to isomorphism.
\end{Thm}

\begin{Prop}
Let $\lambda,\mu,\lambda',\mu'$ be partitions of length at most $k$.
Suppose $\sigma_\lambda\sigma_\mu=\sigma_{\lambda'}\sigma_{\mu'}$
in $G(k,n)$ for all sufficiently large $n$. For any $n$ for which
both products are defined and nonzero, a Richardson variety of types
$(\lambda,\mu)$ and one of types $(\lambda',\mu')$ differ by a linear
automorphism of the ambient space.
\end{Prop}

\begin{proof}
Take the width sufficiently large that every partition occurring
in the products and having length at most $k$ fits in the rectangle.
The Littlewood--Richardson rule then gives the polynomial equality
$s_\lambda s_\mu=s_{\lambda'}s_{\mu'}$ in $k$ variables: terms of
length greater than $k$ vanish in those variables, and no others
are lost at this width.

Write $\bar\lambda=\lambda-\lambda_k(1^k)$, and use the same
notation for the other three partitions. For $k\geq 2$, restrict
the character equality to diagonal matrices of determinant one.
Irreducible characters of $\mathrm{SL}_k$ are linearly independent
on the diagonal subgroup, so the two tensor products of restricted
representations are isomorphic, also as $\mathfrak{sl}_k$-modules.
Theorem~\ref{thm:rajan-tensor} gives
$\bar\lambda=\bar\lambda'$ and $\bar\mu=\bar\mu'$ after possibly
interchanging the primed factors. Comparing the total degrees of
the original products gives
$\lambda_k+\mu_k=\lambda'_k+\mu'_k=:d$. For $k=1$ the normalized
partitions are empty and the assertion about $d$ follows directly
from the equality of monomials.

For a pair of opposite flags $F_\bullet,G_\bullet$ in $V$, all planes
in the Richardson variety for $(\lambda,\mu)$ lie in
$H=F_{n-\lambda_k}\cap G_{n-\mu_k}$, a subspace of dimension $n-d$.
Restrict the two flags to $H$. Let $a,b$ be the increasing sequences
of $\lambda,\mu$. The step $F_{a_i}$ loses $\mu_k$ dimensions, and
the step $G_{b_i}$ loses $\lambda_k$. Since the intersection is nonempty, the
induced steps have at least the required dimensions. The restricted
incidences therefore define the Richardson variety for
$(\bar\lambda,\bar\mu)$ at width $n-d-k$. The same calculation
applies to the primed pair. Since the induced flags are opposite, a
linear isomorphism of the two supports identifies the presentations.
Extend this isomorphism to the ambient space.
\end{proof}

\section{The rank-two Grassmannian}\label{sec:lines}
In this section, we prove that a Richardson class with at least two nonzero Schubert terms is not rigid. We start with products of two special Schubert classes.

\begin{Prop}\label{prop:special-products-nonrigid}
Let $p,q\geq1$, and let $\sigma_p$ and $\sigma_q$ be the special Schubert classes indexed by $(p,0)$ and $(q,0)$, respectively. If $n\geq p+q+2$, then the Richardson class $\sigma_p\sigma_q$ in $G(2,n)$ is not rigid. 
\end{Prop}

\begin{proof}
We may assume $1\leq p\leq q$.

Consider first the case when $n=p+q+2$. Choose a basis
$e_1,\ldots,e_n$ of $V$ and set $F_i:=\langle e_1,\ldots,e_i\rangle$
for $1\leq i\leq n$. Let $\nu\in\operatorname{End}(V)$ be such that
\[
\operatorname{im}\nu=F_{p+1}\subset F_{q+1}=\ker\nu.
\]
In particular, we have $\nu^2=0$. For example, we may take
$\nu(e_i)=0$ for $i\leq q+1$ and $\nu(e_i)=e_{n-i+1}$ for $i>q+1$.

Consider the incidence variety
\[
\widetilde X:=\{(L,\Lambda)\in G(1,F_{p+1})\times G(2,n):
L\subset\Lambda\subset\nu^{-1}(L)\}.
\]
Let $\pi_1$ and $\pi_2$ denote the projections of $\widetilde X$ to
$G(1,F_{p+1})$ and $G(2,n)$, respectively. The fiber of $\pi_1$ over
$L\in G(1,F_{p+1})$ is isomorphic to
$G(1,\nu^{-1}(L)/L)\cong G(1,q+1)$. Hence $\widetilde X$ is smooth
and irreducible of dimension $p+q$.

Let $X$ be the image of $\pi_2$ with its reduced structure.
Alternatively, $X$ can be defined directly as
\begin{equation}\label{eq:nilpotent-image}
X:=\{\Lambda\in G(2,n):\nu\Lambda\subset\Lambda,\
\dim(\Lambda\cap F_{p+1})\geq1\}_{\mathrm{red}}.
\end{equation}
Over a general point $\Lambda\in X$, the one-dimensional subspace $L$ is recovered as
$\Lambda\cap F_{p+1}$. Hence $\dim X=\dim\widetilde X=p+q$.
Since $\widetilde X$ is irreducible, so is $X$. We claim that $X$
represents $\sigma_p\sigma_q$ but is not a Richardson
variety.

Figure~\ref{fig:square-zero-incidence} illustrates how the choice of
$L$ changes when $\Lambda$ is contained in $F_{p+1}$.

\begin{figure}[htbp]
\centering
\begin{tikzpicture}[font=\small]
  \node[font=\small\bfseries] at (0,1.76) {(a) One admissible mark};
  \draw (-1.55,0) -- (1.55,0) node[pos=.83,above] {$\mathbb P(F_2)$};
  \draw[very thick] (0,-.66) -- (0,.82) node[above] {$\mathbb P(\Lambda)$};
  \fill (0,0) circle (1.9pt) node[below right] {$[L]$};
  \begin{scope}[xshift=5.4cm]
    \node[font=\small\bfseries] at (0,1.76) {(b) Every point is admissible};
    \draw[very thick] (-1.55,0) -- (1.55,0)
      node[midway,above=4pt] {$\mathbb P(\Lambda')=\mathbb P(F_2)$};
    \foreach \x in {-.95,0,.95} {\fill (\x,0) circle (1.9pt);}
  \end{scope}
\end{tikzpicture}
\caption{The square-zero incidence for $p=1$ and $q=2$ in $G(2,5)$.
In the affine chart $[e_1+x e_2+y e_5]$, the projective lines of
$\Lambda=\langle e_1,e_5\rangle$ and $F_2$ meet only at
$[L]=[e_1]$. For $\Lambda'=F_2$, every point of $\mathbb P(F_2)$ is
admissible. The dots in (b) indicate some of these points.}
\label{fig:square-zero-incidence}
\end{figure}
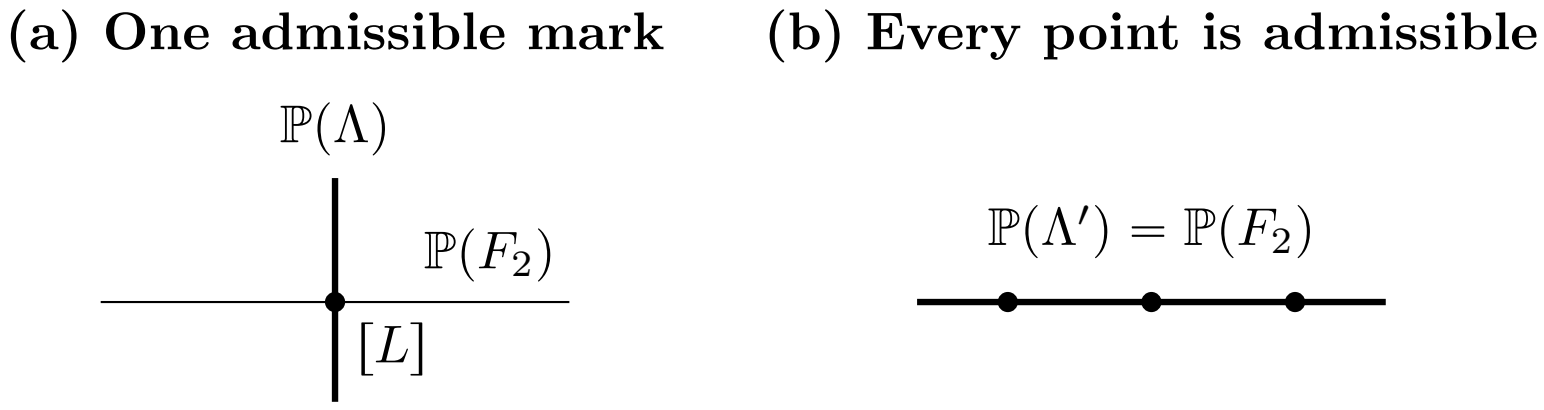

Let $\sigma_{\lambda_1,\lambda_2}$ be a Schubert class with
$\lambda_1+\lambda_2=p+q$. We show that
$[X]\cdot\sigma_{\lambda_1,\lambda_2}=\sigma_{p+q,p+q}$ if
$\lambda_2\leq p$ and is zero otherwise. Let $F'_\bullet$ be a general
complete flag and consider the Schubert variety
$\Sigma_{\lambda_1,\lambda_2}(F'_\bullet)$. If $\lambda_2>p$, then
$\dim(F_{p+1}\cap F'_{n-\lambda_2})=0$ by dimension count. Hence
$X\cap\Sigma_{\lambda_1,\lambda_2}(F'_\bullet)=\emptyset$ and
therefore $[X]\cdot\sigma_{\lambda_1,\lambda_2}=0$.

Now assume $\lambda_2\leq p$. Since $F'_\bullet$ is general,
$F'_{n-\lambda_2}+\ker\nu=V$. Hence the restriction of $\nu$ to
$F'_{n-\lambda_2}$ is surjective, and so is the composition
\[
F'_{n-\lambda_2}\xrightarrow{\ \nu\ }F_{p+1}
\longrightarrow F_{p+1}/(F'_{n-\lambda_2}\cap F_{p+1}).
\]
Let $K$ be the kernel of this composition. Since the target has
dimension $\lambda_2$, we have $\dim K=n-2\lambda_2$. For a fixed
general $F'_{n-\lambda_2}$, the subspace $F'_{\lambda_2+1}$ is general
in $F'_{n-\lambda_2}$. Thus $\dim(F'_{\lambda_2+1}\cap K)=1$.
Moreover, $F'_{\lambda_2+1}\cap\ker\nu=0$, since
$(\lambda_2+1)+(q+1)\leq n$.

Let $M=F'_{\lambda_2+1}\cap K$. By construction, $\nu(M)$ is a
one-dimensional subspace contained in
$F'_{n-\lambda_2}\cap F_{p+1}$, and $M\cap\nu(M)=0$.
Let $\Lambda:=M\oplus\nu(M)$. Then
$\Lambda\in X\cap\Sigma_{\lambda_1,\lambda_2}(F'_\bullet)$.
Conversely, for any
$\Lambda'\in X\cap\Sigma_{\lambda_1,\lambda_2}(F'_\bullet)$, we have
\[
\nu(\Lambda'\cap F'_{\lambda_2+1})\subset
\Lambda'\cap F_{p+1}\subset F'_{n-\lambda_2}\cap F_{p+1}.
\]
Thus $\Lambda'\cap F'_{\lambda_2+1}$ is contained in $K$ and is
nonzero by the Schubert condition. Hence
$\Lambda'\cap F'_{\lambda_2+1}=M$ and $\nu(M)\subset\Lambda'$.
It follows that $\Lambda'=\Lambda$. Since $F'_\bullet$ is general
and the expected dimension is zero, the intersection is reduced
by Kleiman's transversality theorem. Therefore
$[X]\cdot\sigma_{\lambda_1,\lambda_2}=\sigma_{p+q,p+q}$.

Since the Schubert classes of codimension $p+q$ are self-dual in
$G(2,p+q+2)$, we obtain
\begin{equation}\label{eq:seed-class}
[X]=\sum_{\lambda_2=0}^{p}\sigma_{p+q-\lambda_2,\lambda_2}
=\sigma_p\sigma_q,
\end{equation}
where the last equality follows from Pieri's rule.

We next show that $X$ is singular at $F_2$. Recall that
$T_{F_2}G(2,V)=\operatorname{Hom}(F_2,V/F_2)$. For any
$u_2\in F_{q+1}$ and any $\ell\in F_2^*$, the planes
\[
\Lambda_t=\{u_1+t\ell(u_1)u_2:u_1\in F_2\}
\]
belong to $X$ for $t$ near $0$. Indeed, $\Lambda_t\subset\ker\nu$
and $\Lambda_t$ contains $\ker\ell\subset F_{p+1}$. Their tangent
vectors span $\operatorname{Hom}(F_2,F_{q+1}/F_2)$, which has
dimension $2(q-1)$.

Now take $u_3\in F_2\setminus\{0\}$, let $u_2\in V$ satisfy
$\nu(u_2)=u_3$, and choose a nonzero $\ell\in F_2^*$ with $\ell(u_3)=0$.
The planes $\Lambda_t$ defined above contain $u_3$ and satisfy
$\nu(\Lambda_t)\subset\langle u_3\rangle$. Hence they also belong to
$X$ by \eqref{eq:nilpotent-image}. Under the map
\[
\operatorname{Hom}(F_2,V/F_2)\longrightarrow
\operatorname{Hom}(F_2,F_{p+1})
\]
induced by $\nu$, their tangent vectors map to the maps
$u_1\mapsto\ell(u_1)u_3$. Taking $u_3=e_1,e_2,e_1+e_2$ gives three
linearly independent images: the first two are off-diagonal in the
basis $e_1,e_2$, and the third has a nonzero diagonal part. Since
this map vanishes on $\operatorname{Hom}(F_2,F_{q+1}/F_2)$, we obtain
\[
\dim T_{F_2}X\geq 2(q-1)+3=2q+1>p+q=\dim X.
\]
Thus $X$ is singular.

By \eqref{eq:seed-class}, the Schubert expansion of $[X]$ contains
$\sigma_{p+q,0}$. If $X$ were a Richardson variety, the
Littlewood--Richardson rule would force both indexing partitions to
be contained in $(p+q,0)$. Hence both factors would be special.
Pieri's rule then recovers their indices $p$ and $q$: their sum
is $p+q$, and their minimum is the largest second part appearing in
\eqref{eq:seed-class}. A Richardson variety of this type parametrizes
planes meeting two complementary subspaces of dimensions $q+1$ and
$p+1$. It is therefore isomorphic to
$\mathbb P^q\times\mathbb P^p$, and in particular is smooth.
This proves that $X$ is not a Richardson variety.

Now assume $n>p+q+2$. Regard $X$ as the variety
constructed above in $G(2,F_{p+q+2})$. Here $F_{p+q+2}$ denotes a fixed subspace of dimension $p+q+2$; choose a complement $H$ in $V$.
Let $U\subset G(2,V)$ be the open subset of planes disjoint from
$H$, and let $\rho:U\to G(2,F_{p+q+2})$ be induced by projection along $H$.
The fiber over a plane in $G(2,F_{p+q+2})$ consists of the graphs of linear
maps from that plane to $H$. Thus $\rho$ is a vector bundle.
Let $Y$ be the reduced closure of $\rho^{-1}(X)$ in $G(2,V)$.
Then $Y$ is irreducible of codimension $p+q$.

Let $Z$ be a Richardson variety in $G(2,F_{p+q+2})$ of class
$\sigma_p\sigma_q$. If $F_{q+1},F'_{p+1}\subset F_{p+q+2}$ are the complementary
subspaces defining $Z$, then $\rho^{-1}(Z)$ is the restriction to
$U$ of the Richardson variety in $G(2,V)$ defined by the incidence
conditions with $F_{q+1}\oplus H$ and $F'_{p+1}\oplus H$. Indeed, these two
subspaces sum to $V$, so they extend to opposite flags. By
\eqref{eq:seed-class} and flat pullback, $[Y]$ and $\sigma_p\sigma_q$
have the same restriction to $U$. The complement of $U$ is the
locus of planes meeting $H$, which has codimension
$n-1-\dim H=p+q+1$. By localization, restriction to $U$ is
injective on rational equivalence classes of codimension $p+q$.
It follows that $[Y]=\sigma_p\sigma_q$ in $G(2,V)$.

Finally, let $H'\subset V$ be a general subspace of dimension $p+q+2$.
Then $H'$ is complementary to $H$, so $\rho$ restricts to an
isomorphism from $G(2,H')$ to $G(2,F_{p+q+2})$. In particular,
\begin{equation}\label{eq:seed-section}
Y\cap G(2,H')\cong X.
\end{equation}
If $Y$ were Richardson, the same argument using the term
$\sigma_{p+q,0}$ and Pieri's rule would show that its factors are
$\sigma_p$ and $\sigma_q$. Thus $Y$ would be defined by incidence
with two subspaces of dimensions $n-1-p$ and $n-1-q$ whose sum
is $V$. For general $H'$, their intersections with $H'$ have
dimensions $q+1$ and $p+1$ and are disjoint, since their common
intersection in $V$ has dimension $n-p-q-2$. Hence
$Y\cap G(2,H')$ would be a smooth Richardson variety in $G(2,H')$,
contrary to \eqref{eq:seed-section}. Therefore $Y$ is not a
Richardson variety.
\end{proof}

\begin{Thm}\label{thm:multiterm-richardson-nonrigid}
Let $r_\lambda^\mu=\sigma_\lambda\sigma_\mu$ be a Richardson class in $A^*(G(2,n))$.
If the Schubert expansion of $r_\lambda^\mu$ contains at least two
nonzero terms, then it is not rigid. 
\end{Thm}

\begin{proof}
Write
\[
p=\lambda_1-\lambda_2,\quad q=\mu_1-\mu_2,\quad
t=\lambda_2+\mu_2.
\]
After exchanging the factors, we may assume $p\leq q$. Notice that
\[
r_\lambda^\mu=\sigma_p\sigma_q\sigma_{1,1}^{\,t},
\]
where $\sigma_p$ and $\sigma_q$ are special Schubert classes. Here we set
$\sigma_0=1$. Set
\[
c=\max\{0,\lambda_1+\mu_1-n+2\}.
\]
By Pieri's rule,
\begin{equation}
r_\lambda^\mu
=\sum_{j=c}^{p}\sigma_{\lambda_1+\mu_1-j,\,t+j}.
\end{equation}
The expansion has at least two nonzero terms if and only if $c<p$.

Assume $c<p$ and choose a subspace $H\subset V$ of codimension
$t+c$. By the definition of $c$,
\[
\dim H=n-t-c\geq (p-c)+(q-c)+2.
\]
Since $1\leq p-c\leq q-c$, Proposition
\ref{prop:special-products-nonrigid} gives an irreducible
subvariety $X\subset G(2,H)$ of class $\sigma_{p-c}\sigma_{q-c}$
that is not a Richardson variety. Under the inclusion
$G(2,H)\subset G(2,V)$, the pushforward adds $t+c$ to both parts
of a Schubert partition. Thus, by Pieri's rule, the class of
$X$ in $G(2,V)$ is
\[
[X]
=\sum_{j=0}^{p-c}
  \sigma_{p+q+t-c-j,\,t+c+j}
=\sum_{j=c}^{p}\sigma_{\lambda_1+\mu_1-j,\,t+j}
=r_\lambda^\mu.
\]

It remains to show that $X$ is not a Richardson variety in
$G(2,V)$. Suppose otherwise and choose a basis of $V$ in which
the two defining flags are the coordinate flags in opposite orders.
The diagonal torus in this basis preserves $X$, so the span of the
planes parametrized by $X$ is a coordinate subspace. This span
lies in $H$. Hence we can choose a coordinate subspace $H'$ of
the same dimension as $H$ that contains the span. The two flags
induce opposite flags on $H'$, and restricting the defining
Schubert conditions to $G(2,H')$ shows that $X$ is Richardson
in $G(2,H')$. An isomorphism $H'\to H$ that fixes the span
pointwise then shows that $X$ is Richardson in $G(2,H)$, a
contradiction.
\end{proof}

\section{Non-rigidity of Richardson classes}\label{sec:nr-general}

We first give criteria for computing the class of a representative and
for showing that it is not projected Richardson. This includes a
criterion for proper intersections of two Schubert varieties defined
by non-transverse flags. We then describe operations that transfer
representatives between Grassmannians.

We apply these tools to products with a special factor, a rectangular
factor, or a suitable constant block. We next study constructions that
use adjacent rows or move a subspace in a Schubert incidence
condition. We prove non-rigidity when both factors have at most two
positive parts and end with a construction for a family of products
with longer partitions.

\subsection{Cycle and linear-equation criteria}

We use the linear Pl\"ucker equation space \(I_1(X)\) defined in
Section~\ref{sec:projected-richardson}. The following criterion excludes projected Richardson
varieties in any choice of basis.

We also record the cycle calculations used below to show that the
constructed varieties represent the required products.

\begin{Lem}\label{nr:equations}
If \(X\subset G(k,V)\) is stable under a maximal torus of
\(\mathrm{GL}(V)\), then \(I_1(X)\) is spanned by decomposable forms.
Consequently, if \(I_1(X)\) is not spanned by decomposable forms, then
\(X\) is not a projected Richardson variety in any basis, and in
particular is not a Richardson variety.
\end{Lem}
\begin{proof}
Choose a basis which diagonalizes the torus. The weight spaces in
\(\bigwedge^kV^*\) are the distinct one-dimensional spaces spanned by
wedges of the dual basis. The torus-stable subspace \(I_1(X)\) is the
sum of the weight spaces it contains. The last assertion follows from
Theorem~\ref{nr:positroid}.
\end{proof}

\begin{Ex}
Choose a basis $e_1,\ldots,e_4$ of $V$. In $G(2,4)$, the hyperplane section cut by
$e_1^*\wedge e_2^*+e_3^*\wedge e_4^*$ is a smooth quadric threefold.
It represents $\sigma_1$. Write $X$ for this hyperplane section. Its space $I_1(X)$ of linear Pl\"ucker equations is spanned by the displayed rank-four alternating form. By Lemma~\ref{nr:equations},
this representative is not projected Richardson.
\end{Ex}

\begin{Lem}\label{nr:skew}
Let \(X\subset G(k,V)\) be integral, and let \(F_{k-2}\subset V\) be a
\((k-2)\)-dimensional subspace. Suppose \(v_1,v_2,u_1,u_2\) are
vectors of \(V\) independent modulo \(F_{k-2}\), and \(X\) contains
the four planes \(F_{k-2}+\Lambda'_i\), where the \(\Lambda'_i\), for \(1\leq i\leq4\), are listed in order:
\[
 \langle u_1,u_2\rangle,\quad
 \langle v_1,u_1\rangle,\quad
 \langle v_2,u_2\rangle,\quad
 \langle v_1+v_2,u_1+u_2\rangle.
\]
For \(\omega\in I_1(X)\), contract \(\omega\) by a generator of
\(\bigwedge^{k-2}F_{k-2}\) and restrict to the span of \(v_1,v_2,u_1,u_2\),
obtaining a two-form \(\eta\). If for some \(\omega\) the \(2\times2\) matrix
\((\eta(v_i,u_j))_{i,j=1}^2\) is nonzero, then \(I_1(X)\) is not spanned
by decomposable forms.
\end{Lem}
\begin{proof}
The four planes force \(\eta(u_1,u_2)=0\), zero diagonal entries in
the matrix, and opposite off-diagonal entries. Thus a nonzero
matrix of this form has rank two. Contraction by a decomposable multivector
and restriction preserve decomposability or give zero: in a wedge
of covectors one can first choose a basis of their span adapted to
their restrictions to \(F_{k-2}\). If \(\eta=\xi\wedge\xi'\) and
\(\eta(u_1,u_2)=0\), the restrictions of \(\xi,\xi'\) to
\(\langle u_1,u_2\rangle\) are dependent. The matrix then has rank
at most one, hence is zero. Therefore the matrix vanishes on
the span of all decomposable equations.
\end{proof}

\begin{Lem}[Regular sections and cycle classes {\cite{nrFulton}}]\label{nr:section-cycle}
Let \(M\) be an integral Cohen--Macaulay variety and let \(E\) be a
vector bundle of rank \(e\) on \(M\). Suppose the zero scheme of a
section has an irreducible, generically reduced open subset of
dimension \(\dim M-e\), and its complement has dimension
strictly smaller than \(\dim M-e\). Then the zero scheme is integral,
the section is regular, and its fundamental cycle pushed to \(M\)
is \(c_e(E)\cap[M]\). In particular two such sections of the same
bundle give equal cycles in the Chow group of \(M\).
\end{Lem}
\begin{proof}
The height bound for an ideal generated locally by \(e\) elements
excludes any component in the complement. At the expected
codimension these equations form a regular sequence on the
Cohen--Macaulay ambient variety. The zero scheme is
Cohen--Macaulay, so generic reducedness implies reducedness. The
cycle formula is the top Chern class formula for a regular section.
\end{proof}

\begin{Lem}[Pullback on a projection graph {\cite{nrFulton}}]\label{nr:graph-cycle}
Let \(\rho:M'\to M\) be a proper morphism of smooth varieties of the
same dimension which is an isomorphism over an open \(M^\circ\subset M\).
Let \(Y\subset M\) be integral, of dimension \(N\), meeting \(M^\circ\).
If
\(\dim\rho^{-1}(Y\setminus M^\circ)<N\), then the Chow pullback
\(\rho^*[Y]\) is the class of the closure of
\(\rho^{-1}(Y\cap M^\circ)\), with multiplicity one.
\end{Lem}
\begin{proof}
Factor the pullback through the graph of \(\rho\) in \(M'\times M\)
and intersect with \(M'\times Y\). The refined intersection is
supported on \(\rho^{-1}(Y)\) in dimension \(N\). The portion outside
\(M^\circ\) contributes no \(N\)-dimensional cycle, and over
\(M^\circ\) the map is an isomorphism. This gives the asserted
multiplicity.
\end{proof}

\begin{Lem}[Schubert rank loci {\cite{nrFultonYT,nrKLS}}]\label{nr:schubert-ranks}
In the usual scheme structure, the incidence conditions defining a
Schubert variety in a Grassmannian are imposed by the determinantal
ideals of the corresponding tautological maps. The Schubert variety
is integral and Cohen--Macaulay, and has an open cell where all its
specified intersection dimensions take their smallest possible values.
A nonempty intersection defined by opposite flags is integral, of
the expected codimension, and its class is the product of the two
Schubert classes.
\end{Lem}

\begin{Lem}\label{nr:twoflag-reduced}
A scheme-theoretic intersection of two Schubert varieties in
\(G(k,V)\) is generically reduced along each component, even if
the flags are not transverse. If the intersection is proper, it
is reduced and its fundamental cycle is the product of the two
Schubert classes.
\end{Lem}
\begin{proof}
At a plane \(\Lambda\) call an incidence condition tight if its
lower bound for an intersection dimension is an equality.
For a flag step \(F_j\) of dimension \(j\) with a tight condition \(\dim(\Lambda\cap F_j)\geq i\), the tangent
condition on \(\phi\in\operatorname{Hom}(\Lambda,V/\Lambda)\)
is \(\phi(\Lambda\cap F_j)\subset (F_j+\Lambda)/\Lambda\).
A slack condition imposes no tangent condition. Both assertions
follow by linearizing the determinantal equations for
\(\Lambda\to V/F_j\) in Lemma~\ref{nr:schubert-ranks}.

Choose a basis of \(\Lambda\) simultaneously adapted to the two
chains of tight subspaces in \(\Lambda\). In this basis an allowed
tangent vector is a sum of maps supported on single basis vectors.
For one such vector, supported on a basis vector \(v_1\), choose a lift of \(\phi(v_1)\)
in the smallest tight space of each flag containing \(v_1\), or in
\(V\) if there is none. Moving \(\langle v_1\rangle\) in this direction
and keeping the other basis vectors fixed gives a curve in each
Schubert variety: all tight conditions are preserved, and any
slack rank can change by at most one. The two lifts differ by an
element of \(\Lambda\). They therefore give the same projective line
of \(k\)-planes through \(\Lambda\) with the other \(k-1\) basis
vectors fixed, possibly with different parameters. Hence every such
tangent vector is tangent to the reduced intersection.

At a general smooth point of the reduced support of a component,
away from the other components, the scheme tangent space thus has
the dimension of that component. This proves generic reducedness.
For a proper intersection, the diagonal regular immersion applied
to the product of the two Cohen--Macaulay Schubert varieties gives a
Cohen--Macaulay intersection. It has no embedded components, so
generic reducedness implies reducedness. The proper intersection
formula now gives the last assertion.
\end{proof}

\begin{Cor}
Let $\lambda,\mu$ be Schubert partitions for $G(k,V)$, and let
$F_\bullet,G_\bullet$ be complete flags in $V$.
Suppose the scheme-theoretic intersection
\[
 X=\Sigma_\lambda(F_\bullet)\cap\Sigma_\mu(G_\bullet)
\]
is nonempty, proper, and irreducible. If the reduced subvariety
underlying $X$ is not Richardson, then $\sigma_\lambda\sigma_\mu$
is not rigid.
\end{Cor}
\begin{proof}
By Lemma~\ref{nr:twoflag-reduced}, the intersection $X$ is reduced
and represents $\sigma_\lambda\sigma_\mu$. Hence $X$ is an integral
representative of this class that is not Richardson.
\end{proof}

\subsection{Transfers and a split construction}

We first explain how to transfer representatives between
Grassmannians and track their Schubert classes and linear equations.
We then use a direct-sum incidence to give a construction that will
be used for products with a special factor.

\begin{Lem}\label{nr:transfers}
Let \(V\) be a complex vector space, let \(H\subset V\) be a subspace
of codimension \(h\), and choose a complement \(H'\) so that
\(V=H\oplus H'\). Let \(0\leq j\leq\dim H\), and let
\(Y\subset G(j,H)\) be an integral subvariety. Write
\[
 [Y]=\sum_\lambda c_\lambda\sigma_\lambda
 \qquad\text{in }G(j,H),
\]
where \(c_\lambda\) is the coefficient of \(\sigma_\lambda\) and
\(\lambda=(\lambda_1,\ldots,\lambda_j)\) is padded with zeros to length
\(j\). In each of the following cases, the resulting subvariety \(Z\)
is integral and its class in the indicated Grassmannian is
\([Z]=\sum_\lambda c_\lambda\sigma_{\lambda'}\), with \(\lambda'\)
given below.
\begin{enumerate}
\item Let \(Z\subset G(j,V)\) be the image of \(Y\) under the inclusion
induced by \(H\subset V\). Then
\[
 \lambda'=(\lambda_1+h,\ldots,\lambda_j+h).
\]
\item Let \(Z\subset G(j+h,V)\) be the image of \(Y\) under
\(\Lambda'\mapsto H'\oplus \Lambda'\). Then
\[
 \lambda'=(\underbrace{\dim H-j,\ldots,\dim H-j}_{h\text{ parts}},
           \lambda_1,\ldots,\lambda_j).
\]
\item Let \(Z\subset G(j+h,V)\) be the locus of planes containing
some \(\Lambda'\in Y\). Then
\[
 \lambda'=(\lambda_1,\ldots,\lambda_j,
           \underbrace{0,\ldots,0}_{h\text{ parts}}).
\]
\item Assume \(h=1\) and write \(H'=\mathbb C v_1\) for a nonzero vector
\(v_1\in H'\). Let \(Z\subset G(j,V)\) be the closure of the locus of
planes disjoint from \(H'\) whose projection to \(H\) along \(H'\)
belongs to \(Y\). Then \(\lambda'=(\lambda_1,\ldots,\lambda_j)\).
\end{enumerate}
In each case, if the space \(I_1(Y)\) of linear Pl\"ucker equations
is not spanned by decomposable forms, then neither is \(I_1(Z)\).
\end{Lem}
\begin{proof}
We use the Schubert pivot convention from Section~2. Fix a complete
flag \(F_\bullet\) in \(H\). The pivots of
\(\Sigma_\lambda(F_\bullet)\subset G(j,H)\) are
\(a_i=\dim H-j+i-\lambda_i\) for \(1\leq i\leq j\).
In each case, the map on classes is a proper pushforward, preceded
in cases (3) and (4) by a flat pullback along a relative Grassmannian.
We compute this map on each Schubert class.

\smallskip
\noindent\textit{(1) Planes contained in \(H\).}
The inclusion is a closed embedding, so \(Z\) is integral and
\([Z]\) is the pushforward of \([Y]\). Extend \(F_\bullet\) to a flag
in \(V\) by putting \(H\) first. The image of
\(\Sigma_\lambda(F_\bullet)\) has the same pivots \(a_i\), since its
planes lie in \(H\). The width of the partition rectangle increases
from \(\dim H-j\) to \(\dim V-j\), so
\(\lambda'_i=\dim V-j+i-a_i=\lambda_i+h\).

\smallskip
\noindent\textit{(2) Planes containing \(H'\).}
The map \(\Lambda'\mapsto H'\oplus \Lambda'\) is a closed embedding, with image
identified with \(Y\) via the quotient by \(H'\). Take a flag in \(V\)
with \(H'\) at step \(h\) and \(H'\oplus F_i\) at step \(h+i\).
The image of \(\Sigma_\lambda(F_\bullet)\) has pivots
\(1,\ldots,h,h+a_1,\ldots,h+a_j\): the first \(h\) pivots impose
containment of \(H'\), and the remaining conditions are those on the
quotient. The width is still \(\dim H-j\), so the first \(h\) parts
are all \(\dim H-j\), and \(\lambda'_{h+i}=\lambda_i\).

\smallskip
\noindent\textit{(3) Planes containing a member of \(Y\).}
The incidence of pairs \((\Lambda',\Lambda)\) with \(\Lambda'\in Y\) and
\(\Lambda'\subset\Lambda\) is a relative Grassmannian over \(Y\), with fiber
\(G(h,V/\Lambda')\). Hence the incidence and its image \(Z\) are integral.
On the dense open locus where \(\dim(\Lambda\cap H)=j\), one
recovers \(\Lambda'=\Lambda\cap H\), so the map to \(Z\) is birational.
For \(Y=\Sigma_\lambda(F_\bullet)\), extend the flag as in (1).
The first \(j\) rank conditions on \(\Lambda\) are
\(\dim(\Lambda\cap F_{a_i})\geq i\). They are equivalent to the
existence of a \(j\)-plane in \(\Lambda\cap H\) satisfying the same
conditions, by choosing nested subspaces of dimensions
\(1,\ldots,j\) in the successive intersections. Thus the image has
pivots \(a_1,\ldots,a_j,\dim H+1,\ldots,\dim V\), where the last
\(h\) pivots impose no further conditions. The width and the first
\(j\) parts are unchanged, and each of the last \(h\) parts is zero.

\smallskip
\noindent\textit{(4) Planes projected to \(Y\) along a one-dimensional subspace.}
Use the relative Grassmannian over \(Y\) with fiber
\(G(j,\Lambda'\oplus H')\) over \(\Lambda'\). In each fiber the planes disjoint
from \(H'\) form a dense open subset, and their projection recovers
\(\Lambda'\). Thus the image is exactly the closure defining \(Z\), and
the incidence maps birationally to \(Z\). In particular, \(Z\) is
integral. Place \(H'\) first in the flag in \(V\), so that step \(i+1\)
is \(H'\oplus F_i\). On the locus disjoint from \(H'\), intersection
with \(H'\oplus F_i\) has the same dimension as the intersection of
the projected plane with \(F_i\). Hence for
\(Y=\Sigma_\lambda(F_\bullet)\), the image is the Schubert variety
with pivots \(a_i+1\): its open subset disjoint from \(H'\) is exactly
the locus just described and is nonempty. The width also increases
by one, so \(\lambda'_i=\lambda_i\).

\smallskip
In all four cases the map on classes sends each \(\sigma_\lambda\)
to \(\sigma_{\lambda'}\) with multiplicity one, by the closed
embeddings in (1) and (2) and the birational maps in (3) and (4).
Applying the map to \([Y]\) gives the claimed formula.

It remains to check the assertion about linear Pl\"ucker equations.
In (1) and (4), restriction to \(H\) maps \(I_1(Z)\) onto
\(I_1(Y)\): the planes of \(Y\) lie in \(Z\), and pullback along
\(V\to H\) is a right inverse. In (4) the pulled-back equations
vanish on the locus disjoint from \(H'\), hence also on its closure.
In (2) and (3), contraction by a generator of \(\bigwedge^h H'\),
followed by restriction to \(H\), maps \(I_1(Z)\) to \(I_1(Y)\),
since \(H'\oplus \Lambda'\in Z\) for every \(\Lambda'\in Y\). A right inverse is
obtained by extending a form on \(H\) via \(V\to H\) and wedging
with a volume form on \(H'\) extended via \(V\to H'\), with the sign
chosen to agree with the contraction. In (3), this extension
vanishes on every \(\Lambda\) containing a marked \(\Lambda'\): on a basis
starting with a basis of \(\Lambda'\), the volume form vanishes on those
first \(j\) vectors, so the only possible term evaluates the
original form on \(\Lambda'\). The same argument applies to \(H'\oplus \Lambda'\)
in (2). Restriction and contraction take decomposable forms to
decomposable forms or zero. Thus in each case a spanning set of
decomposable forms for \(I_1(Z)\) would give one for \(I_1(Y)\).
\end{proof}

\begin{Ex}
The Richardson class $\sigma_1\sigma_{2,1,1}$ in $G(3,7)$ is not
rigid. Let $V$ be a seven-dimensional vector space and let $H\subset V$
be a hyperplane. In $G(3,H)$, the class $\sigma_1^2$ has the two
Schubert terms $\sigma_2$ and $\sigma_{1,1}$. By
Theorem~\ref{nr:pieri} below, it has an integral representative $Y$
whose space $I_1(Y)$ of linear Pl\"ucker equations is not spanned by
decomposable forms.

Let $Z$ be the image of $Y$ under the inclusion $G(3,H)\subset G(3,V)$.
By Lemma~\ref{nr:transfers}(1), its class is
\[
 [Z]=\sigma_{3,1,1}+\sigma_{2,2,1}
     =\sigma_1\sigma_{2,1,1},
\]
where the last equality follows from Pieri's rule
(Theorem~\ref{thm:pieri-prelim}). Lemma~\ref{nr:transfers} also shows
that $I_1(Z)$ is not spanned by decomposable forms.
By Lemma~\ref{nr:equations}, $Z$ is not a projected Richardson
variety, and in particular is not a Richardson variety.
\end{Ex}

\begin{Prop}\label{nr:splitlines}
Let \(V=F_a\oplus H\), where \(\dim F_a=a\geq2\),
and let \(Y\subset G(k-1,H)\) be a positive-dimensional Schubert variety
of \((k-1)\)-planes in \(H\). The class of the image of
\(\mathbb P(F_a)\times Y\) under the direct sum map to \(G(k,V)\)
has an integral representative whose linear equations are not
spanned by decomposable forms. In particular this applies to
\(\mathbb P(F_a)\times\mathbb P(H)\) when both vector spaces have
dimension at least two.
\end{Prop}
\begin{proof}
By Lemma~\ref{nr:transfers} we may replace \(H\) by the smallest flag
step containing every member of \(Y\). Let the homology pivots of
\(Y\) be \(a_1<\cdots<a_{k-1}=\dim H\). Let \(d\) be the length of their
last consecutive string and \(r=k-1-d\). Set \(a_0=0\), and let \(F_{a_r}\) be the flag step of dimension \(a_r\) in \(H\).
Let \(Y_0\subset G(r,F_{a_r})\) be the Schubert
variety with the first \(r\) pivots. A plane \(\Lambda_1\in Y_0\)
is a mark: a plane \(\Lambda_2\) belongs to \(Y\) precisely when it
contains such an \(\Lambda_1\). On the exact-rank open \(\Lambda_1=\Lambda_2\cap F_{a_r}\).
The final consecutive conditions are automatic inside \(H\), and
\(\dim(H/F_{a_r})\geq d+1\): for \(r>0\) this follows from the preceding
gap, and for \(r=0\) from \(\dim Y>0\).

Over \(Y_0\times \mathbb P(F_a)\), with marks \(\Lambda_1\) and a one-dimensional subspace \(L\), consider
\(\Lambda_3\in G(d+1,L\oplus(H/\Lambda_1))\). The quotient bundle
\(\operatorname{Hom}(L,(L\oplus(H/\Lambda_1))/\Lambda_3)\) has rank
\(q=\dim H-k+1\). Compare its section induced by inclusion of
\(L\) with that induced by a general map \(f:F_a\to H\), followed
by quotient by \(\Lambda_1\). The first zero scheme imposes \(\Lambda_3\supset L\).
The second imposes \(\Lambda_3\supset f(L)\bmod \Lambda_1\). Off
\(f(L)\subset \Lambda_1\) the latter has integral Grassmannian fibers
of codimension \(q\) over an irreducible open. The exceptional
condition has codimension at least \(\dim H-r=q+d\) in the base:
evaluation of \(f\) on each \((\Lambda_1,L)\) in
\(\operatorname{Hom}(L,H/\Lambda_1)\) is surjective. Thus it cannot
supply a component. The ambient bundle is Cohen--Macaulay, since
Schubert varieties are Cohen--Macaulay by Lemma~\ref{nr:schubert-ranks};
Lemma~\ref{nr:section-cycle}
gives integral cuts with equal classes. Taking the inverse
image of \(\Lambda_3\) in \(L\oplus H\) yields a plane \(\Lambda\).
Both images recover the marks generically as
\(\Lambda_1=\Lambda\cap F_{a_r}\) and \(L=\operatorname{pr}_{F_a}\Lambda\).
For the second cut this open is nonempty by choosing \(f(L)\)
outside \(F_{a_r}\) and extending it by \(d-1\) more directions
independent modulo \(F_{a_r}\). The first image is the split product.
Pushing forward gives the desired equality of classes.

Set \(N|_{F_a}=f\) and \(N|_{H}=0\) on \(F_a\oplus H\).
The second cut gives \(N(\Lambda)\subset\Lambda\).
Since \(N^2=0\), the induced exterior derivation \(D_N\) kills
the subspace \(\bigwedge^k\Lambda\): its action on the top wedge
of an invariant subspace is the trace. For general \(f\) choose
independent \(v_1,v_2\in F_a\) such that \(u_i=f(v_i)\) span a
two-plane disjoint from \(F_{i_r}\). Fix \(\Lambda_1\in Y_0\) and a
\((d-1)\)-plane \(F_{d-1}\subset H\) independent modulo \(F_{i_r}\) of
\(u_1,u_2\). With \(F_{k-2}=\Lambda_1+F_{d-1}\), the four planes in
Lemma~\ref{nr:skew} all belong to the second image. Indeed for
a mixed two-plane use its projection to \(F_a\) as \(L\);
for \(\langle u_1,u_2\rangle\) choose any one-dimensional subspace in
\(\langle v_1,v_2\rangle\). A functional on
\(\bigwedge^k(F_a\oplus H)\) which is nonzero on
\(\bigwedge^{k-2}F_{k-2}\wedge u_1\wedge u_2\), composed with \(D_N\),
is an equation of the image. Its mixed block on the slice is
nonzero because \(D_N(v_1\wedge u_2)=u_1\wedge u_2\) and
\(N(F_{k-2})=0\). Lemma~\ref{nr:skew} finishes the proof.
\end{proof}

\begin{Ex}
The Richardson representative of $\sigma_1^2$ in $G(2,4)$
given by two transverse two-planes is the image under direct sum of their two
projective spaces. Proposition~\ref{nr:splitlines} gives a nonprojected
representative of the same class.
\end{Ex}

\subsection{Products with a special Schubert class}

We begin the applications with a special Schubert factor. The following theorem applies whenever at least
two Schubert terms occur.

\begin{Thm}\label{nr:pieri}
Let $\sigma_p=\sigma_{p,0,...,0}$ be a special Schubert class. Suppose that the Schubert expansion of $\sigma_p\sigma_\lambda$ in
$A^*(G(k,n))$ has at least two terms. Then it has an integral
representative $X$ such that $I_1(X)$ is not spanned by
decomposable forms. In particular, $X$ is not a projected Richardson variety in any
basis, and $\sigma_p\sigma_\lambda$ is not a rigid Richardson class.
\end{Thm}

\begin{proof}
Let $m=n-k$. If $\lambda_k>0$, then $\Sigma_\lambda$ is the
image of $\Sigma_{\lambda-(\lambda_k^k)}$ in $G(k,H)$ for
$H=F_{n-\lambda_k}$. The universal quotient on $G(k,n)$ restricts to an
extension of the trivial bundle with fiber $V/H$ by the universal
quotient on $G(k,H)$. Hence $\sigma_p$ restricts to the special
class with the same index, or to zero if $p>m-\lambda_k$. Nonvanishing
forces $p\leq m-\lambda_k$. By the projection formula, the product on
$G(k,n)$ is the pushforward of $\sigma_p\sigma_{\lambda-(\lambda_k^k)}$ on
$G(k,H)$. Pushforward adds
$(\lambda_k^k)$ to each Schubert index, so the new product still has at least
two terms. By \cref{nr:transfers}, it suffices to construct the
required representative in $G(k,H)$. Replacing the ambient space
and partition in this way, we may assume $\lambda_k=0$.

Let $l=\ell(\lambda)$ be the length of $\lambda$. The hypothesis
implies $l\geq 1$ and $p\geq 1$. By Pieri's rule
(Theorem~\ref{nr:lr}), every partition in $\sigma_p\sigma_\lambda$
has at most $l+1$ parts. The product has the same expansion at
rank $l+1$ and unchanged width $m$. The fixed-width rank increase
of Lemma~\ref{nr:transfers} therefore reduces us to $k=l+1$ and
$n=m+l+1$.

Let $l_0$ be the number of parts of $\lambda$ equal to $\lambda_l$, and set $r=l-l_0$.
Since a horizontal strip of size $m$ uses every column, $p=m$
could give at most one term. Also, if $\lambda_l=m$, a horizontal strip
can add boxes only in row $l+1$. Thus $1\leq p<m$ and
$1\leq\lambda_l<m$.

\medskip
\noindent\emph{The incidence conditions.}
Let $a$ be the increasing sequence of $\lambda$, and set
$b=m+1-p$, the first pivot of the special factor.
Choose vector spaces $F_{a_l}$ and $F'_b$ of dimensions $a_l$ and $b$,
respectively, and fix a complete flag $F_\bullet$ in $F_{a_l}$. Let
$Y\subset G(l,F_{a_l})$ be the Schubert variety with partition
$(\lambda_i-\lambda_l)_{i=1}^l$. In particular,
$\dim Y=lm-|\lambda|$.
Only the incidence conditions with $i\leq r$ on an $l$-plane
of $F_{a_l}$ are nonautomatic. For $r>0$ let
\[
 M=\{\Lambda_2\in G(r,F_{a_r}):
       \dim(\Lambda_2\cap F_{a_i})\geq i\text{ for }1\leq i\leq r\},
\]
and for $r=0$ let $M$ be a point with $\Lambda_2=0$. This is a
Schubert variety. Then $\Lambda_1\in G(l,F_{a_l})$ belongs to $Y$ exactly when
it contains some $\Lambda_2\in M$. In fact one can choose $\Lambda_2$ by successively
extending an $i$-dimensional subspace of $\Lambda_1\cap F_{a_i}$ for
$i=1,\ldots,r$. For general $\Lambda_1\in Y$ it is uniquely determined by
$\Lambda_2=\Lambda_1\cap F_{a_r}$ when $r>0$. Thus the incidence of $(\Lambda_2,\Lambda_1)$ is
birational over $Y$. It is a Grassmann bundle of relative dimension
$l_0(a_l-l)$ over $M$.

Set $t=\max\{0,a_l+b-n\}$. Choose a general $t$-plane $F_t$ in $F_{a_l}$
and embed a second copy of $F_t$ in $F'_b$. Let $E=F_{a_l}\oplus F'_b$ and
let $q:E\to V$ be the quotient by
\[
 K=\{(v,-v):v\in F_t\}
\]
followed, if necessary, by a linear inclusion into $V$. Thus $F_{a_l}$
and $F'_b$ will also denote their respective images in $V$, where
they intersect along $F_t$. Before taking the quotient we distinguish
the two copies of $F_t$ as $F_t^{(1)}$ and $F_t^{(2)}$.

For a varying one-dimensional subspace $L$, generality of $F_t$ gives
\begin{equation}\label{nr:pieri-D}
\begin{aligned}
 \dim\{(\Lambda_1,L):\Lambda_1\in Y,\ L\subset \Lambda_1\cap F_t\}
     &\leq \dim Y-p-1 \qquad(t>0),\\
 \dim\{(\Lambda_2,L):\Lambda_2\in M,\ L\subset \Lambda_2\cap F_t\}
     &\leq \dim M+r-1-(a_l-t) \qquad(t>0).
\end{aligned}
\end{equation}
The second incidence is empty if
$r=0$. These inequalities follow by first allowing $F_t$ to vary:
requiring it to contain a prescribed one-dimensional subspace in $F_{a_l}$ has codimension
$a_l-t$ in $G(t,F_{a_l})$. In the first inequality, $a_l-t=l+p$ when
$t>0$. In particular a general $\Lambda_1\in Y$ has $\Lambda_1\cap F_t=0$.
If $t=0$, both incidences are empty.

\medskip
\noindent\emph{The two sections.}
Choose a general linear map $f:F'_b\to F_{a_l}$ that identifies $F_t^{(2)}$
with $F_t^{(1)}$ by the identity. Over $M\times\P(F'_b)$ let $\mathcal R$
and $\mathcal L$ be the tautological bundles of ranks $r$ and $1$.
Let $\mathcal G$ be the relative Grassmannian of $(l_0+1)$-planes
in $(F_{a_l}/\mathcal R)\oplus\mathcal L$. Its points correspond to
triples $(\Lambda_2,L,\Lambda')$ with
$\Lambda_2\subset\Lambda'\subset F_{a_l}\oplus L$ and $\dim\Lambda'=l+1$.
There are two sections of the bundle
$\Hom(\mathcal L,((F_{a_l}/\mathcal R)\oplus\mathcal L)/\mathcal S)$,
where $\mathcal S$ is the tautological bundle on $\mathcal G$.
The first comes from the inclusion of $\mathcal L$ into the second
summand, and the other from $f\bmod\mathcal R$ in the first
summand. Their zero loci impose, respectively,
\[
 L\subset\Lambda'\qquad\text{and}\qquad f(L)\subset\Lambda'.
\]
The rank of the bundle of which these are sections is $a_l-l$.

The first zero locus is a Grassmann bundle over $M\times\P(F'_b)$,
of relative dimension $l_0(a_l-l)$. For the second, the same description
holds wherever $f(L)\not\subset \Lambda_2$. The locus where
$f(L)\subset \Lambda_2$ has codimension at least $a_l-r$ in the base.
Indeed, for fixed $(\Lambda_2,L)$ with $L\not\subset F_t$, evaluation
on $L$ is surjective on the affine space of maps with the
prescribed restriction to $F_t$. Thus requiring its image to lie in
$\Lambda_2$ imposes $a_l-r$ independent conditions, which gives the bound for
general $f$. For $L\subset F_t$ the condition is $L\subset \Lambda_2$,
and the second inequality of \eqref{nr:pieri-D} gives the bound
also on this stratum. Since $a_l-r=(a_l-l)+l_0$ and $l_0>0$, the portion
of the second zero locus over this exceptional set has dimension
strictly smaller than
\[
 \delta=\dim M+b-1+l_0(a_l-l)=\dim Y+m-p.
\]
The base $M$ is Schubert and hence Cohen--Macaulay, so
$\mathcal G$ is Cohen--Macaulay as well. By
Lemma~\ref{nr:section-cycle}, both cuts are integral, of
dimension $\delta$, and have equal classes in $A_*(\mathcal G)$.

Let $Z_0',Z_f'\subset G(k,E)$ be their respective reduced
images under the proper map forgetting the marks $\Lambda_2,L$.
Both maps onto their images are birational. In fact, where
$\Lambda'$ has nonzero projection to $F'_b$, the one-dimensional subspace $L$ is
recovered by that projection and $\Lambda_2$ is recovered from
$\Lambda_1=\Lambda'\cap F_{a_l}$ when this $\Lambda_1$ has a unique mark. These
conditions hold on nonempty open sets. For the second cut, fix
$\Lambda_2\in M$ disjoint from $F_t$ and a one-dimensional subspace $L\not\subset F_t$.
For general $f$, the image of $f(L)$ in $F_{a_l}/\Lambda_2$ spans a
general one-dimensional subspace. A general choice of an $l$-plane $\Lambda_1$ containing $\Lambda_2$ satisfies
$\Lambda_1\cap F_t=0$ and, if $r>0$, $\Lambda_1\cap F_{a_r}=\Lambda_2$, since
$a_l-t\geq l$ and $a_l-a_r\geq l_0$. The incidence of such extensions
$\Lambda_1$ and one-dimensional subspaces in $\Lambda_1/\Lambda_2$ projects dominantly to $\P(F_{a_l}/\Lambda_2)$, since
the incidence over all extensions is irreducible and surjects onto
$\P(F_{a_l}/\Lambda_2)$. Thus one can take such a $\Lambda_1$ with $f(L)\subset \Lambda_1$
and then $\Lambda'=\Lambda_1\oplus L$. The first cut has such a point
without the condition on $f(L)$. Consequently,
\begin{equation}\label{nr:pieri-upstairs}
 [Z_0']=[Z_f']\qquad\text{in }A_\delta(G(k,E)).
\end{equation}

\medskip
\noindent\emph{Projection to $G(k,V)$.}
Let $Z_0,Z_f$ be the closures of the respective images of $Z_0',Z_f'$
under the rational map $\Lambda'\mapsto q(\Lambda')$, defined
where $\Lambda'\cap K=0$. Where $L\not\subset F_t$ and
$\Lambda_1\cap F_t=0$ as above, $\Lambda_1=q(\Lambda')\cap F_{a_l}$, identifying $F_{a_l}$
with its image. For the first cut one recovers $L$ from
$q(\Lambda')\cap F'_b$. For the second, restrict to the nonempty
open set with $f(L)\neq 0$. The image of $q(\Lambda')$ in
$V/F_{a_l}$ is one-dimensional and determines $F_t+L\subset F'_b$. The restriction of $f$ to $F_t+L$ is injective and
\[
 \Lambda_1\cap f(F_t+L)=f(L).
\]
Indeed $\Lambda_1$ contains $f(L)$, and $\Lambda_1\cap F_t=0$. Hence one
recovers $L$ in this case as well. Since $q$ is injective on
$F_{a_l}\oplus L$ for $L\not\subset F_t$, one recovers
$\Lambda'$ from $q(\Lambda')$ and $L$. This proves
birationality onto the downstairs images.

If $t=0$, \eqref{nr:pieri-upstairs} gives $[Z_0]=[Z_f]$ by
pushforward. For $t>0$ use the incidence
\[
 J=\{(\Lambda',\Lambda)\in G(k,E)\times G(k,V):
                  q(\Lambda')\subset\Lambda\},
\]
with projections $a$ and $v$ to the first and second factor.
The second projection makes $J$ a smooth Grassmann bundle with
fibers $G(k,k+t)$, so $J$ and $G(k,E)$ have the same dimension.

For both cuts the locus where $\Lambda'\cap K\neq 0$ consists
exactly of the planes $\Lambda'=\Lambda_1\oplus L$ with $\Lambda_1\in Y$
and $L\subset \Lambda_1\cap F_t$. In fact the projection of
$\Lambda'$ to $F'_b$ must then be $L\subset F_t^{(2)}$. For the
second cut, $f(L)\subset\Lambda'$ and the incidence with $K$
imply $L\subset\Lambda'$; for the first cut this holds by
definition. Conversely, each such $\Lambda_1\oplus L$ satisfies both
conditions for any mark $\Lambda_2\subset \Lambda_1$. On this locus
$\dim(\Lambda'\cap K)=1$, since the projection of $\Lambda'$
to $F'_b$ has dimension one. The fibers of $a$ are then
$\P(V/q(\Lambda'))$ of dimension $m$. By \eqref{nr:pieri-D},
the inverse image of the exceptional locus on either cut has
dimension at most $\dim Y-p-1+m=\delta-1$. By
Lemma~\ref{nr:graph-cycle}, the pullback of either cycle in
\eqref{nr:pieri-upstairs} is the cycle of its strict transform.
Pushing forward under $v$ and using birationality
gives
\begin{equation}
 [Z_0]=[Z_f].
\end{equation}

To compute $[Z_0]$, extend the flag in $F_{a_l}$ to $V$. The condition
$\Lambda\in\Sigma_\lambda(F_\bullet)$ means that
$\Lambda\cap F_{a_l}$ contains some $\Lambda_1\in Y$. Intersect it with the
special Schubert variety $\{\Lambda:\Lambda\cap F'_b\ne0\}$.
A point of this intersection with a one-dimensional subspace $L$ in $\Lambda\cap F'_b$
outside $F_t$ is the image of $\Lambda_1\oplus L$ in the first cut.
Otherwise one can choose $L\subset\Lambda\cap F_t$ and then
take $\Lambda_1\subset\Lambda\cap F_{a_l}$ containing both $L$ and a
mark $\Lambda_2$; this is possible since $r<l$. The points of the latter
kind are covered by the incidence of $(\Lambda_1,L)$ in
\eqref{nr:pieri-D}, followed by a choice of an extension
$\Lambda\supset \Lambda_1$. The dimension of this locus is at most
$\dim Y-p-1+m=\delta-1$, and it is empty for $t=0$.
Every component of the intersection has dimension at least
$\delta$, its expected dimension. Thus $Z_0$ is its unique
component. At a general $\Lambda\in Z_0$, $\Lambda_1=\Lambda\cap F_{a_l}$
is a smooth point of $Y$ and $\Lambda\cap F'_b=L$.
Near this point the first Schubert variety is an open part of the
projective bundle of extensions of $\Lambda_1$ over $Y$. The normal
space to the second Schubert variety is
$\Hom(L,V/(\Lambda+F'_b))$, by differentiating the rank
condition on $\Lambda\to V/F'_b$. Tangent vectors obtained by
varying $\Lambda$ with $\Lambda_1$ fixed form
$\Hom(\Lambda/\Lambda_1,V/\Lambda)$ and surject onto this normal
space, since $L\to\Lambda/\Lambda_1$ is an isomorphism. Therefore
the intersection is generically transverse and
$[Z_0]=\sigma_p\sigma_\lambda$.

\medskip
\noindent\emph{The linear equations of the image.}
We finish by showing that the linear Pl\"ucker equations of $Z_f$
are not spanned by decomposable forms. Fix $\Lambda_2\in M$ disjoint
from $F_t$. Choose an $(l-1)$-plane $U\subset F_{a_l}$ containing
$\Lambda_2$ and disjoint from $F_t$, and a two-plane $C_2\subset F'_b$
disjoint from $F_t$. This is possible since
\[
 a_l-t=l+\min\{m-\lambda_l,p\}\geq l+1,
 \qquad b-t=1+\min\{m-p,\lambda_l\}\geq 2.
\]
We can and do take $f$ general enough that the induced map
$C_2\to F_{a_l}/(U+F_t)$ is injective. Choose a basis $v_1,v_2$ of $C_2$
and write $u_i=f(v_i)$, $B_2=\langle u_1,u_2\rangle$.
Then $q$ is injective on $U\oplus B_2\oplus C_2$.

Let $u$ be a nonzero generator of $\bigwedge^{l-1}U$.
Choose $\eta\in\bigwedge^k E^*$ which vanishes when any input
lies in $F_t^{(1)}\oplus F_t^{(2)}$ and satisfies
$\eta(u\wedge u_1\wedge u_2)\ne0$. Let $N_f$ be the
endomorphism of $E$ given by $f$ on $F'_b$ and zero on $F_{a_l}$.
Let $D_{N_f}$ be the induced derivation on the exterior algebra,
acting by applying $N_f$ to one factor at a time. Every
$\Lambda'\in Z_f'$ is preserved by $N_f$, since its projection
to $F'_b$ lies in $L$ and it contains $f(L)$. As $N_f^2=0$,
the action of $D_{N_f}$ on $\bigwedge^k\Lambda'$ is multiplication
by $\Tr(N_f|_{\Lambda'})=0$. Therefore $\eta\circ D_{N_f}$
vanishes on $Z_f'$. Also $K\subset F_t^{(1)}\oplus F_t^{(2)}$ and
$N_f(K)\subset F_t^{(1)}$, so $\eta\circ D_{N_f}$ vanishes on
$K\wedge\bigwedge^{k-1}E$ and descends to $E/K$. Extend
it to a form $\theta$ on $V$ if $E/K\subsetneq V$.
Then $\theta$ vanishes on $Z_f$ and
\begin{equation}\label{nr:pieri-theta}
 \theta((\bigwedge^k q)(u\wedge v_1\wedge u_2))
    =\eta(u\wedge u_1\wedge u_2)\ne 0 .
\end{equation}

We now identify, via $q$, $U\oplus B_2\oplus C_2$
with its image. The variety $Z_f$ contains $U\oplus B_2$,
$U\oplus\langle v_i,u_i\rangle$ for $i=1,2$, and
$U\oplus\langle v_1+v_2,u_1+u_2\rangle$. Indeed each
such plane lifts to a point of the second cut with the fixed
mark $\Lambda_2$, using $L=\langle v_1\rangle$ for the first
plane and the indicated one-dimensional subspace in $C_2$ for the others. By
\eqref{nr:pieri-theta}, contraction of $\theta$ with $u$ has
nonzero mixed block on $C_2\oplus B_2$. Lemma~\ref{nr:skew}
shows that $I_1(Z_f)$ is not spanned by decomposable forms, and
Lemma~\ref{nr:equations} gives the asserted obstruction.
\end{proof}

\begin{Ex}
The product $\sigma_2\sigma_{2,1}$ in $G(3,6)$
is $\sigma_{3,2}+\sigma_{3,1,1}+\sigma_{2,2,1}$ by
Pieri. It is non-rigid by
Theorem~\ref{nr:pieri}.
\end{Ex}

Figure~\ref{fig:pieri-marked-conditions} illustrates the two cuts in
the case of $\sigma_1\sigma_{2,1}$ in $G(3,7)$. Fix a basis $e_1,\ldots,e_7$ of $V$, and take
$F_i=\langle e_1,\ldots,e_i\rangle$ for $i\leq5$ and
$F'_4=\langle e_4,e_5,e_6,e_7\rangle$, so $F_t=F_5\cap F'_4$ has
dimension $t=2$. For the pictured choices take
$\Lambda_2=\langle e_1\rangle\subset F_3$ and $L=\langle e_6\rangle$.
Choose $f$ to be the identity on the common subspace and to send
$e_6$ to $e_2+e_4$. The quotient map $q$ identifies $F_5\oplus L$
with $F_5+L$, so the two planes in the figure can be read in either
space.

\begin{figure}[htbp]
\centering
\begin{tikzpicture}[x=9mm,y=7mm,font=\small]
  \node[anchor=west,font=\small\bfseries] at (-.8,3.8) {(a) Incidence subspaces in \(V\)};
  \fill[black!14] (2.55,.6) rectangle (4.45,3.08);
  \foreach \j [count=\i from 0] in {1,...,7} {\node at (\i,2.73) {$e_{\j}$};}
  \draw[thick] (-.45,1.96) rectangle (4.45,2.26);
  \draw[thick] (2.55,.71) rectangle (6.45,1.01);
  \draw (-.45,1.45) -- (2.45,1.45);
  \node[anchor=east] at (-.56,2.11) {$F_5$};
  \node[anchor=east] at (-.56,1.45) {$F_3$};
  \node[anchor=east] at (2.42,.86) {$F'_4$};
  \node at (3.5,.24) {$F_t$};
  \node[anchor=west,font=\small\bfseries] at (-.8,-.61)
    {(b) Two cuts with the same \(\Lambda_2\) and \(L\)};
  \node[anchor=west] at (-.8,-1.30)
    {$L\subset\Lambda'\colon\quad \Lambda'=\langle e_1,e_3+e_4,e_6\rangle$};
  \node[anchor=west] at (-.8,-1.99)
    {$f(L)\subset\Lambda'\colon\quad \Lambda'=\langle e_1,e_2+e_4,e_3+e_6\rangle$};
\end{tikzpicture}
\caption{The marked construction of Theorem~\ref{nr:pieri}
for $\sigma_1\sigma_{2,1}$ in $G(3,7)$.
The shading shows the common coordinates of $F_5$ and $F'_4$.
Both displayed planes contain $\Lambda_2$ and lie in $F_5+L$.
The first contains $L$ but not $f(L)$; the second contains $f(L)$
but not $L$.}
\label{fig:pieri-marked-conditions}
\end{figure}

\subsection{Products with a rectangular factor}

In this subsection, we treat the case in which the rectangular factor has at least
as many positive parts as the other factor.

\begin{Thm}\label{nr:tall-rectangle}
Let $\lambda$ and $\mu$ be partitions for $G(k,n)$ of lengths $l$
and $s$, respectively. Assume that $\mu=(\mu_1^s)$ is a rectangle
and that $s\geq l$. If
$\sigma_\lambda\sigma_\mu$ has at least two nonzero Schubert
terms, it has an integral representative in $G(k,n)$ that is
not a projected Richardson variety.
\end{Thm}

\begin{proof}
We may assume $l>0$. Write $m=n-k$. If $s=k$, multiplication
by $\sigma_\mu$ adds $\mu_s$ to every part of $\lambda$, by the
identity $s_{(\mu_s^k)}s_\lambda=s_{\lambda+(\mu_s^k)}$ in $k$
variables. This gives at most one term after passage to the
Grassmannian quotient.

We may also assume $\mu_s<m$ and $\lambda_l<m$. Otherwise at
least one factor is a full-width rectangle. If $k<l+s$, the
opposite-flag inequalities $\lambda_i+\mu_{k+1-i}\leq m$ fail.
If $k\geq l+s$, the full-width rectangle requires containment
of a fixed subspace of dimension $l$ or $s$, respectively.
On quotienting by that subspace, the other flag gives a single
Schubert condition of the same partition type. Indeed, its essential
steps are disjoint from the fixed subspace for opposite flags, so
their dimensions are unchanged. The fixed-subspace inclusion in
Lemma~\ref{nr:transfers} then gives at most one term.

If $k>l+s$, choose a subspace $H\subset V$ of codimension
$k-l-s$ and apply the construction below in $G(l+s,H)$, which has
the same width. Apply Lemma~\ref{nr:transfers} to lift the resulting
representative to $G(k,V)$. No Schubert terms are lost, since every
Littlewood--Richardson output has length at most $l+s$. The lemma
also preserves the obstruction that the linear Pl\"ucker equations
are not spanned by decomposable forms. Thus we may assume $k\leq l+s$.
Set
\[
 d=l+s-k,\qquad 0\leq d<l.
\]
When $d>0$, nonvanishing is equivalent to $\lambda_{k-s+1}+\mu_s\leq m$.
We may assume $\lambda_{k-s}<m$. Indeed, if $\lambda_{k-s}=m$, the first
$k-s$ rows require containment of a fixed $(k-s)$-plane. Quotienting by
it leaves rank $s$ with the remaining source partition and the
unchanged rectangular condition of length $s$. The latter now
gives at most one term by the $s=k$ calculation above. When $d=0$,
the inequality $\lambda_{k-s}<m$ is just $\lambda_l<m$.

\smallskip
\noindent\emph{The marked source variety.}
Let $a,b$ be the increasing sequences of $\lambda,\mu$ in the
Grassmannian under consideration. The last essential flag steps have
dimensions $a_l$ and $b_s$. Set
\[
 q=a_l+b_s-n=m+d-\lambda_l-\mu_s.
\]
If $q<0$, then $d=0$ by the nonvanishing criterion. The two opposite
outer supports are disjoint, and every plane in their Richardson
intersection is contained in their sum, of dimension $n+q$. In that
sum the width is $m+q$, and the two partitions are obtained by adding
$q$ to each of their positive parts. They still have positive last
parts, since $\lambda_l+q=m-\mu_s$ and $\mu_s+q=m-\lambda_l$. Their
Richardson intersection in the smaller space is precisely the
original intersection, by the unchanged flag dimensions. This is
the case $q=0$ below, and the fixed-support transfer in
Lemma~\ref{nr:transfers} completes the reduction.

We may now assume $q\geq d$, since $\lambda_l+\mu_s\leq m$ when
$d>0$. Choose a vector space $V'=B\oplus C$ with $\dim B=a_l$ and
$\dim C=b_s$. Fix a complete flag $F_\bullet$ in $B$, so that
$F_{a_l}=B$. Let $X\subset G(l,B)$ be the locus of $\Lambda_1$
satisfying $\dim(\Lambda_1\cap F_{a_i})\geq i$ for $1\leq i\leq l$. Its partition is
$(\lambda_i-\lambda_l)_{i=1}^l$, and
$\dim X=lm-|\lambda|$. Choose a general $q$-plane $B_0\subset B$
and a general injection $g:B_0\to C$. Let $K\subset V'$ be its graph
and identify $V$ with $V'/K$, with quotient map $\pi$.

For each $\Lambda_1\in X$, mark a $d$-plane $L\subset\Lambda_1\cap B_0$.
Write $\ell=\{v+g(v):v\in L\}\subset K$ for the graph of $g|_L$.
The marked source is integral of dimension $\dim X-d\mu_s$.
When $d=0$, both $L$ and $\ell$ are zero and the marked source is $X$. For $d>0$, the rank condition $\dim(\Lambda_1\cap B_0)\ge d$ on
$X$ is an opposite intersection with the rectangle $(\mu_s^d)$ in
$G(l,B)$, since $a_l-l-q+d=\mu_s$. It is nonempty by
$\lambda_{k-s+1}+\mu_s\le m$. For any $x\ge d$, the dimension of the
locus with an $x$-plane $M\subset \Lambda_1\cap B_0$ is at most
\begin{equation}\label{nr:rectangle-center-count}
\dim X-x(a_l-q-l+x)=\dim X-x(\mu_s-d+x).
\end{equation}
Indeed, marking $M$ inside $\Lambda_1$ adds $x(l-x)$ dimensions, while
requiring the general $B_0$ to contain $M$ costs $x(a_l-q)$.
This count is made with $B_0$ variable and then applied to its
general fiber. When $x>d$, the extra $d(x-d)$ dimensions for
$L\subset M$ do not compensate for the loss in
\eqref{nr:rectangle-center-count}. The marked incidence is the
zero scheme of the bundle map $L\to B/\Lambda_1$ on the Cohen--Macaulay
space $X\times G(d,B_0)$. On the exact-rank open the marking is
scheme-theoretically the kernel of $\Lambda_1\to B/B_0$, so this open is
the reduced open of the opposite intersection. The expected
codimension and the strict loss on the higher-rank strata give
integrality by Lemma~\ref{nr:section-cycle}.

\smallskip
\noindent\emph{The classes before projection.}
Over the marked source of pairs $(\Lambda_1,L)$, consider the
Grassmann bundle parametrizing $(l+s)$-planes $\Lambda'$ with
$\ell\subset\Lambda'\subset\Lambda_1\oplus C$, where $\ell$ is the graph
of $g|_L$. Fix a general linear map $f:B\to C$. The inclusion of
$\Lambda_1$ into $\Lambda_1\oplus C$ and the restriction of $f$ to
$\Lambda_1$ each give a section of the rank-$l(b_s-s)$ bundle
$\operatorname{Hom}(\Lambda_1,(\Lambda_1\oplus C)/\Lambda')$ after
composing with the quotient map. We compare the zero schemes of
these two sections, given respectively by
\[
 \Lambda_1\subset\Lambda'
 \qquad\text{and}\qquad
 f(\Lambda_1)\subset\Lambda'.
\]
The first zero scheme is a Grassmann bundle over the marked source,
since $\Lambda_1$ and $\ell$ are disjoint. In the second zero scheme,
$f(\Lambda_1)$ and $\ell$ are also disjoint. Where $f|_{\Lambda_1}$ has rank
$l-i$, the fiber dimension increases by $i(b_s-s)$ from its
full-rank value. The rank loss costs at least $i(b_s-l+i)$
in the base, by varying $f$ universally and using surjective
evaluation on each $\Lambda_1$. Thus the net loss is $i(s-l+i)>0$ for
$i>0$. The full-rank open is a Grassmann bundle. By
Lemma~\ref{nr:section-cycle} both zero schemes are integral, represent the same class in the
Grassmann bundle, and have dimension
\[
N=\dim X-d\mu_s+(s-d)(b_s-s)=km-|\lambda|-s\mu_s.
\]
They map properly to the smooth marked space
\[
\mathcal U=\{(\ell,\Lambda'): \ell\in G(d,K),\ 
      \Lambda'\in G(l+s,V'),\ \ell\subset \Lambda'\}.
\]
Each map has generic degree one: on the open with
$\dim\operatorname{pr}_B(\Lambda')=l$ the source mark is recovered as
$\Lambda_1=\operatorname{pr}_B(\Lambda')$, and $L$ is the $B$-projection of
$\ell$. For the first zero scheme this open is immediate. For the second,
take any $s$-plane $\Lambda_2\subset C$ containing $f(\Lambda_1)$, and take $\Lambda'$
to be the sum of $\Lambda_2$, $\ell$ and a complement to $L$ in $\Lambda_1$.
Thus the marked image cycles in $\mathcal U$ are equal.

\smallskip
\noindent\emph{Projection to $G(k,V)$.}
Use the graph
\[
\mathcal G=\{(\ell,\Lambda',\Lambda): (\ell,\Lambda')\in\mathcal U,      \Lambda\in G(k,V),\ \pi(\Lambda')\subset\Lambda\}.
\]
It is smooth: over $G(d,K)\times G(k,V)$ its fiber is the
Grassmannian of $k$-planes in $\pi^{-1}(\Lambda)/\ell$.
It has the same dimension as $\mathcal U$, and projection to
$\mathcal U$ is an isomorphism where $\Lambda'\cap K=\ell$. If
$\dim(\Lambda'\cap K)=x>d$, the graph fiber has dimension $(x-d)m$,
since it chooses an $(x-d)$-plane in $V/\pi(\Lambda')$.

For the dimension bound over that locus, mark the $B$-projection
$M$ of $\Lambda'\cap K$ and then choose $L\subset M$. The resulting
base bound is \eqref{nr:rectangle-center-count} plus $d(x-d)$.
Requiring $\Lambda'$ to contain the graph of $M$ costs $x(b_s-s)$
relative to the fiber without a center mark, since this graph
is disjoint from $\Lambda_1$ and from $f(\Lambda_1)$. Add $(x-d)m$ for the graph
fiber. Relative to $N$, the total loss is
\[
x(\mu_s-d+x)-d(x-d)+x(b_s-s)-(x-d)m-dm
=(x-d)^2.
\]
For the second zero scheme the independent rank-deficiency count adds the
loss $i(s-l+i)$. These bounds hold simultaneously, by making
the incidence count with $B_0$ and $f$ variable, marking $M$
before choosing $B_0$ and then evaluating $f$ on $\Lambda_1$.
The exceptional inverse images therefore have dimension less
than $N$. Lemma~\ref{nr:graph-cycle} identifies the pullbacks
of the marked cycles with their multiplicity-one strict
transforms.

We check that the maps from these strict transforms to $G(k,V)$
have generic degree one. Write $\bar B,\bar C$ for the images
of $B,C$ in $V$; each maps injectively. For the first zero scheme, take
$\Lambda_1\cap B_0=L$ and an $s$-plane $\Lambda_2\subset C$ with
$\Lambda_2\cap g(B_0)=g(L)$. The latter choice is possible since
$b_s-q=s+\lambda_l-d\ge s-d$. Then $\Lambda'=\Lambda_1\oplus \Lambda_2$,
and the two exact outer intersections of $\Lambda=\pi(\Lambda')$
with $\bar B$ and $\bar C$ recover $\Lambda_1,\Lambda_2$, and hence $L$.
The image is the Richardson intersection: it satisfies
the two flag conditions, and $\bar C$ is in the opposite position
to the projected source steps, since $\pi(F_{a_i})\cap\bar C$
corresponds to $F_{a_i}\cap B_0$. The image has the expected
dimension $N$, so equality follows by irreducibility of the
opposite intersection.

For the second zero scheme, take $\Lambda_1\cap B_0=L$, choose $f$ injective on
$\Lambda_1+B_0$, and choose an $s$-plane $\Lambda_2\subset C$ containing $f(\Lambda_1)$
with $\Lambda_2\cap f(B_0)=f(L)$. The choices are possible since
$b_s-q\ge s-d\ge l-d$. The plane $\Lambda'$ obtained from $\Lambda_2$,
$\ell$ and a complement to $L$ as above has
$\Lambda'\cap C=\Lambda_2$ and $\operatorname{pr}_B(\Lambda')=\Lambda_1$. Its output
$\Lambda$ has rank $k-s$ under the map $V\to B/B_0$. Therefore
$\Lambda_2=\Lambda\cap\bar C$, regarded in $C$. The intersection
$\Lambda_2\cap f(B_0)$ recovers $L$, and the $(k-s)$-plane in $B/B_0$
recovers $\Lambda_1/L$: two lifts whose $f$-values lie in $\Lambda_2$ differ
by an element of $L$. Finally $\Lambda'$ is the inverse image of
$\Lambda$ in $\Lambda_1\oplus C$, where the quotient kernel is exactly
$\ell$. This proves generic degree one. Pushing the equal
strict-transform cycles to $G(k,V)$ proves that the new image
represents $\sigma_\lambda\sigma_\mu$.

\smallskip
\noindent\emph{The linear equation.}
Let $Q=f(B_0)\subset\bar C$, and write $\rho:V\to V/Q$.
The square-zero map $N_f$ on $V'$ given by $f$ on $B$
and zero on $C$ descends to $V/Q$, since it sends $K$
into $f(B_0)$. Every $\Lambda'$ in the second zero scheme is invariant under $N_f$,
and its output contains $f(L)\subset Q$ on the dense
projection open. The image of $\Lambda$ in $V/Q$ thus has
rank at most $k-d$, and its top wedge in degree $k-d$ is
annihilated by the exterior derivation of $N_f$ (with zero wedge
if the rank is smaller).

We construct the four test points of Lemma~\ref{nr:skew}.
The prefix Schubert variety in $G(k-s,F_{a_{k-s}})$ is positive-dimensional
since $\lambda_{k-s}<m$. Choose a Pl\"ucker line in it, writing
its points as $U_*\oplus L'$ with $L'\subset A_2$ a one-dimensional subspace in a
fixed two-plane and $\dim U_*=k-s-1$. We may take its hull
$U_*\oplus A_2$ disjoint from general $B_0$, since
$a_l-q=k-s+\mu_s\ge k-s+1$. If $d>0$, choose a $d$-plane
$L\subset B_0$ disjoint from $F_{a_{k-s}}$ with
$\dim(L\cap F_{a_{k-s+i}})\ge i$ for $1\le i\le d$.
Indeed, general position gives
\[
\dim(B_0\cap F_{a_{k-s+i}})-\dim(B_0\cap F_{a_{k-s}})
=\max(0,m-\mu_s+i-\lambda_{k-s+i})
 -\max(0,m-\mu_s-\lambda_{k-s})\ge i,
\]
using $\lambda_{k-s+1}+\mu_s\le m$. Thus one may choose successive
independent directions in these intersections modulo $F_{a_{k-s}}$.
Set $L=0$ when $d=0$. The planes $S_*\oplus L'$ with
$S_*=U_*\oplus L$ are in $X$, and their hull meets $B_0$
exactly in $L$.

Take $f$ injective on the sum of this hull with $B_0$, possible
because $b_s-q\ge l+1-d$. Fix a basis $v_1,v_2$ of
$A_2$, and let $u_i=f(v_i)$ and $D_2=\langle u_1,u_2\rangle$.
Choose an $(s-1)$-plane $H_C\subset C$ containing $f(S_*)$,
meeting $f(B_0)$ exactly in $f(L)$ and disjoint from $D_2$
modulo $f(B_0)$. There is room since $b_s-q\ge s+1-d$.
Set $H'=U_*\oplus\ell\oplus H_C$, with $\ell$ the graph of $L$.
The second zero scheme contains the four planes obtained by adding to $H'$
the variable two-planes
\[
D_2,\qquad \langle v_1,u_1\rangle,\qquad
\langle v_2,u_2\rangle,\qquad
\langle v_1+v_2,u_1+u_2\rangle.
\]
For the first use either of the two prescribed subspaces in $A_2$; for the others
use the indicated subspace. The intersection with $K$ on
each of these planes is exactly $\ell$. Their fixed part in $V$
has rank $k-2$; its image in $V/Q$ has rank $k-d-2$, and the
four variable directions are independent modulo the fixed image there.

Choose a functional on $\bigwedge^{k-d}(V/Q)$ nonzero on the
wedge of the fixed image with $u_1\wedge u_2$. Compose it
with the exterior derivation of $N_f$ to obtain a form $\psi$.
The fixed image is $N_f$-invariant, so its top wedge is
annihilated by the derivation. Consequently contraction of $\psi$
along this fixed image detects the nonzero alternating mixed block
on $A_2\times D_2$. Pull $\psi$ back by $\rho$ and wedge it
with a $d$-form nonzero on $f(L)$, using the scalar $1$ if
$d=0$. This is a linear Pl\"ucker equation of the new image:
on the dense projection open the pullback of $\psi$ vanishes
on the degree-$(k-d)$ wedges of $\Lambda$. On the four test
points the $d$-form detects the $d$ fixed directions in $Q$,
and the contraction retains the same nonzero mixed block.
By Lemma~\ref{nr:skew}, the linear Pl\"ucker equations of the new
image are not spanned by decomposable forms. Lemma~\ref{nr:equations}
then excludes projected Richardson presentations.
\end{proof}

In particular, a product of two rectangular Schubert classes
with at least two terms is covered by Theorem~\ref{nr:tall-rectangle},
after exchanging the factors if necessary.

\begin{Ex}
In $G(4,11)$, the product $\sigma_{6,4,2}\sigma_{2,2,2}$
has an integral representative that is not projected Richardson. Indeed, the Littlewood--Richardson words $1\mid21\mid32\mid3$ and
$1\mid1\mid22\mid33$ give the distinct terms $(7,6,4,1)$
and $(7,5,4,2)$ by Theorem~\ref{nr:lr}. It then follows by
Theorem~\ref{nr:tall-rectangle} with $l=s=3$.
\end{Ex}

\subsection{Constant blocks in one of the factors}

The rectangular case suggests using a constant block even when
the other parts of the partition are not equal. We give conditions
on the block length and the neighboring parts under which this
construction produces a representative that is not projected
Richardson.

\begin{Thm}\label{nr:constant-block}
Let $\lambda,\mu$ have positive lengths $l,s$ in the $k$ by $m$
rectangle, respectively, with $k\geq l+s$ and
$0<\lambda_l,\mu_s<m$. Suppose $\mu$ has a constant block of length
$L$ and value $b<m$. Either of the following conditions suffices for
$\sigma_\lambda\sigma_\mu$ to have an integral representative in
$G(k,m+k)$ which is not projected Richardson in any basis:
\begin{enumerate}
\item $L\geq l$;
\item the terminal constant block of $\lambda$ has length $u<l$,
$L\geq u$, and $m-b\leq \lambda_{l-u}-\lambda_l$.
\end{enumerate}
In both cases the representative has no ambient maximal torus in its
stabilizer.
\end{Thm}

\begin{proof}
By the fixed-width rank transfer of Lemma~\ref{nr:transfers} we may
take $k=l+s$. Set
\[
 q=m-\lambda_l-\mu_s,\qquad a=m-b,\qquad v=b-\mu_s .
\]
If $q<0$, the last essential flag spaces $B,C$ have dimensions
$m+l-\lambda_l$ and $m+s-\mu_s$, with sum $n+q$. For opposite flags
they are disjoint. Each plane must meet them in dimensions at least
$l$ and $s$, so lies in $B+C$. The forward and reverse flags restrict
to opposite flags there; the essential flag steps of each retain their
dimensions. Hence the induced product has width $m+q$ and each
positive part is shifted by $q$. Fixed-support pushforward in
Lemma~\ref{nr:transfers} recovers the original class and preserves
the equation obstruction. The new bottom parts are $m-\mu_s$ and $m-\lambda_l$, both
positive. The block lengths, $a$, and the gap in (2) are preserved,
and the new overlap is zero. We henceforth assume $q\geq 0$.

\smallskip
\noindent\emph{Marked Schubert varieties.}
Let $a,b$ denote the increasing sequences of the partitions after
these reductions. Let $V'=B\oplus C$, with $\dim B=a_l$ and $\dim C=b_s$.
Let $X\subset G(l,B)$ and $Y\subset G(s,C)$ have Schubert
conditions at steps $a_i$ and $b_i$, respectively. Enlarge the
chosen block if necessary and write it as
$\mu_{p+1}=\cdots=\mu_j=b$, so $j-p=L$. Write $F_\bullet$ for
the target flag. For $\Lambda_2$ in the exact Schubert
cell of $Y$, use the target step $F_{b_j}$ and set
\[
 R=\Lambda_2\cap F_{b_p},\qquad H=\Lambda_2+F_{b_j} ,
\]
where $R=0$ if $p=0$. The marks satisfy
\[
 \begin{gathered}
 \dim R=p,\qquad R\subset F_{b_j}\subset H,\qquad \dim(F_{b_j}/R)=a+L,\\
 \dim H=s+a,\qquad \operatorname{codim}_C H=v.
 \end{gathered}
\]
Every $\Lambda'_2$ of rank $s$ between $R$ and $H$ belongs to $Y$.
Indeed the conditions before the block are inherited from $R$.
Dimension gives $\dim(\Lambda'_2\cap F_{b_j})\geq j$, and within the block the
earlier flag steps have the requisite codimensions in $F_{b_j}$. For
$i>j$ the original $\Lambda_2$ gives
$\dim(H\cap F_{b_i})\geq a+i$, which forces the remaining
conditions on $\Lambda'_2$. These statements persist on the closure of
the mark space. Conversely, an exact $\Lambda'_2$ recovers both marks
from the displayed formulas. After resolving the closure of the
mark space, the relative Grassmannian of all such $\Lambda'_2$ thus gives
a smooth birational model of $Y$.

In (1) set $A=R_B=0$ and $\rho=l$. In (2) set
$\rho=u$, $p_B=l-u$, and $\delta=\lambda_{p_B}-\lambda_l$.
With $E_\bullet$ the source flag, set
$A=E_{a_{p_B}}$; it has codimension $\rho+\delta$ in $B$.
Choose a $p_B$-plane $R_B\subset A$ satisfying
$\dim(R_B\cap E_{a_i})\geq i$ for $1\leq i\leq p_B$, and let
$\Lambda_1$ range over the $l$-planes in $B$ containing $R_B$.
The conditions after $p_B$ are automatic because they all
have the bottom part $\lambda_l$. On the open locus where
$\dim(\Lambda_1\cap A)=p_B$, the mark is uniquely determined:
$R_B=\Lambda_1\cap A$. Resolve the prefix mark space and use the resulting
relative Grassmannian as the source model; in (1) just resolve $X$.

\smallskip
\noindent\emph{The two cuts.}
Over the smooth source and target mark bases consider the relative
Grassmannian of $k$-planes $\Lambda'\subset \Lambda_1\oplus H$ containing
$R_B+R$. The inclusion and a general map $f:B/A\to F_{b_j}$ define two
sections of the same rank-$\rho a$ bundle
$\operatorname{Hom}(\Lambda_1/R_B,(\Lambda_1\oplus H)/\Lambda')$. The old cut is
$\Lambda'=\Lambda_1\oplus \Lambda_2$. The new cut requires $R_B+R+f(\Lambda_1)\subset \Lambda'$.
In (2), a forced kernel
$h=\dim(\Lambda_1\cap A)-p_B$ costs $h(\delta+h)$ on the source
Grassmannian and saves $ha$ in the cut. In (1) take $h=0$ and
interpret its contribution as zero. An additional deficiency
$i$ of $\Lambda_1/(\Lambda_1\cap A)\to F_{b_j}/R$ costs
$i(a+L-\rho+h+i)$ by surjectivity of universal evaluation of $f$,
and saves $ia$. The net loss is therefore
\[
 h(\delta-a+h)+i(L-\rho+h+i),
\]
with the first term omitted in (1). It is positive on every
deficient stratum. The full-rank cut is a Grassmannian bundle over
an integral open base. Thus the section-cycle argument of
Lemma~\ref{nr:section-cycle} gives equal classes for the two
cuts, of dimension $N=km-|\lambda|-|\mu|$. The forgetful maps
into $G(k,V')$ have degree one: on the open of exact marks,
recover $\Lambda_1$ by projection and $\Lambda_2=\Lambda'\cap C$, then recover the
marks. In the new cut this open is attained: for fixed general $\Lambda_1$
and $(R,H)$, the incidence of a $\rho$-plane $T\subset F_{b_j}/R$
and an $s$-plane $\Lambda_2$ between the preimage of $T$ and $H$ is an
integral Grassmannian bundle over $G(\rho,F_{b_j}/R)$. Its open of
exact $\Lambda_2$ is nonempty, since $L\geq\rho$, and dominates that
Grassmannian. Thus for general $f$ an exact $\Lambda_2$ contains $f(\Lambda_1)$,
and $\Lambda_1\oplus \Lambda_2$ is in the new cut.

\smallskip
\noindent\emph{The exceptional locus of the projection.}
Choose general nested subspaces $B_1\subset B_0\subset B$, with
$\dim B_0=q$ and
\[
 q_1:=\dim B_1=(q-v)_+=(a-\lambda_l)_+<a .
\]
Choose a general injection $g:B_0\to C$ subject to $g(B_1)\subset F_{b_j}$
and to injectivity modulo $F_{b_j}$ on $B_0/B_1$. These choices are
possible since $\dim(C/F_{b_j})=s-j+v$.
Let $K$ be its graph and let $\pi:V'\to V=V'/K$.
At an exact center rank $\ell>0$, mark the $\ell$-plane
$J=\Lambda'\cap K$ and let $M\subset \Lambda_1\cap B_0$ be its $B$-projection.
Set $t=\dim(M\cap B_1)$. The incidence of $M$ costs
$\ell(a_l-q-l+\ell)=\ell(\mu_s+\ell)$ (including the
parameters for $M$). The $B_1$ condition costs $t(v-\ell+t)$
when $q\geq v$, and contributes zero when $q<v$ and $t=0$.
The condition $g(M)\subset H$ modulo $F_{b_j}$ costs $(\ell-t)v$.
These counts follow by varying $B_0$, then $B_1$, then the
map modulo $F_{b_j}$, with the marked source and target fixed. The
remaining $F_{b_j}$-components of $g$ are free before imposing the
injection open.

In the old split cut, let $e=\dim(g(M)\cap R)$.
The $e$ directions must project to $M\cap B_1$. Marking them
and requiring that they map into $R$ costs at least
$e(a+L-t+e)$. Containing $g(M)$ modulo $R$ then costs
$(\ell-e)a$ in the fiber of possible $\Lambda_2$. In the new cut,
instead let $e=\dim(J\cap(R_B+R+f(\Lambda_1)))$. Its $B$-directions
lie in $M\cap R_B\cap B_1$, of dimension at most $t$.
Their images must lie in $R+f(\Lambda_1)$, of codimension
$a+L-\rho+h+i$ in $F_{b_j}$. This costs at least
$e(a+L-\rho+h+i-t+e)$, including the parameters for the
$e$-plane. Containing the other center directions costs
$(\ell-e)a$ in the $\Lambda'$ fiber. Here $e=0$ in (1).
The counts in $F_{b_j}$ hold after fixing $f$ and the map modulo $F_{b_j}$;
the separate deficiency counts therefore still apply.

The projection graph fiber at exact rank $\ell$ parametrizes
$k$-planes containing $\pi(\Lambda')$ and has dimension $\ell m$.
Using $\mu_s+v+a=m$, the total loss relative to $N$ on the
old graph is at least
\[
 \ell^2-\ell t+t^2+e(L-t+e)>0,
\]
where strict positivity follows from $e(L-t+e)\geq-t^2/4$.
On the new graph the loss, in addition to the kernel losses
above, is at least
\[
 \ell^2-\ell t+t^2+e(L-\rho+h+i-t+e)
 \ \geq\ \ell^2-\ell t+3t^2/4\ \geq\ 2\ell^2/3 .
\]
All bounds apply simultaneously to general choices by the universal
incidence dimension estimates. Consequently the projection graph
cycle comparison of Lemma~\ref{nr:graph-cycle} has no exceptional
top component.

\smallskip
\noindent\emph{The class of the old image and the degree of the new map.}
The images of the two flags in $V$, completed arbitrarily, give
Schubert conditions $\lambda,\mu$, whether or not the flags are opposite.
Their entire intersection is covered by the old graph: inside
a given $\Lambda$, choose nested subspaces witnessing the active
rank conditions for each flag, then lift the resulting $l$- and
$s$-planes separately to $\Lambda_1$ and $\Lambda_2$ and take $\Lambda'=\Lambda_1\oplus \Lambda_2$. Then $\pi(\Lambda')\subset\Lambda$, even if the
two chosen planes downstairs overlap. Every component of the
intersection has dimension at least $N$, so the strict
exceptional bound leaves only the closure of the image off the
center. The old image has a dense exact locus where
$\Lambda_1\cap B_0=\Lambda_2\cap g(B_0)=0$. In fact $H/F_{b_j}$ can be taken
disjoint from $g(B_0)$ modulo $F_{b_j}$, since the dimensions there
are $s-j$ and at most $v$; for a fixed exact mark this is an
open condition on $g$. Then $\Lambda_2\cap g(B_0)=\Lambda_2\cap g(B_1)=0$
is possible since $q_1<\dim(F_{b_j}/(\Lambda_2\cap F_{b_j}))=a$.
The two intersections with the flag supports recover the split
pieces on this open, proving degree one. At such an exact split
point the tangent equations for the two Schubert varieties restrict
independently to $\operatorname{Hom}(\pi(\Lambda_1),V/\Lambda)$ and
$\operatorname{Hom}(\pi(\Lambda_2),V/\Lambda)$: each active flag
intersection is contained in its own split piece. The Schubert
varieties are smooth on their exact cells, so the intersection
is generically transverse. Hence the old graph pushes forward
to $\sigma_\lambda\sigma_\mu$ with multiplicity one.

For the new cut choose the same disjointness modulo $F_{b_j}$ and
$\Lambda_1\cap B_0=0$. In (2) also choose $B_1\cap(\Lambda_1+A)=0$, possible
because $\Lambda_1+A$ has codimension $\delta$ and $q_1<a\leq\delta$.
Thus the values of $f$ on the free source directions and on
$B_1$ can be prescribed independently. Using the exact-target
incidence above, choose an exact $\Lambda_2$ with
$f(\Lambda_1)\subset \Lambda_2\cap F_{b_j}$, $f|_{B_1}$ injective and
$f(B_1)\cap \Lambda_2=0$; the last condition uses $q_1<a$.
These opens occur for general parameters by that incidence and
universal evaluation, for instance with $\Lambda'=\Lambda_1\oplus \Lambda_2$.
From the image $\Lambda$, recover $\Lambda_2$ by intersecting with
$\pi(C)$, then recover $R,H$. Two lifts in $B\oplus H$ can
differ only by the part of $K$ over $B_1$. For two admissible
lifts the differences in their $B$-coordinates must map under
$f$ into $\Lambda_2$, hence are zero. The new graph also has degree
one. Its image is integral and has the desired class by the
graph-cycle comparison.

\smallskip
\noindent\emph{The linear equations of the image.}
Set $F=B\oplus F_{b_j}$, and let $N_f$ be the square-zero map which
is $f$ on $B$ and zero on $C$. On the dense open where
$\Lambda'$ surjects onto $H/F_{b_j}$, the space $\Lambda'\cap F$ has rank $l+j$,
is $N_f$-invariant, and its volume wedge is killed by the
exterior derivation of $N_f$ (its trace there is zero). Pair
the derivation with a functional on $\bigwedge^{l+j}F$ that
annihilates wedges having a factor in
$(K\cap F)+f(B_1)$. The resulting form descends to $\pi(F)$,
because $N_f(K\cap F)\subset f(B_1)$. Extend it to $V$ and
wedge with an element of $\bigwedge^{s-j}(\pi(F)^\perp)$,
where $\pi(F)^\perp\subset V^*$ denotes the annihilator.
It is a linear Pl\"ucker equation on the new image, first
on the dense open and hence on the closure.

For the witness, take a Pl\"ucker line in the source with members $\Lambda_1=S_*+L'$,
where $L'\subset A_2=\langle v_1,v_2\rangle$ and
$\dim S_*=l-1$. In (1) one may fix the rank $l-1$ prefix and
vary its extensions in $B$, using $\lambda_l<m$; in (2) use
the extensions of a fixed $R_B$. Choose the hull $S_*+A_2$
disjoint from $B_0$, possible since $a_l-q=l+\mu_s\geq l+1$.
In (2) its free directions modulo $A$ may be taken independent
of $B_1$, since $q_1+\rho+1\leq\rho+\delta$.
Choose $f$ injective modulo $R$ on the free directions of this
hull together with $B_1$, using $a+L\geq q_1+\rho+1$.
Write $u_i=f(v_i)$. Choose a $(j-1)$-plane $F'_{j-1}\subset F_{b_j}$
containing $R+f(S_*)$ and disjoint from $f(A_2)+f(B_1)$.
The choices are possible since $L\geq\rho$ and $q_1<a$.
Choose a complement $Z$ to $F_{b_j}$ in $H$, projecting injectively
modulo $\pi(F)$. With $S_*+F'_{j-1}+Z$ fixed, the following four
two-planes produce points of the new image:
\[
 \langle u_1,u_2\rangle,\quad
 \langle v_1,u_1\rangle,\quad
 \langle v_2,u_2\rangle,\quad
 \langle v_1+v_2,u_1+u_2\rangle .
\]
They avoid the center; the containment condition follows by
taking the corresponding source subspace (any one-dimensional subspace of $A_2$ for
the first point). Choose the paired functional nonzero on
the wedge of $S_*+F'_{j-1}+\langle u_1,u_2\rangle$, which survives
modulo $(K\cap F)+f(B_1)$, and the $(s-j)$-form nonzero on
$\pi(Z)$. Contracting the equation along the fixed slice gives
a nonzero skew mixed block between $\langle v_1,v_2\rangle$
and $\langle u_1,u_2\rangle$, because $N_f(v_i)=u_i$,
$N_f(u_i)=0$ and the derivation kills the fixed volume wedge
inside $F$. The four test points force the mixed block of
every decomposable equation to be zero by
Lemma~\ref{nr:skew}. The linear Pl\"ucker equations therefore
cannot be spanned by decomposable forms.
Lemma~\ref{nr:equations} excludes any ambient maximal torus
and in particular any projected Richardson presentation.
\end{proof}

\begin{Ex}
In $G(5,14)$, take $\lambda=(4,2)$ and $\mu=(5,5,2)$. The initial
block $(5,5)$ of $\mu$ has length $L=2$, equal to the length $l$ of
$\lambda$. By Theorem~\ref{nr:constant-block}(1), the product
$\sigma_\lambda\sigma_\mu$ has a $27$-dimensional integral
representative that is not a projected Richardson variety.

In $G(6,16)$, take $\lambda=(8,6,2)$ and $\mu=(6,4,2)$. The terminal
block of $\lambda$ has length $u=1$ and the initial block of $\mu$
has length $L=1$ and value $b=6$. Since $m-b=10-6=4=\lambda_2-\lambda_3$,
Theorem~\ref{nr:constant-block}(2) gives a $32$-dimensional integral
representative of $\sigma_\lambda\sigma_\mu$ that is not a projected
Richardson variety.
\end{Ex}

\begin{Prop}[Constant blocks with rank drop]\label{nr:block-drop}
Let $\lambda,\mu$ have positive lengths $l,s$ in the $k$ by $m$
rectangle, with $0<\lambda_l,\mu_s<m$ and
$d=l+s-k$ satisfying $1\leq d<l$. Suppose that $\mu$
has a constant block of length $L$ at level $b<m$, that
$\lambda_{k-s}<m$, and that $\lambda_{k-s+1}+b\leq m$. Either of the
following suffices for $\sigma_\lambda\sigma_\mu$ to have an
integral representative in $G(k,m+k)$ whose stabilizer contains
no ambient maximal torus:
\begin{enumerate}
\item $L\geq l$;
\item the terminal block of $\lambda$ has length $u<l$, with
$d<u\leq L$ and $m-b\leq\lambda_{l-u}-\lambda_l$.
\end{enumerate}
In particular the representative is not projected Richardson.
\end{Prop}

\begin{proof}
We use the marked Schubert varieties in the proof of
Theorem~\ref{nr:constant-block}. Let $a_i=m+i-\lambda_i$ and
$b_i=m+i-\mu_i$ be the pivots of the two partitions. Let $B,C$
have dimensions $a_l,b_s$, with flags $E_\bullet,F_\bullet$,
respectively. Let $X\subset G(l,B)$ and $Y\subset G(s,C)$ be the
Schubert loci with incidences at steps $a_i$ and $b_i$, respectively.
In (1) use the Cohen--Macaulay source Schubert variety $X$ itself and
take $R_B=A=0$ and $\rho=l$. In (2) set $\rho=u$, $p_B=l-u$ and
$\delta=\lambda_{p_B}-\lambda_l$. As in the proof of
Theorem~\ref{nr:constant-block}, set $A=E_{a_{p_B}}$ and mark a
$p_B$-plane $R_B\subset\Lambda_1\cap A$ satisfying
$\dim(R_B\cap E_{a_i})\geq i$ for $1\leq i\leq p_B$. On the
open locus where $\dim(\Lambda_1\cap A)=p_B$, this is just
$R_B=\Lambda_1\cap A$. We use the resolved marked source from that
proof. Then $\operatorname{codim}_B A=\rho+\delta$. In both cases
$\Lambda_1$ is the $l$-plane in $B$ containing $R_B$.
For the target, let $j$ be the last row of the chosen block and
$p_C=j-L$. For $\Lambda_2$ in the Schubert cell of $Y$, take
$R=\Lambda_2\cap F_{b_{p_C}}$ (or $R=0$ if $p_C=0$),
and $H=\Lambda_2+F_{b_j}$. Use the resolved closure of this space of pairs
$(R,H)$, as in the proof of Theorem~\ref{nr:constant-block}. Set
\[
\begin{gathered}
 q=a_l+b_s-n=m+d-\lambda_l-\mu_s,\quad
 a=m-b,\quad v=b-\mu_s,\quad z=s-j .
\end{gathered}
\]
Thus $\dim H=s+a$, $\dim(F_{b_j}/R)=a+L$ and $\dim(H/F_{b_j})=z$.
Set $\tau=\min(d,z)$ and $\eta=d-\tau$.

\smallskip
\noindent\emph{The marked center.}
In $V'=B\oplus C$ choose general $B_1\subset B_0\subset B$ of
dimensions $q_1=q-v-\tau=a+\eta-\lambda_l$ and $q$, respectively.
Choose a general injection $g:B_0\to C$ with $g(B_1)\subset F_{b_j}$
and with $\bar g:B_0/B_1\to C/F_{b_j}$ injective. The assumptions give
$q-v=a+d-\lambda_l\geq d$ and $v+\tau\leq\dim(C/F_{b_j})$, so such
choices exist. Let $K$ be the graph of $g$ and $\pi:V'\to V=V'/K$
the quotient. In (2) the general $B_1$ avoids $A$, since
$q_1\leq a+d-\lambda_l<\rho+\delta$.

In addition to the source and target marks, choose
$L_0\in G(d,\Lambda_1\cap B_0)$ with $g(L_0)\subset H$, and write $\ell$
for its graph. This marked base is integral of dimension
$\dim X+\dim\{(R,H)\}-db$. We give the dimension and genericity
argument. In the universal incidence, choose $L_0\subset \Lambda_1$ and
then $B_0$ containing it, a net cost of $d\mu_s$ by the source
count in Theorem~\ref{nr:tall-rectangle}. For
$t=\dim(L_0\cap B_1)$, choosing $B_1$ costs $t(v+\tau-d+t)$,
and the condition modulo $F_{b_j}$ on $g(L_0)$ costs $(d-t)v$.
The total cost is $db+t(t-\eta)$. Necessarily $t\geq\eta$:
this is immediate if $\eta=0$, and otherwise follows from
$\dim(H/F_{b_j})=\tau$. In particular $t>\eta$ has strict loss.
The locus $t=\eta$ in the universal incidence is irreducible:
over the source and target marks and $L_0\subset \Lambda_1\subset B$,
one chooses $B_0\supset L_0$, a fixed-intersection Schubert
stratum of $B_1$, and then the injection open in a linear
bundle of maps satisfying the condition modulo $F_{b_j}$. The
$F_{b_j}$-components remain free. This description is smooth over
the smooth locus of the source marks.

For fixed $H$, the generic $B_H=g^{-1}(H)$ has dimension
$q-v$, and is general relative to the source flag. Indeed, one
can first choose a general $B_H$, then choose nested
$B_1\subset B_H\subset B_0$, and map $B_H/B_1$ into $H/F_{b_j}$ by
$\bar g$, with the other $v$ directions independent modulo $H/F_{b_j}$.
In (1) the fiber of source marks over such $H$ is the
$d$-plane incidence for $\Lambda_1\cap B_H$ from
Theorem~\ref{nr:tall-rectangle}, with rectangle width $b$:
$a_l-l-\dim B_H+d=b$, and $\lambda_{k-s+1}+b\leq m$
ensures nonemptiness. In (2) the generic $B_H$ avoids $A$
because $\dim B_H=a+d-\lambda_l<\rho+\delta$.
The fiber is then the Grassmann tower choosing the prefix,
$L_0\subset B_H$, and an extension $\Lambda_1\supset R_B+L_0$.
In each case the good fibers are geometrically integral of
dimension $\dim X-db$. The universal locus of bad $H$ in
the minimal-$t$ incidence above is a proper closed complement
of an open; after choosing general center parameters it still
has dimension below the expected dimension. The same is true
of the other $t$ strata by their strict losses. The marked
base is the section locus on the product of the source marks,
target marks and $G(d,B_0)$ given by $L_0\to B/\Lambda_1$ and
$g(L_0)\to C/H$, of the claimed expected codimension.
It has one component dominating the good target open and no
other component by the dimension bound for a section locus.
Generic smoothness of the universal minimal-$t$ incidence
over the parameters gives generic reducedness. The ambient is
Cohen--Macaulay, so Lemma~\ref{nr:section-cycle} gives the
asserted integrality.

\smallskip
\noindent\emph{The two cuts and the exceptional locus.}
On this base choose $\Lambda'\in G(l+s,\Lambda_1\oplus H)$ containing
$R_B+R+\ell$. This fixed sum is direct: if a vector of $\ell$
has $B$-coordinate in $R_B$ and $C$-coordinate in $R$,
its $B$-coordinate belongs to $B_1\cap A=0$ (or to $R_B=0$
in (1)). Compare $\Lambda_1\subset \Lambda'$ and $f(\Lambda_1)\subset \Lambda'$, with
$f:B/A\to F_{b_j}$ general. Both are sections of
$\operatorname{Hom}(\Lambda_1/R_B,(\Lambda_1\oplus H)/\Lambda')$ of rank $\rho a$.
In the new cut the fixed space $R_B+R+f(\Lambda_1)$ is again disjoint
from $\ell$ by the same argument, with $R+f(\Lambda_1)\subset F_{b_j}$.
The source and map deficiencies of Theorem~\ref{nr:constant-block}
have net losses
\[
 h(\delta-a+h)+i(L-\rho+h+i),
\]
where $h=\dim(\Lambda_1\cap A)-p_B$ in (2), and the first term is
omitted and $h=0$ in (1). These counts still apply with the center
marks: choose $\Lambda_1$ in its $h$ stratum before choosing $L_0$ and
the center parameters, and evaluate $f$ after all those marks
are fixed. In the old cut $\Lambda'=\Lambda_1\oplus \Lambda_2$ must have
$R+g(L_0)\subset \Lambda_2$. If $e=\dim(g(L_0)\cap R)$, mark its
preimage in $L_0\cap B_1$. The free $F_{b_j}$-components of $g$
give the cost $e(a+L-t+e)$ including this mark, whereas the
fiber of $\Lambda_2$ gains $ea$. The net loss $e(L-t+e)$ is strict
for $e>0$, since $t\leq d<L$.
The nondeficient opens are Grassmann bundles over integral
opens of the marked base, and are nonempty (see the exact
choices below). Thus the cuts are integral and equal as Chow
cycles by Lemma~\ref{nr:section-cycle}, with common dimension
\[
 N=\dim X+\dim Y-db-da=km-|\lambda|-|\mu|.
\]
On the exact opens below the marks are recovered from
$(\ell,\Lambda')$: take $\Lambda_1=\operatorname{pr}_B \Lambda'$, $\Lambda_2=\Lambda'\cap C$,
then recover the prefix and target marks. Hence the two equal
cycles push with degree one to the smooth marked space
$(\ell,\Lambda')$, $\ell\in G(d,K)$, $\ell\subset \Lambda'$.

Pull back to the smooth marked graph of
Theorem~\ref{nr:tall-rectangle}, which adds a $k$-plane
$\Lambda\supset\pi(\Lambda')$ and has fiber dimension $(x-d)m$
when $x=\dim(\Lambda'\cap K)$. To bound the strata with $x>d$,
mark the $B$-projection $M\subset \Lambda_1\cap B_0$ of the center
intersection and then $L_0\subset M$. Write $t=\dim(M\cap B_1)$.
The net cost of $M$ and the conditions on the center is
\[
 x(\mu_s-d+x)+t(v+\tau-x+t)+(x-t)v
   =x(b-d+x)+t(\tau-x+t).
\]
Here the first term comes from the same universal $x$-plane
count, the second from choosing $B_1$, and the third from
$g(M)\subset H$ modulo $F_{b_j}$. The mark $L_0$ adds at most
$d(x-d)$ dimensions. Containing the graph of $M$ in the new
cut costs $la$ because it is disjoint from the fixed part, as
above. In the old cut, requiring $\Lambda_2$ to contain $g(M)$
costs $(x-e)a$ after the independent cost $e(a+L-t+e)$ for
the overlap with $R$. Here $t\leq\rho\leq L$: in (2) use
$B_1\cap A=0$ and $M\subset \Lambda_1$. The old overlap therefore
only increases the loss. The new deficiency penalties also
remain independent. The loss relative to $N$ on either graph
is at least
\[
 (x-d)^2+t(\tau-x+t).
\]
If $\tau=d$ this is at least $3(x-d)^2/4$; otherwise
$\tau=z$, so $x-t\leq\tau$ and the second term is nonnegative.
These universal bounds apply simultaneously for general
parameters. Lemma~\ref{nr:graph-cycle} now identifies the
pullbacks with equal multiplicity-one strict-transform cycles.

\smallskip
\noindent\emph{The class of the image.}
Take good exact target marks and $\Lambda_1\cap B_0=L_0$ with
$\dim(L_0\cap B_1)=\eta$. These conditions are attainable:
after choosing an exact source for $B_H$ the $v$ additional
directions in $B_0/B_H$ can avoid $\Lambda_1$ modulo $B_H$, since
$a_l-\dim(\Lambda_1+B_H)=b\geq v$. In (2) one can also choose
$R_B\cap B_0=0$ and $(\Lambda_1+A)\cap B_H=L_0$. In fact a general
$B_0$ avoids a fixed $R_B$ since
$a_l-q-p_B=\rho-d+\mu_s$, and the free extension directions
have enough room independently modulo $R_B+B_0$ and modulo
$A+B_H$, the latter having codimension
$\rho-d+\delta-a+\lambda_l$. These are intersecting nonempty
opens of the same extension Grassmannian.

For the old cut take $\Lambda_2$ exact, containing $R+g(L_0)$ and
meeting $g(B_0)$ exactly in $g(L_0)$. The exact-target
condition is attainable: a general $d$-plane $T\subset H$
with $\dim(T\cap F_{b_j})=\eta$ and $T\cap R=0$ is contained in
an exact $\Lambda_2$ extending $R$. Indeed, over this stratum of
$T$ the incidence of all $\Lambda_2$ containing $R+T$ is a
Grassmann bundle, and the exact open is nonempty by
choosing exact $\Lambda_2$ first and then such a $T\subset \Lambda_2$.
The type of $T=g(L_0)$ is precisely this type. After
prescribing it, choose the remaining $g(B_1)$ directions
to avoid $\Lambda_2\cap F_{b_j}$, possible since $q_1-\eta=a-\lambda_l<a$.
As $B_H=B_1+L_0$, the desired avoidance follows.
The two outer intersections of the old output recover
$\Lambda_1,\Lambda_2$ and their common $d$-plane, hence recover $\Lambda'$ and
$\ell$. The entire intersection of the two projected flag
conditions is covered by the old graph: for any output in
that intersection, choose the nested witnesses $\Lambda_1,\Lambda_2$ to
its two sets of rank bounds and choose a $d$-plane in
their common intersection downstairs. The split $\Lambda'=\Lambda_1\oplus \Lambda_2$
and this center mark lift the output to the graph. The
closures of the source and target markings permit these
choices even at nonexact points. The strict exceptional
bound and the intersection dimension lower bound show
that this intersection has proper dimension and integral
reduced support. Lemma~\ref{nr:twoflag-reduced} therefore
gives the product class with multiplicity one.

For the new cut the same source choices allow independent
prescriptions for $f$ on the free source directions and on
$B_H$ outside $L_0$. In (2) this uses $(\Lambda_1+A)\cap B_H=L_0$.
Use the exact-target incidence of
Theorem~\ref{nr:constant-block} to choose $\Lambda_2$ exact
with $R+f(\Lambda_1)\subset \Lambda_2$, $f|_{B_H}$ injective and
$\Lambda_2\cap f(B_H)=f(L_0)$. The last condition uses
$\dim F_{b_j}/(\Lambda_2\cap F_{b_j})=a>\dim B_H-d=a-\lambda_l$.
Take $\Lambda'$ to be the sum of $\Lambda_2$, $\ell$ and a complement
to $L_0$ in $\Lambda_1$ containing $R_B$. Its image has rank $k-s$
in $B/B_0$, so $\Lambda_2=\Lambda\cap\pi(C)$, regarded in $C$.
This recovers $R,H$ and hence $B_H$.
The intersection $\Lambda_2\cap f(B_H)$ recovers $L_0$.
Two admissible lifts of a vector of $\Lambda$ in $B\oplus H$
differ by a graph vector over $B_H$ whose $f$-value lies in
$\Lambda_2$, hence by an element of $\ell$. Thus the new graph also
has degree one, and its integral image represents the product.

\smallskip
\noindent\emph{The linear equations of the image.}
Set $F=B\oplus F_{b_j}$, $U=\pi(F)$ and $Q=f(B_1)\subset U$.
The codimension of $U$ in $V$ is $z-\tau$.
The map $N_f$ given by $f$ on $B$ and zero on $C$ induces
a square-zero map on $U/Q$ because
$N_f(K\cap F)\subset f(B_1)$. On the dense exact open,
$\Lambda'\cap F$ is invariant under $N_f$, has rank $l+j$, and
meets $K$ in the graph of $L_1=L_0\cap B_1$, of rank $\eta$.
Its image in $U$ contains $f(L_1)\subset Q$. Thus its
image in $U/Q$ has rank at most $l+j-2\eta$. Pair the
exterior derivation of $N_f$ in this degree with a
functional, pull back to $U$, and wedge with an $\eta$-form.
Extend the resulting form to $V$ and wedge with a
$(z-\tau)$-form annihilating $U$ in each argument. This is
a linear Pl\"ucker equation: the truncated image of the
invariant plane has volume wedge killed by the derivation,
with the wedge already zero if the rank is smaller. The
extra directions in $\Lambda$ are accounted for by the
two indicated wedges. A zero-degree factor is interpreted
as the scalar $1$.

To detect the obstruction, fix good $(R,H)$ and a source
Pl\"ucker line retaining $L_0$, with hull $S_*\oplus A_2$,
$\dim S_*=l-1$ and $\dim A_2=2$. In (1) take the prefix
line for $B_H$ from Theorem~\ref{nr:tall-rectangle}
with rectangle width $b$: the fixed prefix hull can be
chosen disjoint from $B_0$ since $a_l-q=k-s+\mu_s\ge k-s+1$.
The adapted $L_0\subset B_H$ meets the general $B_1$ in
rank $\eta$. In (2) take a line of free extensions with
$R_B+L_0$ retained. The $\rho+1-d$ additional hull directions
can have independent images both modulo $R_B+B_0$ and
modulo $A+B_H$ by the capacities above. In both cases the
hull meets $B_0$ only in $L_0$. Choose $f$ injective modulo
$R$ on the free hull together with $B_1$ (in $B/A$);
their sum has dimension $\rho+1+q_1-\eta\leq a+L$.

Write $L_0=L_1\oplus L_2$, and choose a complement $Z$ to
$F_{b_j}$ in $H$ containing $g(L_2)$. A complement $Z_0$ to
$g(L_2)$ in $Z$ projects injectively modulo $U$.
For a basis $v_1,v_2$ of $A_2$, set $u_i=f(v_i)$ and
$D_2=\langle u_1,u_2\rangle$. Choose a $(j-1)$-plane $F'_{j-1}$
in $F_{b_j}$ containing $R+f(S_*)$, meeting $f(B_1)$ exactly
in $f(L_1)$ and avoiding $D_2$ modulo $f(B_1)$.
This is possible since $L\geq\rho$ and
$\dim(F_{b_j}/f(B_1))=j+\lambda_l-\eta\geq j+1-\eta$.
Fix the sum of a complement to $L_0$ in $S_*$, $\ell$,
$F'_{j-1}$ and $Z$. Adding $D_2$, $\langle v_i,u_i\rangle$
($i=1,2$), or $\langle v_1+v_2,u_1+u_2\rangle$ gives
points of the new cut. For $D_2$ use either of the two prescribed source subspaces in
$A_2$. The fixed part of their intersection with $F$ is
a complement to $L_1$ in $S_*$, the graph of $L_1$, and
$F'_{j-1}$: the $L_2$ directions are recovered using $g(L_2)$
in $Z$. Modulo the graph and $Q$ the fixed rank is
$l+j-2\eta-2$, and the variable four directions remain
independent modulo it. Choose the functional to detect
its volume wedge with $u_1\wedge u_2$. Choose the other
forms to detect $f(L_1)$ and $\pi(Z_0)$, respectively.
Contraction along the full fixed slice then gives a
nonzero alternating mixed block: the derivation kills the
fixed volume and sends $v_i$ to $u_i$. The four test points
and Lemmas~\ref{nr:skew} and~\ref{nr:equations} exclude
an ambient maximal torus.
\end{proof}

\begin{Ex}
In $G(4,10)$, take $\lambda=(5,2,2)$ and $\mu=(3,3)$.
Here $d=1$, the terminal block of $\lambda$ has length $u=2$,
and the block of $\mu$ has length $L=2$ and value $b=3$.
Since $d<u\leq L$ and $m-b=6-3=\lambda_1-\lambda_3$,
case (2) of Proposition~\ref{nr:block-drop} applies even though
$\mu$ has fewer parts than $\lambda$. Thus $\sigma_\lambda\sigma_\mu$
has a nine-dimensional integral representative that is not a
projected Richardson variety.

In the Schubert expansion, the terms indexed by $(6,5,4)$ and
$(6,5,3,1)$ occur by the Littlewood--Richardson rule, with reading
words $1\mid211\mid22$ and $1\mid211\mid2\mid2$, respectively,
using $\lambda$ as the inner shape.
\end{Ex}

\subsection{An adjacent two-row factor}

We next consider a two-row partition of the form $(b+1,b)$,
where $b$ is a nonnegative integer. The strict inequality in the
following theorem is imposed in the original Grassmannian. If equality occurs after passing to a smaller ambient space, we treat that case separately.

\begin{Thm}\label{nr:adjacent}
Let $m=n-k$, let $k\geq2$, and let $0\leq b$ satisfy $b+1<m$.
Let $\mu$ be a partition in the $k\times m$ rectangle.
If the Schubert expansion of
\[
             \sigma_{b+1,b}\sigma_\mu\in A^*(G(k,n))
\]
has at least two nonzero terms, then this class has an integral
representative which is not preserved by any maximal torus of
$\operatorname{GL}(V)$.  In particular, it is not a projected Richardson
variety in any ambient basis.
\end{Thm}

First suppose that the moving two-plane is not forced to contain a fixed one-dimensional subspace. Throughout the next three statements, $k\geq3$, $0\leq b\leq m-2$, and $\mu_k=0$.
Choose a basis $e_1,\ldots,e_n$ of $V$ and set
\[
 F_{m+2-b}=\langle e_1,\ldots,e_{m+2-b}\rangle,
 \qquad
 G_j=\langle e_{n-j+1},\ldots,e_n\rangle.
\]
Let $\Sigma_\mu=\Sigma_\mu(G_\bullet)$ and write $b_i=m+i-\mu_i$ for the pivots of $\mu$. Write
\[
 \mathcal J=
 \{(\Lambda',\Lambda):\Lambda'\in G(2,F_{m+2-b}),\ \Lambda\in\Sigma_\mu,\ \Lambda'\subset \Lambda\},
 \qquad
 \pi(\Lambda',\Lambda)=\Lambda',\quad q(\Lambda',\Lambda)=\Lambda.
\]
All incidences are given their usual Schubert scheme structures.
Set $u=\mu_{k-1}$ and $F_{m+1-b-u}=F_{m+2-b}\cap G_{n-1-u}$. Let
$Z=\{\Lambda'\in G(2,F_{m+2-b}):\dim(\Lambda'\cap F_{m+1-b-u})\geq1\}$ and, for an alternating
form $\omega$ on $F_{m+2-b}$, let
$\mathcal D_\omega=\{(\Lambda',\Lambda)\in\mathcal J:\omega|_{\Lambda'}=0\}$.

\begin{Lem}\label{nr:adjacent-marked}
Suppose that $\sigma_{b+1,b}\sigma_\mu\neq0$. Then $\mathcal J$ is an integral Cohen--Macaulay variety of dimension
$km-2b-|\mu|$, and
\[
 \pi(\mathcal J)=Z,
 \qquad \dim F_{m+1-b-u}=m+1-b-u.
\]
The map $q$ is an isomorphism over the locus $\dim(\Lambda\cap F_{m+2-b})=2$.
For $\mathcal L=\pi^*\mathcal O_{G(2,F_{m+2-b})}(1)$, one has
\begin{equation}\label{nr:adjacent-cycle}
             q_*\bigl(c_1(\mathcal L)\cap[\mathcal J]\bigr)
                =\sigma_{b+1,b}\sigma_\mu.
\end{equation}
Finally, there is a fixed $(k-2)$-plane $F_{k-2}$ disjoint from $F_{m+2-b}$ such that
$(\Lambda',F_{k-2}\oplus \Lambda')\in\mathcal J$ for every $\Lambda'\in Z$.
\end{Lem}

\begin{proof}
In $\operatorname{Fl}(2,k;V)$, the condition $\Lambda'\subset F_{m+2-b}$ is a Schubert
condition for the initial coordinate flag, while the condition
$\Lambda\in\Sigma_\mu(G_\bullet)$ is an opposite Schubert condition.  Their
intersection is a Richardson variety.  It is therefore integral and
Cohen--Macaulay, and has the stated expected dimension.  Nonemptiness
also follows from the assumed nonvanishing.

Since $\dim(\Lambda\cap G_{n-1-u})\geq k-1$, every marked $\Lambda'$ meets $F_{m+1-b-u}$.
For the converse, take
\[
                     F_{k-2}
                      =G_{k-2}=\langle e_{m+3},\ldots,e_n\rangle.
\]
This space is disjoint from $F_{m+2-b}$.  For $i\leq k-2$, the step
$G_{b_i}$ contains $G_i$, and $F_{k-2}$ already supplies the required
$i$ dimensions.  The condition for $i=k-1$ is supplied by $F_{k-2}$ together
with a one-dimensional subspace in $\Lambda'\cap F_{m+1-b-u}$; the last condition is automatic.  Hence
$F_{k-2}\oplus \Lambda'\in\Sigma_\mu$, which proves both the image assertion and
the final assertion.  The formula for $\dim F_{m+1-b-u}$ follows from the opposite
coordinate positions.  On $\dim(\Lambda\cap F_{m+2-b})=2$, the inverse to $q$ is
$\Lambda\mapsto(\Lambda\cap F_{m+2-b},\Lambda)$.

For the cycle computation, first omit the partner condition and write
\[
 \mathcal I_{F_{m+2-b}}=\{(\Lambda',\Lambda):\Lambda'\in G(2,F_{m+2-b}),\ \Lambda'\subset \Lambda\in G(k,V)\}.
\]
A decomposable two-form on $F_{m+2-b}$ has kernel $F_{m-b}$ of dimension $m-b$.
Its hyperplane divisor on $G(2,F_{m+2-b})$ is $\{\Lambda':\Lambda'\cap F_{m-b}\neq0\}$.
The inverse image of this divisor in $\mathcal I_{F_{m+2-b}}$ maps birationally
onto $\Sigma_{b+1,b}(F_{m-b}\subset F_{m+2-b})$.  Thus its pushforward is
$\sigma_{b+1,b}$.  Intersecting with the opposite partner condition
and applying the operational projection formula gives
\eqref{nr:adjacent-cycle}; equivalently, this is the section-cycle
calculation of Lemma~\ref{nr:section-cycle}.
\end{proof}

\begin{Prop}\label{nr:adjacent-square}
If $\mu_{k-1}\leq m-b-2$, then
$\sigma_{b+1,b}\sigma_\mu$ has an integral representative with no
ambient maximal torus.  No multiple-term hypothesis is needed here.
\end{Prop}

\begin{proof}
Use the fixed $(k-2)$-plane $F_{k-2}$ supplied by
Lemma~\ref{nr:adjacent-marked}; that lemma also gives $\dim F_{m+1-b-u}\geq3$.  Choose a
four-dimensional subspace $F_4\subset F_{m+2-b}$ with
$\dim(F_4\cap F_{m+1-b-u})\geq3$.  Then $G(2,F_4)\subset Z$.  For a general
$\omega\in\bigwedge^2F_{m+2-b}^*$, the divisor
\[
             \mathcal D_\omega=\{(\Lambda',\Lambda)\in\mathcal J:
                                      \omega|_{\Lambda'}=0\}
\]
is integral by Bertini's irreducibility theorem: its defining linear
system is base-point-free and has image $Z$ of dimension at least four.
Choose $\omega$ also so that $\omega|_{F_4}$ is nondegenerate.  The
section $\Lambda'\mapsto(\Lambda',F_{k-2}\oplus \Lambda')$ meets $\mathcal D_\omega$, so this
divisor meets the isomorphism locus of $q$.  Consequently
$X=q(\mathcal D_\omega)$ is integral and, by
\eqref{nr:adjacent-cycle}, represents the required product.

To show that the resulting variety is not projected Richardson, we construct a linear equation on the whole variety. Choose
$\eta\in\bigwedge^{k-2}(V/F_{m+2-b})^*$ with $\eta(F_{k-2})=1$, and extend
$\omega$ to a two-form $\widetilde\omega$ on $V$ which vanishes
when one argument lies in $F_{k-2}$.  Then
\begin{equation}\label{nr:adjacent-witness}
                         \eta\wedge\widetilde\omega\in I_1(X).
\end{equation}
Indeed, on any marked $\Lambda$ the factors of $\eta$ vanish on $\Lambda'$, so
evaluation factors through $\omega|_{\Lambda'}=0$.
Contract $I_1(X)$ along a volume of $F_{k-2}$ and restrict to $F_4$.
Every contracted form vanishes on
$\{\Lambda'\in G(2,F_4):\omega|_{\Lambda'}=0\}$, because every $F_{k-2}\oplus \Lambda'$ is in
$X$.  This quadric spans its Pl\"ucker hyperplane, so the image of the
contraction is the one-dimensional subspace $\mathbb C(\omega|_{F_4})$; the witness
\eqref{nr:adjacent-witness} makes the image nonzero.  Contraction and
restriction preserve decomposability, whereas this one-dimensional subspace contains no
nonzero decomposable form.  Lemma~\ref{nr:equations} excludes an
ambient maximal torus.
\end{proof}

\begin{Ex}
Take $k=4$, $m=5$, $b=1$, and $\mu=(3,2,1)$.
The product $\sigma_{2,1}\sigma_{3,2,1}$ in $G(4,9)$
is non-rigid by Proposition~\ref{nr:adjacent-square}, since
$\mu_3=1\leq 5-1-2$.
\end{Ex}

Next suppose that $\dim F_{m+1-b-u}=2$. In this case we choose the hyperplane through the vertex of $Z$.

\begin{Prop}\label{nr:adjacent-vertex}
If $\mu_{k-1}=m-b-1$, then
the Richardson class $\sigma_{b+1,b}\sigma_\mu$ is not rigid.
\end{Prop}

\begin{proof}
Use the fixed plane $F_{k-2}$ and the notation $u=\mu_{k-1}$ from Lemma~\ref{nr:adjacent-marked}.
Here $\mu_{k-1}\geq1$, $\dim F_{m+2-b}=m-b+2$, $\dim G_{n-1-u}=k+b$, and $F_{m+1-b-u}=F_{m+2-b}\cap G_{n-1-u}$ has
dimension two.  The variety
$Z=\{\Lambda'\in G(2,F_{m+2-b}):\Lambda'\cap F_{m+1-b-u}\neq0\}$ has dimension $m-b+1$ and vertex
the point $\Lambda'=F_{m+1-b-u}$.
Set
\[
 q_0=\#\{i\leq k-2:\mu_i>\mu_{k-1}\},\qquad
 \Delta=\sum_{i=1}^{k-2}(\mu_i-\mu_{k-1}),\qquad
 f=(k-2)(b+1)-\Delta.
\]
We record the fibers over and away from the vertex, since omitting
this calculation could introduce an unwanted divisor component.

For $\Lambda'\neq F_{m+1-b-u}$, write $M=\Lambda'\cap F_{m+1-b-u}$.  A point above $\Lambda'$ is uniquely
$\Lambda=\Lambda'+K$, where $K\subset G_{n-1-u}$ is a $(k-1)$-plane containing $M$.
The conditions with $\mu_i=\mu_{k-1}$ are automatic.  Let $b_i=m+i-\mu_i$ be the pivots of $\mu$. All active steps
$G_{b_i}$, $i\leq q_0$, lie in $G_{n-3-u}$, which is
disjoint from $F_{m+1-b-u}$.  The remaining conditions on $K/M$ define the
Schubert variety of partition
\[
              (\mu_1-\mu_{k-1},\ldots,\mu_{k-2}-\mu_{k-1})
                  \quad\hbox{in }G(k-2,G_{n-1-u}/M).
\]
It has dimension $f$.  Local trivializations of $F_{m+1-b-u}/M$ preserve all
the active steps, so $\pi$ is a locally trivial Schubert bundle over
$Z\setminus\{F_{m+1-b-u}\}$.

At the vertex, set $P=\Lambda/F_{m+1-b-u}\in G(k-2,V/F_{m+1-b-u})$.  It must satisfy
$\dim(P\cap(G_{n-1-u}/F_{m+1-b-u}))\geq k-3$.  If $q_0=k-2$, the last active
condition forces $P\subset G_{n-1-u}/F_{m+1-b-u}$.  Its Schubert partition there is
$(\mu_i-\mu_{k-1}-1)_{i=1}^{k-2}$, so this fiber has dimension $f$.
If $q_0\leq k-3$, the stratum
$\dim(P\cap(G_{n-1-u}/F_{m+1-b-u}))=k-3$ is obtained by first choosing a
$(k-3)$-plane with Schubert codimension $\Delta$ in $G_{n-1-u}/F_{m+1-b-u}$, and
then adding a one-dimensional subspace outside $G_{n-1-u}/F_{m+1-b-u}$.  Its dimension is
\[
              (k-3)(b+1)-\Delta+m=f+m-b-1.
\]
The closed stratum $P\subset G_{n-1-u}/F_{m+1-b-u}$ has dimension
\[
              (k-2)b-(\Delta-q_0)
                   =f-(k-2)+q_0\leq f-1.
\]
Since $\dim\mathcal J=f+m-b+1$, the vertex fiber has codimension at
least two in every case.

Choose a complement $F_{m+2-b}=F_{m+1-b-u}\oplus H$ and a bilinear pairing
$\beta:F_{m+1-b-u}\times H\longrightarrow\mathbb C$ of rank two.  Let
$\omega$ be the alternating form on $F_{m+2-b}$ which vanishes on
$\bigwedge^2F_{m+1-b-u}$ and $\bigwedge^2H$ and has mixed block $\beta$.
The punctured variety $Z\setminus\{F_{m+1-b-u}\}$ is an affine-line bundle
over $\mathbb P(F_{m+1-b-u})\times\mathbb P(H)$: a plane is specified by
its one-dimensional intersection with $F_{m+1-b-u}$, its one-dimensional image in $H$, and its remaining lift.
The condition $\omega|_{\Lambda'}=0$ pulls back the divisor
\[
       Q_\beta=\{([v],[u]):\beta(v,u)=0\}
                  \subset\mathbb P(F_{m+1-b-u})\times\mathbb P(H).
\]
Since $\beta$ has rank two, $Q_\beta$ is a
$\mathbb P^{m-b-2}$-bundle over $\mathbb P(F_{m+1-b-u})$, hence smooth and
integral.  It follows that the cut
$\mathcal D_\omega\subset\mathcal J$ is integral away from the
vertex fiber.  This fiber has codimension at least two, so it cannot
support a component of the Cartier divisor.  Since $\mathcal J$ is
Cohen--Macaulay, the divisor is unmixed; its generic reducedness on
the Schubert-bundle open therefore shows that $\mathcal D_\omega$
is integral.  As in Proposition~\ref{nr:adjacent-square}, the fixed
section using $F_{k-2}$ shows that $q$ is birational on this divisor.
Its image $X$ has class $\sigma_{b+1,b}\sigma_\mu$.

We use four points to test the linear equations of this cut. Choose
$v_1',v_2'\in F_{m+1-b-u}$ and $u_1,u_2\in H$ with
$\beta(v_i',u_j)=\delta_{ij}$, and set
$F_4=F_{m+1-b-u}\oplus\langle u_1,u_2\rangle$.
Contract $\theta\in I_1(X)$ along $F_{k-2}$ and restrict to $F_4$, obtaining
a two-form $\theta_{F_{k-2}}$.  It vanishes on each of the four planes
\[
 F_{m+1-b-u},\qquad
 \langle v_1',u_2\rangle,\qquad
 \langle v_2',u_1\rangle,\qquad
 \langle v_1'+v_2',u_1-u_2\rangle.
\]
Thus $\theta_{F_{k-2}}|_{\wedge^2F_{m+1-b-u}}=0$, and its mixed $2\times2$ block is
a scalar multiple of the identity matrix.  If $\theta$ is
decomposable, so is $\theta_{F_{k-2}}$.  Its two covectors restrict
dependently to $F_{m+1-b-u}$, making this mixed block have rank at most one;
the scalar must therefore be zero.  On the other hand, the equation constructed as in \eqref{nr:adjacent-witness},
using the present form $\omega$ and the fixed plane $F_{k-2}$,
has the identity as its mixed block.  Hence $I_1(X)$ is not spanned by decomposable forms.
By Lemma~\ref{nr:equations}, no maximal torus of $\operatorname{GL}(V)$
preserves $X$. In particular, $X$ is not a projected Richardson
variety, so the class is not rigid.
\end{proof}

\begin{Ex}
For $k=3$, $m=4$, $b=1$, and $\mu=(2,2)$, we have
$\mu_2=m-b-1$. Thus $\sigma_{2,1}\sigma_{2,2}$ in $G(3,7)$
is non-rigid by Proposition~\ref{nr:adjacent-vertex}.
\end{Ex}

\begin{proof}[Proof of Theorem~\ref{nr:adjacent}]
For $k=2$, remove the bottom rectangle $(b,b)$ of the first factor
by a fixed-support embedding.  The product becomes a divisor
product in the smaller Grassmannian.  Theorem~\ref{nr:pieri} and
the transfer statements of Lemma~\ref{nr:transfers} apply.
We henceforth assume $k\geq3$.

First suppose that $\mu_k=0$.  Nonvanishing gives
$\mu_{k-1}\leq m-b$.  The cases
$\mu_{k-1}\leq m-b-2$ and $\mu_{k-1}=m-b-1$ are covered by
the proofs of Propositions~\ref{nr:adjacent-square} and~\ref{nr:adjacent-vertex},
which construct representatives not preserved by any maximal torus
of $\operatorname{GL}(V)$.
It remains to consider $\mu_{k-1}=m-b\geq2$. Let $F_\bullet$ and
$G_\bullet$ be opposite complete flags in $V$, and take the Richardson
representative defined by $\Sigma_{b+1,b}(F_\bullet)$ and
$\Sigma_\mu(G_\bullet)$. Set $S=F_{m+2-b}\cap G_{k+b-1}$.
Since the flags are opposite, $S$ is one-dimensional,
$F_{m+2-b}+G_{k+b-1}=V$, and $F_{m-b}\cap S=0$.
The inequalities
\[
 \dim(\Lambda\cap F_{m+2-b})\geq 2,\qquad
 \dim(\Lambda\cap G_{k+b-1})\geq k-1
\]
force $S\subset\Lambda$ and give the direct-sum decomposition
\[
 \Lambda/S=L\oplus\Lambda',\qquad
 L\subset F_{m+2-b}/S,\quad
 \Lambda'\subset G_{k+b-1}/S,\quad \dim\Lambda'=k-2.
\]
The remaining condition from the first factor requires that the
one-dimensional subspace $L$ lie in the image of $F_{m-b}$ in $V/S$.
The earlier conditions from the second factor give a Schubert variety
$Y\subset G(k-2,G_{k+b-1}/S)$ with partition
\[
 (\mu_1-\mu_{k-1},\ldots,\mu_{k-2}-\mu_{k-1}).
\]
Indeed, the flag steps for which $\mu_i>\mu_{k-1}$ are disjoint from
$S$ and retain their dimensions in the quotient. The conditions for
which $\mu_i=\mu_{k-1}$ are automatic after quotienting.

Thus, in the interval $\{S\subset\Lambda\subset F_{m-b}+G_{k+b-1}\}$,
the Richardson variety corresponds to the direct-sum image of
$\mathbb P(F_{m-b})\times Y$ in
$G(k-1,(F_{m-b}+G_{k+b-1})/S)$. If $Y$ were a point, the image
would be a linear Schubert variety, and its inclusion in $G(k,V)$
would have only one Schubert term. Hence $\dim Y>0$.
Since $m-b\geq2$, Proposition~\ref{nr:splitlines} gives a representative
whose linear Pl\"ucker equations are not spanned by decomposable forms.
Lemma~\ref{nr:transfers} preserves this obstruction under the
fixed-interval inclusion.

Finally, suppose that $\mu_k>0$. Restriction to the fixed support of
the partner replaces $V$ by a space of dimension $n-\mu_k$, the width
by $M=m-\mu_k$, and the partner by $\nu=\mu-\mu_k(1^k)$.
The projection formula gives the fixed-support pushforward of
\[
                       \sigma_{b+1,b}\sigma_\nu
                                \quad\hbox{in }G(k,n-\mu_k).
\]
Nonvanishing implies $M\geq b+1$, and the fixed-support
pushforward is injective on the Schubert basis.  If $M>b+1$, the
case just proved applies.  If $M=b+1$, the first factor forces a
fixed one-dimensional subspace.  Quotienting by this one-dimensional subspace identifies the product with
the pushforward under the inclusion with a fixed one-dimensional subspace of
\[
                 \sigma_{M-1}\sigma_{\nu_1,\ldots,\nu_{k-1}}
                         \quad\hbox{in }G(k-1,M+k-1).
\]
For example, the two essential steps of the first factor have
dimensions one and three; after quotienting, they give the special
condition of index $M-1$.  The opposite partner steps retain their
dimensions, giving exactly the displayed partner.  Again distinct
Schubert basis elements have distinct pushforwards, so this is a
multiple-term Pieri product.  Theorem~\ref{nr:pieri} supplies the
required representative, and Lemma~\ref{nr:transfers} completes
the proof.  The endpoint $M=1$ would give a single Schubert class
and hence does not occur under the hypothesis.
\end{proof}

\begin{Ex}
In $G(4,10)$ the class $\sigma_{2,1}\sigma_{4,3,2}$
has the two distinct terms $\sigma_{5,4,3}$ and
$\sigma_{5,4,2,1}$, among others. It is non-rigid by
Theorem~\ref{nr:adjacent}.
\end{Ex}

\subsection{Moving marked subspaces in longer partitions}

We now move a marked subspace in products involving longer
partitions. We first treat a strict two-row factor against a factor
of arbitrary length within the stated range, and then consider a
factor with a constant tail.

\begin{Prop}\label{nr:two-row-nested}
Let \(m=n-k\), and let \(\lambda=(\lambda_1,\lambda_2)\) and
\(\mu=(\mu_1,\ldots,\mu_l)\) be partitions in the \(k\times m\)
rectangle, with \(\lambda_1>\lambda_2\ge1\), \(2\le l<k\), and \(\mu_l\ge1\).
Suppose
\[
m\ge k-l-1+\lambda_1+\mu_l,\qquad
\lambda_1-\lambda_2\ge k+\mu_l-l-1\quad\text{if }k\ge l+2.
\]
Then \(\sigma_\lambda\sigma_\mu\) has an integral representative in
\(G(k,n)\) that is not projected Richardson in any basis.
\end{Prop}

\begin{proof}
Set \(r=k-l\), \(s=k-2\), \(q=m-\lambda_2-\mu_l\) and decompose \(V=F_w\oplus H_1\oplus H_2\)
with dimensions \(w=m+l+2-k-\lambda_2-\mu_l,\mu_l+r,\lambda_2+s\), respectively.
Fix a general subspace \(F_\alpha\subset F_w\) of dimension
\(\alpha=m+l+1-k-\lambda_1-\mu_l\), and use \(F_{m+1-\lambda_1}=F_\alpha+H_1\subset H^{(1)}=F_w+H_1\) for
the left flag. For the right flag take \(B_l=H^{(2)}=F_w+H_2\).
For \(i<l\) let \(b_i=m+i-\mu_i\) be the pivots of the second partition. For the initial segment \(i\le p\)
with \(b_i\le\dim H_2\), take \(B_i\subset H_2\) of dimension \(b_i\).
For \(i>p\), take \(B_i=W_i+H_2\) for nested general subspaces
\(W_i\subset F_w\) of dimension \(\gamma_i=b_i-\dim H_2\).
The two partial flags have minimal relative intersection dimensions:
for example the late \(B_i\) meet \(H^{(1)}\) in \(W_i\), and meet \(F_{m+1-\lambda_1}\)
in \(F_\alpha\cap W_i\); the early intersections are zero. Thus their
Schubert intersection is Richardson.

Mark \(\Lambda_1\in G(r,H_1)\) and a one-dimensional subspace \(L\subset F_\alpha+\Lambda_1\). On the other
side first choose \(N_i\subset B_i\) of rank \(i\) for \(i\le p\),
nested, then choose \(\Lambda_2\in G(s,H_2)\) containing \(N_p\), and extend
the chain by \(N_i\subset W_i+\Lambda_2\) for \(p<i<l\).
Here \(N_0=0\), so if \(p=0\) choose \(\Lambda_2\) first. This is a smooth
projective tower: the early step dimensions are \(b_i-i\), the
choice of \(\Lambda_2\) contributes \((s-p)\lambda_2\), and the late steps contribute
\(\gamma_i+s-i\). Their sum is
\(\sum_{i<l}(m-\mu_i)+(s-l+1)\lambda_2\).

Write \(N=N_{l-1}\), \(E=F_w+\Lambda_1+\Lambda_2\), and compare the two sections of
\(\operatorname{Hom}(L\oplus N,E/\Lambda)\) on the relative
Grassmannian \(G(k,E)\) given by requiring \(L+N\subset\Lambda\) and
\(f(L)+N\subset\Lambda\), where \(f:F_{m+1-\lambda_1}\to F_w\) is general fixing \(F_\alpha\).
When \(r\ge2\), the gap hypothesis ensures \(w\ge\dim F_{m+1-\lambda_1}\), so \(f\)
is injective. Independent marks give fibers of dimension \(rq\);
adding the \(\Lambda_1,L\) contributions and the tower dimension gives
\(km-|\lambda|-|\mu|\).

A one-dimensional subspace involved in a collision \(L'\), equal to \(L\) or \(f(L)\) as
appropriate, is in \(F_w\). Let \(i\) be the first index with
\(L'\subset N_i\). It is late, \(L'\subset W_i\), and \(N_i\) is forced
to be \(N_{i-1}+L'\), costing \(\gamma_i+s-i\) in that projective
fiber. When \(L\subset F_\alpha\), the additional loss is
\(\alpha+r-\dim(F_\alpha\cap W_i)\). If nonempty, generality makes their
sum \(w+r+s-i=q+k-i>q\).
For \(L\not\subset F_\alpha\) collisions occur only in the new cut.
The choice of \(\Lambda_1\) over each such \(L\) is a Grassmannian of constant
dimension. The condition \(f(L)\subset W_i\), if nonempty, costs
\(w-\gamma_i\) on this open: the generic induced map \(F_{m+1-\lambda_1}\to F_w/W_i\)
is surjective whenever its kernel includes a one-dimensional subspace outside \(F_\alpha\).
The total is \(w+s-i=q+l-i>q\).
A vanishing \(f(L)\) can occur only when \(r=1\) and \(f\) is
surjective; it costs \(w=q+1\). The fiber gain is \(q\) in all
cases, so the rank-loss strata are smaller than the expected
dimension. The regular-section lemma gives integral cuts with equal
cycle classes on the relative Grassmannian.

In either cut, the generic \(\Lambda\) recovers \(\Lambda_1,\Lambda_2\) by projection
and the chain by \(N_i=\Lambda\cap B_i\).
To see these exact ranks simultaneously, choose the chain projecting
injectively to \(H_2\). For early steps choose new directions outside
the preceding \(B_i\). For late steps keep independent \(H_2\) components
and choose the \(F_w\) components outside the previous \(W_i\), taking
the previous \(W_i\) to be zero at the transition. This ensures
\(N\cap B_i=N_i\). Choose \(L\) with nonzero \(H_1\) projection and
\(f(L)\) outside \(B_{l-1}\). The \(r\) extra general directions of
\(\Lambda\) fill the projections because \(s-(l-1)=r-1\). They
preserve the exact ranks: the codimension of \(B_{l-1}\cap E\) in
\(E\) is at least \(r+1\), and the codimension of either \(F_\alpha+\Lambda_1\)
or \(f(F_\alpha+\Lambda_1)\) is \(k+\lambda_1-\lambda_2-1\). The latter subspaces are disjoint
from \(N\). Thus the first one-dimensional subspace is also recovered; when \(r=1\),
\(f\) is generically injective on \(F_\alpha+\Lambda_1\) since \(w-\alpha=\lambda_1-\lambda_2+1\).
Every point of the opposite-flag intersection admits the old marks by
extending its projections and marking its nested intersections.
Both maps have degree one, and the new image therefore gives the
claimed cycle class.

Finally let \(D\) be the exterior derivation given by \(f|_{H_1}\)
and zero on \(F_w+H_2\). The \(r\)-th power \(D^r\) applied to the
Pl\"ucker vector of the new image vanishes modulo \(F_\alpha\), since it
replaces every \(H_1\)-direction and the output already contains \(f(L)\).
Choose \(v_1,\ldots,v_{r+1}\in H_1\) with \(u_i=f(v_i)\) independent
modulo \(F_\alpha\); for \(r=1\) this follows from \(w-\alpha\ge2\).
Fix an admissible rank \(l-1\) chain in \(H_2\) and set
\(K=N+\langle v_3,\ldots,v_{r+1}\rangle\). The image contains
the four test planes with \(K\) fixed and extra directions
\(\langle u_1,u_2\rangle,\langle v_1,u_1\rangle,
\langle v_2,u_2\rangle,\langle v_1+v_2,u_1+u_2\rangle\).
A functional detecting \(N\) wedged with all the \(u_i\),
composed with \(D^r\), gives the nonzero alternating mixed block
after contraction by \(K\). The skew-equation lemma excludes
projected Richardson in every basis.
\end{proof}

\begin{Ex}
In $G(5,14)$, $\sigma_{5,2}\sigma_{4,3,1}$
is non-rigid by Proposition~\ref{nr:two-row-nested}. Here
$\lambda=(5,2)$, $\mu=(4,3,1)$, and $l=3$. The two inequalities
are $9\geq 7$ and $\lambda_1-\lambda_2=3\geq2$.
\end{Ex}

\begin{Prop}\label{nr:narrow-two-row-nested}
Let \(m=n-k\), and let \(\lambda=(\lambda_1,\lambda_2)\) and
\(\mu=(\mu_1,\ldots,\mu_l)\) be partitions in the \(k\times m\)
rectangle, with \(m>\lambda_1>\lambda_2\ge1\), \(2\le l<k\), and
\(\mu_l\ge1\). If \(k=l+1\), assume that \(m>\lambda_2+\mu_l\).
If \(k\ge l+2\), assume that
\(\lambda_1-\lambda_2\ge k+\mu_l-l-1\).
Then \(\sigma_\lambda\sigma_\mu\) has an integral representative in
\(G(k,n)\) that is not projected Richardson in any basis.
\end{Prop}
\begin{proof}
If \(m\ge k-l-1+\lambda_1+\mu_l\), apply
Proposition~\ref{nr:two-row-nested}. Otherwise keep the notation \(r,s,q,w,F_w,H_1,H_2\),
the right flag \(B_i\), and the right markings \(\Lambda_2,N_i\) from that
proof. The hypotheses give \(w\ge2\): if \(r=1\) this follows from
\(w=q+1\) and \(q>0\); if \(r\ge2\), they give
\(w\ge m+1-\lambda_1\ge2\). Now take \(F_{m+1-\lambda_1}\subset H_1\) of dimension \(m+1-\lambda_1\),
strictly smaller than \(\dim H_1=\mu_l+r\). The two flags are still
opposite: \(F_{m+1-\lambda_1}\) is disjoint from the last right step, with minimal
intersection since \(\dim F_{m+1-\lambda_1}<\dim H_1\); the other crossings are unchanged.
Choose \(L\subset F_{m+1-\lambda_1}\) before choosing \(\Lambda_1\in G(r,H_1)\) through \(L\).
The left base still has dimension \(m-\lambda_1+(r-1)\mu_l\).
With \(N=N_{l-1}\) and \(E=F_w+\Lambda_1+\Lambda_2\), compare the same two sections
given by \(L+N\subset\Lambda\) and \(f(L)+N\subset\Lambda\), now
for a general map \(f:F_{m+1-\lambda_1}\to F_w\). If \(r\ge2\), \(f\) is injective by
\(w\ge\dim F_{m+1-\lambda_1}\).

The old marks cannot intersect. If $f(L)\ne 0$, let
\(i\) be the first index with \(f(L)\subset N_i\). It is late,
and the condition \(f(L)\subset W_i\) costs \(w-\gamma_i\) when
nonempty, by generality of the map to \(F_w/W_i\). Forcing \(N_i\)
then costs \(\gamma_i+s-i\), for a total of \(q+l-i>q\).
The case $f(L)=0$ can occur only if \(r=1\) and \(f\) is onto;
it costs \(w=q+1\). This gives integral, equal-class cuts as before.

The exact projection directions and right flag intersections are
recovered by the previous construction. For general \(\Lambda_1\) meeting
\(F_{m+1-\lambda_1}\), \(\dim(\Lambda_1\cap F_{m+1-\lambda_1})=t=\max(1,m+1-\lambda_1-\mu_l)\): fix a one-dimensional subspace of \(F_{m+1-\lambda_1}\)
and choose \(\Lambda_1/L\) generally in \(H_1/L\). This is at most \(q+1\)
and in fact at most \(q\) by \(q>0\) and \(\lambda_1>\lambda_2\). Choose \(N\)
projecting injectively to \(H_2\) and the first one-dimensional subspace outside the last
right inner step; for $f(L)$ this is possible since
\(B_{l-1}\) does not contain \(F_w\). The exact first marks are
then obtained as \(\Lambda\cap F_{m+1-\lambda_1}\) in the old cut and
\(\Lambda\cap f(\Lambda_1\cap F_{m+1-\lambda_1})\) in the new cut: inside \(E\) the source
spaces for these conditions are \(\Lambda_1\cap F_{m+1-\lambda_1}\) and \(f(\Lambda_1\cap F_{m+1-\lambda_1})\),
each of codimension at least \(k\), so a general completion
introduces no extra intersection. The restriction of \(f\) to
\(\Lambda_1\cap F_{m+1-\lambda_1}\) is generically injective, by injectivity if \(r\ge2\)
and generality of \(L\) if \(r=1\). Both maps again have degree
one, and the old image is the full Richardson intersection.

To exclude projected Richardson, extend \(f\) to a map
\(g:H_1\to F_w+H_1\) that is the identity on a complement to \(F_{m+1-\lambda_1}\) in \(H_1\).
In the decomposition \(V=H_1\oplus(F_w+H_2)\), project the Pl\"ucker vector
to its summand of \(H_1\)-degree \(r\), apply \(\bigwedge^r g\) to the
\(H_1\) factor, and wedge the factors together. This is a linear
operator. On the new image, the \(H_1\) factor spans \(\bigwedge^r \Lambda_1\);
the factor from \(F_w+H_2\) contains $f(L)$, which also lies in
\(g(\Lambda_1)\) since \(L\subset \Lambda_1\cap F_{m+1-\lambda_1}\). Thus the operator vanishes.
Choose independent \(v_1,v_2\in F_{m+1-\lambda_1}\) with independent images
\(u_1,u_2\in F_w\), then complete by \(v_3,\ldots,v_{r+1}\) whose
images under \(g\) stay independent. This is possible by injectivity
of \(g\) if \(r\ge2\); if \(r=1\), only \(v_1,v_2\) are needed.
Fix an admissible \(N\) in \(H_2\). Use the same four test planes,
fixing \(N+\langle v_3,\ldots,v_{r+1}\rangle\); the auxiliary marked
one-dimensional subspaces lie in \(F_{m+1-\lambda_1}\), because they are spanned by \(v_1,v_2\) or their
sum. A functional detecting \(N\) wedged with the independent
\(g(v_i)\) gives the rank-two mixed block via the linear operator.
The skew-equation lemma completes the proof.
\end{proof}

\begin{Ex}
In $G(4,11)$,
$\sigma_{5,2}\sigma_{5,4,3}$ is non-rigid by
Proposition~\ref{nr:narrow-two-row-nested}. Here $\lambda=(5,2)$
and $\mu=(5,4,3)$, so $m=7>\lambda_2+\mu_3=5$,
but $m<\lambda_1+\mu_3=8$.
\end{Ex}

\begin{Prop}\label{nr:constant-tail-arbitrary-partner}
Let \(m=n-k\), and let \(\lambda=(\lambda_1,\lambda_2^{\,l-1})\) and
\(\mu=(\mu_1,\ldots,\mu_s)\) be partitions in the \(k\times m\) rectangle,
with \(2\le l,s<k\), \(m>\lambda_1>\lambda_2\ge1\), and \(\mu_s\ge1\).
Assume that \(\sigma_\lambda\sigma_\mu\ne0\) and \(m>\lambda_2+\mu_s\).
If \(l+s\le k\), assume in addition that
\(\lambda_1-\lambda_2\ge k+\mu_s+1-l-s\).
Then \(\sigma_\lambda\sigma_\mu\) has an integral representative in
\(G(k,n)\) that is not projected Richardson in any basis.
\end{Prop}

\begin{proof}
Set \(r=k-s,\ u=k-l,\ q=m-\lambda_2-\mu_s,\ w=q+l-r\).
Take \(V=F_w\oplus H_1\oplus H_2\) of dimensions \(w,\mu_s+r,\lambda_2+u\), respectively,
and outer spaces \(H^{(1)}=F_w+H_1,H^{(2)}=F_w+H_2\). Write
\(\alpha=m+s+1-k-\lambda_1-\mu_s\). If \(\alpha\ge0\), take \(A=A_0+H_1\)
with \(A_0\subset F_w\) general of dimension \(\alpha\), and mark
\(\Lambda_1\in G(r,H_1)\), then \(L\subset A_0+\Lambda_1\).
If \(\alpha<0\), set \(A_0=0\), take \(A\subset H_1\) of dimension
\(m+1-\lambda_1\), and mark \(L\subset A\), then \(\Lambda_1\in G(r,H_1)\) through \(L\).
Both left bases have dimension \(m-\lambda_1+(r-1)\mu_s\).
The ranks at \(A,H^{(1)}\) are \(1,l\).

For \(i<s\), let \(b_i=m+i-\mu_i\) be the pivots of the second partition. Take \(B_i\subset H_2\) of dimension
\(b_i\) for the early segment with \(b_i\le\dim H_2\); for the late
segment take \(B_i=W_i+H_2\), with \(W_i\subset F_w\) in a general
nested flag of dimensions \(\gamma_i=b_i-\dim H_2\).
Set \(B_s=H^{(2)}\). These flags have minimal cross-intersections,
by the chosen dimensions and generality. The number of early
steps is at most \(u\): if \(u+1<s\), nonvanishing gives
\(\lambda_2+\mu_{u+1}\le m\), so \(b_{u+1}\ge \dim H_2+1\).
Mark the nested \(i\)-planes \(N_i\subset B_i\) in the early
segment, then choose \(\Lambda_2\in G(u,H_2)\) through the last early
mark, and extend the chain with \(N_i\subset W_i+\Lambda_2\) at late
steps. This smooth projective tower has dimension
\(\sum_{i<s}(m-\mu_i)+(u-s+1)\lambda_2\): an early step contributes
\(b_i-i\), a late step contributes \(\gamma_i+u-i\), and when
there are \(j\) early steps the choice of \(\Lambda_2\) contributes
\((u-j)\lambda_2\).

Set \(N=N_{s-1}\), \(E=F_w+\Lambda_1+\Lambda_2\). Compare sections of
\(\operatorname{Hom}(L\oplus N,E/\Lambda)\) on relative \(G(k,E)\)
given by \(L+N\subset\Lambda\) or \(f(L)+N\subset\Lambda\), for a
general map \(f:A\to F_w\) fixing \(A_0\). If \(l+s\le k\) the gap
ensures \(w\ge\dim A\), so \(f\) is injective.
When the marks are independent, the fiber dimension is \(rq\)
and the total dimension is \(km-|\lambda|-|\mu|\).
Let \(L'\) denote \(L\) or \(f(L)\), according to which section is
being considered. A nonzero intersection with \(N\) lies in \(F_w\).
At the first index \(i\) with \(L'\subset N_i\), we have \(L'\subset W_i\) and the extension
\(N_i=N_{i-1}+L'\) is forced, costing \(\gamma_i+u-i\).
For \(L\not\subset A_0\), the old marks do not collide; in the
new cut the condition \(f(L)\subset W_i\) costs \(w-\gamma_i\)
if nonempty, by maximal rank modulo \(W_i\). The total loss is
\(q+s-i\). For \(L\subset A_0\) the additional loss is
\(\alpha+r-\dim(A_0\cap W_i)\), so the total loss when nonempty
is \(q+k-i\). The case $f(L)=0$ occurs only when \(f\) is
surjective and \(l+s>k\); it costs \(w>q\). All losses exceed
the gain \(q\) of the Grassmannian fiber. The cuts are therefore
integral regular zero schemes with equal classes modulo rational equivalence.

Let \(t=\max(0,s-1-u)\). Choose \(N\cap F_w=K\) of dimension \(t\)
and \(N\cap B_i=N_i\) as follows. Add one vector outside the
previous \(B_i\) at each step. In the early steps choose it in
the successive differences of the \(H_2\) flag. Through step
\(\min(u,s-1)\), give these vectors independent projections to
\(H_2\), using a new \(F_w\)-component outside the previous \(W_i\)
for any late steps. After step \(u\), use pure \(F_w\) increments
in the successive \(W_i\) differences. This gives the claimed
exact intersections (take the last nonzero summand of a linear
combination), and \(K\) lies in general position relative to
the independently chosen \(A_0,f\). In the wide case
\(\alpha+r+t\le w\), so \(N\) is disjoint from \(A_0+\Lambda_1\) and
from \(f(A_0+\Lambda_1)\) for general data. The same inequality makes
the restriction of \(f\) to \(A_0+\Lambda_1\) injective modulo \(K\), so
$f(L)$ determines its mark \(L\). In the narrow case
\(\dim(\Lambda_1\cap A)=\max(1,m+1-\lambda_1-\mu_s)\le q\) on the general open,
and \(f\) is injective on it modulo \(K\): either \(K=0\) and
\(f\) is injective, or \(w-t=q+1\).

Choose $L$ with nonzero \(H_1\)-projection and the
image $f(L)$ outside the last \(W_i\). A general completion of
the independent marks by \(r\) directions gives full projections
to \(\Lambda_1,\Lambda_2\); the \(H_2\)-deficit is \(\max(0,u-s+1)\le r\).
It introduces no additional intersection with \(B_{s-1}\),
whose intersection with \(E\) has codimension at least \(r+1\).
It also introduces no additional intersection with the source
recovery space \(A_0+\Lambda_1\) or \(\Lambda_1\cap A\), or with its moved image
in the new cut: they have codimension at least \(k-1\) in \(E\).
The marks are thus recovered by projections and exact
intersections, so both maps have degree one.
Every point of the opposite-flag intersection admits the old marks by extending its
projections and marking its right-flag intersections.
The new image consequently represents the stated cycle class.

In the wide case apply the \(r\)-th power of the exterior
derivation acting by \(f|_{H_1}\) on \(H_1\) and killing \(F_w+H_2\).
Modulo \(A_0\) it vanishes on the new Pl\"ucker vectors,
since it replaces all \(r\) independent \(H_1\) components and
the output already contains \(f(L)\).
For the skew test fix an admissible \(N\) equal to the sum
of \(K\subset F_w\) and pure \(H_2\) directions, using the early
chain and choosing the later pure \(F_w\) increments as above.
Choose \(v_1,\ldots,v_{r+1}\in H_1\) whose images \(u_i=f(v_i)\)
are independent modulo \(A_0+K\), possible since
\(w-\alpha-t\ge r+1\) and \(\dim H_1=\mu_s+r\).
In the narrow case extend \(f\) to \(g:H_1\to F_w+H_1\) by the
identity on a complement to \(A\). Project the Pl\"ucker vector
to its \(H_1\)-degree \(r\) part and apply \(\bigwedge^r g\) to
that factor. The resulting linear operation vanishes on the
new image, since both wedge factors then contain \(f(L)\).
Take \(v_1,v_2\in A\) with independent images \(u_1,u_2\)
modulo \(K\), and extend by \(v_3,\ldots,v_{r+1}\) whose
\(g\)-images are independent modulo \(K\). This is possible:
if \(l+s\le k\), \(K=0\) and \(g\) is injective; otherwise
\(w-t=q+1\ge2\) and the rank of \(g\) modulo \(K\) is at least
\(\dim H_1-\dim A+\min(\dim A,w-t)\ge r+1\).

In both cases the same four test planes contain
\(N+\langle v_3,\dots,v_{r+1}\rangle\). Their remaining two
directions span \(\langle u_1,u_2\rangle\),
\(\langle v_1,u_1\rangle\), \(\langle v_2,u_2\rangle\) and
\(\langle v_1+v_2,u_1+u_2\rangle\), respectively.
A functional detecting the wedge of \(N\) with the independent
replacement images shows a nonzero alternating mixed block
after contraction, excluding projected Richardson.
\end{proof}

\begin{Ex}
In $G(5,14)$, take $\lambda=(5,2,2)$ and $\mu=(6,4,2)$.
Here $l=s=3$ and $m=9>\lambda_2+\mu_s=4$. Thus
Proposition~\ref{nr:constant-tail-arbitrary-partner} gives the
non-rigidity of $\sigma_\lambda\sigma_\mu$.
\end{Ex}

\subsection{A flexible pair of consecutive rows}

We now consider a pair of consecutive rows inside a longer
partition. The two incidences give a map to a Grassmannian of
two-planes, where we replace one Schubert condition by a
Pl\"ucker hyperplane section.

\begin{Prop}\label{nr:strict-flexible}
Let $m=n-k$, let $\lambda,\mu\subseteq(m^k)$, and suppose that
$\sigma_\lambda\sigma_\mu\ne0$. Suppose that for some $1\leq i<k$,
\[
 \lambda_i=\lambda_{i+1}+1,\qquad \lambda_{i-1}>\lambda_i,
\]
where $\lambda_0=m$. If
\[
 \lambda_j+\mu_{k+1-j}<m\qquad (j=i,i+1),
\]
then the product has an integral representative that is not a
projected Richardson variety in any basis.
\end{Prop}
\begin{proof}
Choose opposite flags in a basis $e_1,\ldots,e_n$, with
$F_j=\langle e_1,\ldots,e_j\rangle$ and
$G_j=\langle e_n,\ldots,e_{n+1-j}\rangle$.
Replace $\lambda_i$ by $\lambda_{i+1}$ and denote the resulting partition
by $\lambda^0$. Set
\[
 R_0=\Sigma_{\lambda^0}(F_\bullet)\cap\Sigma_\mu(G_\bullet),
 \qquad
 e=m+i+1-\lambda_{i+1},
\]
Let $a_j=m+j-\lambda_j$ be the pivots of $\lambda$ and set
$a_0=0$. Write $a=a_{i-1}$. In either case $e-a\geq4$.
On the open subset $R_0^\circ$ where $\dim(\Lambda\cap F_a)=i-1$ and
$\dim(\Lambda\cap F_e)=i+1$, there is a morphism
\[
 \varphi:R_0^\circ\longrightarrow G(2,F_e/F_a),\qquad
 \Lambda\longmapsto (\Lambda\cap F_e)/(\Lambda\cap F_a).
\]
Here and below we use the natural inclusion of this quotient in $F_e/F_a$.

The complement of $R_0^\circ$ has codimension at least two in $R_0$.
Indeed, a jump at $F_a$ raises the $i$th part of $\lambda^0$ to at
least $\lambda_{i-1}+1$; a jump at $F_e$ raises the $(i+2)$nd part to
at least $\lambda_i$ and hence also raises parts $i,i+1$ to at least $\lambda_i$.
When an indicated step or row does not exist, the corresponding jump
is impossible. These stronger Schubert conditions have codimension
at least two in $\Sigma_{\lambda^0}(F_\bullet)$, and their
intersections with the opposite partner have their expected
dimensions when nonempty.

Let $p:\Gamma\to G(2,F_e/F_a)$ and $q:\Gamma\to R_0$ be the
projections from the closure of the graph. The missing condition at
row $i$ is precisely that $\varphi(\Lambda)$ meet $F_{e-2}/F_a$.
This is the decomposable Pl\"ucker hyperplane obtained by taking the
determinant of the projection to $F_e/F_{e-2}$. On $R_0^\circ$
it cuts the original Richardson scheme, with multiplicity one by
Lemma~\ref{nr:schubert-ranks}. This intersection meets $R_0^\circ$:
the coordinate plane at the upper pivots of $\lambda$ satisfies
the opposite lower bounds by nonvanishing and has both exact ranks.
The boundary of $R_0^\circ$ has dimension too small to contribute to
the pushforward of the hyperplane divisor. Thus
\[
 q_*\bigl(c_1(p^*\mathcal O(1))\cap[\Gamma]\bigr)
       =\sigma_\lambda\sigma_\mu.
 \tag{*}\label{eq:flexible-pair-class}
\]

We describe the image of $\varphi$. Let $b_j=m+j-\mu_j$ be the
pivots of $\mu$ and write $\bar b_j=n+1-b_{k+1-j}$ for the opposite
lower bounds. Set
\[
 \alpha=\max(a+1,\bar b_i),\qquad
 \beta=\max(a+2,\bar b_{i+1}).
\]
In $F_e/F_a$ write $H_s$ for the suffix space spanned by
$e_s,\ldots,e_e$ modulo $F_a$ ($s>a$).
Then the image is exactly
\[
 Z=\{\Lambda'\in G(2,H_\alpha): \Lambda'\cap H_\beta\ne0\}.
\]
For necessity, apply the opposite incidence at suffix $\bar b_i$
or $\bar b_{i+1}$: at most $k-i-1$ dimensions can come from the
part outside $F_e$, and the remaining ranks must come from $\Lambda'$
whenever the suffix starts after $a$. For sufficiency, take
\[
 S_0=\langle e_{a_j}:j<i\rangle,\qquad
 L_0=\langle e_{a_j}:j>i+1\rangle
\]
and lift $\Lambda'$ to the coordinate complement of $F_a$ in $F_e$.
Then $S_0\oplus \Lambda'\oplus L_0$ has the required exact ranks at
$F_a,F_e$. Its opposite pivot bounds outside the pair follow from
nonvanishing of the product, and those in the pair are exactly the
two conditions on $\Lambda'$ displayed above. This also gives a section
of $\varphi$ over $Z$.

The strict inequalities give $\alpha\leq e-3$ and $\beta\leq e-1$.
If $\beta\leq e-2$, then $Z$ contains $G(2,H_{e-3})$ because
$\dim(H_\beta\cap H_{e-3})\geq3$. In this case choose a general
Pl\"ucker hyperplane. Its inverse image on $\Gamma$ has an integral
main divisor by Bertini, since the base-point-free system has image
of dimension at least four. The divisor meets the graph of
$R_0^\circ$ by the section just constructed. Its remaining cycle
over the boundary of $R_0^\circ$ pushes forward to zero. Consequently
the main divisor has integral image $X$ with class given by~\eqref{eq:flexible-pair-class}.

If $\beta=e-1$, then $\bar b_{i+1}=e-1$, since $e-a\geq4$.
Set $t=k-i$. The equalities and strict inequalities give
$\mu_t=m-\lambda_{i+1}-1>\mu_{t+1}$.
Let $C=G_{n-e+2}$; then $D=F_e\cap C$ has dimension two,
$D\cap F_a=0$, and its image $\overline D$ in $F_e/F_a$ is $H_\beta$.
The variety $Z$ is the Pl\"ucker cone with vertex $[\overline D]$
over the Segre variety
$\mathbb P(\overline D)\times\mathbb P(H_\alpha/\overline D)$.
Choose a general hyperplane through the vertex. Projection from
the vertex has image of dimension at least two, so Bertini
applies on the complement of its inverse image. We check that
the vertex has no divisorial inverse image in $R_0^\circ$.

For this check, fix $\Lambda$ with the two exact ranks at $F_a,F_e$,
set $T=\Lambda\cap F_e$, and vary the partner flag in the incidence
of flags satisfying $\Sigma_\mu$ at $\Lambda$.
The jump $\dim(\Lambda\cap C)>t$ forces the $(t+1)$st
partner part to rise to at least $\mu_t+1$ and costs at least two
dimensions. On the exact-rank stratum set $K=\Lambda\cap C$.
Its possible values are all of $G(t,\Lambda)$ with constant fiber
dimension, since the stabilizer of $\Lambda$ acts transitively on
the choices of $K$. Here $\dim T=i+1$, so the locus
$\dim(K\cap T)\geq2$ has codimension two or is empty.
In the remaining case $K\cap T$ is a one-dimensional subspace. On the open where
$\dim D=2$, the image $\overline D_\Lambda$ of $D$ in $V/\Lambda$
is a one-dimensional subspace in $(F_e+\Lambda)/\Lambda$. The subgroup fixing
$\Lambda$ pointwise and preserving $F_e$ induces the full general
linear group on $(F_e+\Lambda)/\Lambda$. Hence the map to this
one-dimensional subspace is surjective with equal-dimensional fibers on that open.
If $\varphi(\Lambda)=\overline D$, then
$\overline D_\Lambda\subseteq(F_a+\Lambda)/\Lambda$, a condition
of codimension
\[
 \dim((F_e+\Lambda)/\Lambda)-\dim((F_a+\Lambda)/\Lambda)
           =e-a-2\geq2.
\]
The universal count proves the bound for a general partner flag
by fiber dimension. It holds for every opposite partner because
these flags form a single orbit under the stabilizer of $F_\bullet$.
Thus any divisor over the vertex or the complementary rank-jump
locus pushes forward to zero. The general hyperplane through the
vertex has an integral main image $X$, again of class~\eqref{eq:flexible-pair-class}.

It remains to exclude projected Richardson presentations. In the
first case take $W=H_{e-3}$; choose the cutting two-form $\omega$
so that $\omega|_W$ has rank four. In the second case choose a
four-space $W\subset H_\alpha$ containing $\overline D$; the
mixed block of $\omega|_W$ between $\overline D$ and a complement
has rank two. In either case the coordinate section
$\Lambda'\mapsto S_0\oplus \Lambda'\oplus L_0$ gives the corresponding test
slice of $X$. In the first case it is the smooth hyperplane
section of $G(2,W)$ and spans its cutting hyperplane. In the
second it is the hyperplane section of
$\{\Lambda'\in G(2,W):\Lambda'\cap\overline D\ne0\}$ through the vertex.
It is a cone over the smooth conic cut by the mixed form on
$\mathbb P^1\times\mathbb P^1$ and spans its cutting hyperplane
inside the linear span of that Schubert variety. The vertex is
included by closure.

Choose $(i-1)$- and $(k-i-1)$-forms $\eta_{F_a},\eta_L$ of value one
on volume generators of $S_0,L_0$, respectively; extend
$\eta_L$ from $V/F_e$ and $\omega$ from $F_e/F_a$ using the coordinate
splittings. The form $\eta_{F_a}\wedge\omega\wedge\eta_L$ vanishes on
$X$, as one sees by evaluating on a basis of $\Lambda$ adapted to
$\Lambda\cap F_a\subset\Lambda\cap F_e\subset\Lambda$ on the exact
open. After contraction along $S_0,L_0$ and restriction to $W$,
it gives $\omega|_W$ up to sign.

Every contracted equation restricts on the span of the test slice's
ambient Grassmannian or Schubert variety to a multiple of the
cutting form. In the first case a decomposable contraction cannot
give a nonzero multiple of a rank-four form. In the second case a
decomposable contraction vanishes on $\bigwedge^2\overline D$ and
therefore has mixed block of rank at most one, by the argument of
Lemma~\ref{nr:skew}; a nonzero multiple of the cutting form has
mixed rank two. Thus in both cases the exhibited equation is not
in the span of decomposable equations. Lemma~\ref{nr:equations}
finishes the proof.
\end{proof}

\begin{Ex}
In $G(4,8)$ the class
$\sigma_{2,1,1}\sigma_{2,2,2}$ is not rigid by
Proposition~\ref{nr:strict-flexible}. Indeed, $i=1$ and $\lambda_2=1$,
and the opposite sums at the two rows are $2+0=2$ and $1+2=3$,
both strictly below the width $4$. This is a vertex case:
$\mu_3=4-\lambda_2-1$. The terms $\sigma_{4,3,3}$ and
$\sigma_{4,3,2,1}$ are distinct and both occur with coefficient one.
\end{Ex}

\subsection{Products of two Schubert classes with at most two rows}

We now combine the preceding constructions with a rank-four
analysis to treat all products in which both factors have at most
two positive parts. The proof uses different constructions at
different widths, and then uses the rank transfers for the
remaining cases.

\begin{Thm}\label{nr:two-row-products}
Let $\lambda$ and $\mu$ each have at most two positive parts. If the
Schubert expansion of $\sigma_\lambda\sigma_\mu$ in $G(k,n)$ contains at
least two terms, then the class has an integral representative that is
not a Richardson variety for any pair of opposite flags.
\end{Thm}

We first treat rank four. For intermediate widths, we use the following criterion to show that the constructed representative is not projected Richardson.

\begin{Lem}\label{nr:two-row-nilpotent}
Let $X\subset G(k,V)$ be integral over $\mathbb C$. Suppose its linear
stabilizer preserves a subspace $R\subset V$ and a rational map
$\mathbb P(R)\dashrightarrow G(2,R)$ of the form
\[
 [v]\longmapsto [v\wedge Nv],
\]
where $N\in\operatorname{End}(R)$ satisfies $N^2=0$ and
$\operatorname{rank}N\ge2$. Then $X$ is not projected Richardson in any
basis.
\end{Lem}
\begin{proof}
The common zero locus of the quadratic coordinates of $v\wedge Nv$
is $\mathbb P(\ker N)$, of codimension at least two. Thus the coordinates
have no common nonconstant factor. A stabilizer element $g$ gives the
same rational map with $N$ replaced by $gNg^{-1}$. The two quadratic
tuples are therefore constant scalar multiples. A linear map $M$ for
which $v\wedge Mv=0$ for every $v$ is scalar, so
$gNg^{-1}=cN+sI$. Taking traces gives $s=0$.

A full diagonal torus in the stabilizer of $X$ would induce a full
diagonal torus on $R$ preserving the one-dimensional subspace spanned by $N$. Its zero-weight
endomorphisms are diagonal, and each nonzero-weight space consists of
multiples of one matrix unit. Neither can contain a nonzero nilpotent
of rank at least two. Now apply Theorem~\ref{nr:positroid}.
\end{proof}

\begin{Prop}\label{nr:two-row-nested-collision}
Let $m=n-4$, and let $\lambda=(\lambda_1,\lambda_2)$ and
$\mu=(\mu_1,\mu_2)$ be strict partitions with two positive parts.
After exchanging the factors if necessary, assume $\lambda_2\leq\mu_2$.
Suppose
\begin{equation}\label{nr:two-row-collision-range}
 \max(\lambda_1,\mu_1)<m,\qquad
 \lambda_2+\mu_2\leq m
 \leq \min(\lambda_1+\mu_2,\mu_1+\lambda_2)+1.
\end{equation}
Then $\sigma_\lambda\sigma_\mu$ in $G(4,n)$ has an integral
representative that is not a projected Richardson variety in any basis.
\end{Prop}
\begin{proof}
Set $\epsilon=\mu_2-\lambda_2$. Write
\[
 p=m+2-\lambda_2,\qquad q=\lambda_2+2,\qquad
 a=m+1-\lambda_1,\qquad b=m+1-\mu_1.
\]
The expected dimension is $D=4m-|\lambda|-|\mu|=a+b+2p-\epsilon-6$.
Choose $V=F_p\oplus H'$ with dimensions $p,q$, and
$H_2\subset F_p$ of codimension $\epsilon$. We choose nested inner
steps $F_a\subset F_p$ and $F'_b\subset H_2$, in the following positions.
Write $A_+$ and $A_-$ for the larger and smaller inner steps, and
$H=A_+\cap H_2$.
\[
\begin{array}{c|c|c|c}
 & \text{I} & \text{II} & \text{III} \\ \hline
 \text{Numerical condition} & a-b\ge\epsilon & 0\le a-b<\epsilon & a<b\\
 \text{Inner nesting} & F'_b\subset F_a & F'_b\subset F_a & F_a\subset F'_b\\
 h=\dim H & a-\epsilon & b & b\\
 e=\operatorname{codim}_{F_p}(H_2+F_a) & 0 & \epsilon-(a-b) & \epsilon
\end{array}
\]
In I and II choose $F'_b\subset H$ with $F_a\cap H_2=H$; in III
choose $F_a\subset F'_b\subset H_2$. These positions are feasible:
\eqref{nr:two-row-collision-range} gives
$p-\epsilon\ge q\ge h\ge\min(a,b)\ge2$. Also $p-\epsilon-h\ge2$,
since this difference is $\lambda_1-\lambda_2+1$ in I and $\mu_1-\mu_2+1$
in II and III. Choose a surjection $T:H_2\to H'$ injective on $H$.

\smallskip
\noindent\emph{The family and its marks.}
Let $t\in\mathbb A^1$ be the parameter. Keep $F_a\subset F_p$
fixed and move the pair $F'_b\subset H_2$ to the graphs of the
restrictions of $tT$ to $F'_b$ and $H_2$. For $t\ne0$ the outer steps meet in $\ker T$,
of dimension $p-\epsilon-q$. Each of the three cross intersections
involving an inner step is zero, the minimum possible, since
$F_a\cap H_2\subset H$ and $T|_H$ is injective, while $q\ge h$.
Thus the flags extend to opposite complete flags. Their intersection
$X_t$ is Richardson of dimension $D$ and of the required class.
Over $\mathbb G_m$ the family is obtained from $X_1$ by scaling $H'$.
Its scheme-theoretic closure in $G(4,V)\times\mathbb A^1$ is integral
and flat, since its local rings have no $\mathbb C[t]$-torsion. The
special fiber has pure-dimensional support of dimension $D$. Its
fundamental cycle has the required class, as one sees by pushing
forward the divisor of $t/(t-1)$ on the closure over $\mathbb P^1$.

On the dense exact-rank locus in $X_t$, mark the two inner one-dimensional subspaces,
their span $\Lambda_{1,t}$, and the inverse graph transform $\Lambda_{2,t}\subset H_2$
of the moving outer two-plane. This locus is nonempty: choose one
one-dimensional subspace in each inner support, and extend it to a two-plane whose
projection modulo the opposite outer support has rank two. The sum
has exact outer intersections, and the inner intersections are exact
for general choices. Take the proper closure of this marked locus.
Write $\pi:V=F_p\oplus H'\to H'$ for the projection. On the special
fiber set $\Lambda_3=\Lambda\cap F_p$ and $r=\dim\pi(\Lambda)$. Every $\Lambda$ admits limiting marks
$\Lambda_1\subset\Lambda$, $\Lambda_2\subset \Lambda_3\cap H_2$, and $\Lambda_2$ contains the
limiting moving inner one-dimensional subspace, which also belongs to $\Lambda_1$. In particular
$r\le2$. If $\dim T(\Lambda_2)=2$, then $\pi(\Lambda)\subset T(\Lambda_2)$: on
the exact-rank locus $T(\Lambda_{2,t})=\pi(\Lambda_t)$, and the rank-two
image of $\Lambda_2$ varies regularly on that open.

Call $\Lambda_1$ \emph{focal} if $\Lambda_1\subset F_p$. Such a $\Lambda_1$ lies in $A_+$
and meets $A_-$. A nonfocal $\Lambda_1$ has the form
\begin{equation}\label{nr:two-row-kernels}
 \Lambda_1=\langle v_1,u_1+T(v_1)\rangle,\qquad
 0\ne v_1\in\alpha\subset A_-,\quad u_1\in A_+/\alpha.
\end{equation}
Indeed, distinct limiting endpoints give their span in $A_+$.
Otherwise choose local generators tending to the same nonzero
$v_1$. Their difference before graph transform lies in $A_+$, and
its $H'$-coordinate after graph transform is $t$ times a vector
tending to $T(v_1)$. Along a normalized curve in the marked family,
divide the difference modulo the fixed endpoint one-dimensional subspace by its order.
If its limit has nonzero $H'$-coordinate the order equals that of $t$,
giving \eqref{nr:two-row-kernels}; otherwise the limit is focal.
All focal kernels meeting $A_-$ also lie in the closure of the
nonfocal family, by letting the offset along $\Lambda_1/\alpha$ tend to infinity.

Let $\rho:V\to F_p/(H_2+F_a)$ kill $H'$. Every $\Lambda_t$ contains
three independent directions killed by $\rho$, namely its fixed
inner one-dimensional subspace and a moving outer two-plane; these are disjoint by the
cross-intersection calculation. Hence every limit satisfies
\begin{equation}\label{nr:two-row-rho}
 \operatorname{rank}(\rho|_\Lambda)\le1.
\end{equation}

\smallskip
\noindent\emph{Nonfocal kernels.}
The kernels in \eqref{nr:two-row-kernels} vary in dimension $a+b-2$.
If $r=1$, choose $\Lambda_2$ through $\alpha$ in dimension $p-\epsilon-2$,
then $\Lambda_3\supset \Lambda_2$ in dimension $p-3$; necessarily $\Lambda=\Lambda_1+\Lambda_3$.
The bound is $D-1$. If $r=2$, then $\Lambda_2=\Lambda_3$. When $\dim T(\Lambda_3)=1$,
choose $\Lambda_3$ in dimension $p-\epsilon-q-1$ and extend $\Lambda_1+\Lambda_3$ in
dimension at most $p+q-4$, again giving $D-1$. A negative choice
dimension denotes an empty stratum. The case $r=0$ cannot occur.

The remaining nonfocal locus, with $r=2$ and $T(\Lambda_3)$ of rank two,
is contained in the open incidence obtained by choosing
\begin{equation}\label{nr:two-row-main}
 \begin{gathered}
 \Lambda_1\text{ as in \eqref{nr:two-row-kernels}},\quad
 \alpha\subset \Lambda_3\subset H_2,\quad \dim \Lambda_3=2,\quad \dim T(\Lambda_3)=2,\\
 \Lambda_1+\Lambda_3\subset\Lambda\subset \pi^{-1}T(\Lambda_3),\qquad \dim\pi(\Lambda)=2.
 \end{gathered}
\end{equation}
The choices contribute $a+b-2$, $p-\epsilon-2$, and $p-2$ parameters.
The incidence is irreducible, and generically $\Lambda_3\cap A_+=\alpha$
since $p-\epsilon-h\ge2$. Hence $\Lambda_3$, $\alpha$ and $\Lambda_1$ are recovered
from $\Lambda$, with $\Lambda_1=\Lambda\cap(A_++T(\alpha))$. The image has
dimension $D$.

\smallskip
\noindent\emph{Focal kernels.}
For all focal kernels, marking a one-dimensional subspace in $\Lambda_1\cap A_-$ gives a bound
$a+b-3$. When $\Lambda_1\subset H_2$, the bounds in I, II, III are
\begin{equation}\label{nr:two-row-focal-bases}
 f_{\mathrm I}=a+b-\epsilon-3,\qquad
 f_{\mathrm {II}}=2b-4,\qquad f_{\mathrm {III}}=a+b-3.
\end{equation}
For I, choose a one-dimensional subspace in $A_-$ and extend it in $H$; for II, use
$\Lambda_1\in G(2,F'_b)$ without marking an endpoint. For III the bound includes
the limiting one-dimensional subspace of the fixed inner step.

When $r=2$, one has $\Lambda_3=\Lambda_2=\Lambda_1$, and $T(\Lambda_1)$ fixes the projected plane.
The graph lifts have dimension $2(p-2)$. In I this yields $D-1$.
In II, \eqref{nr:two-row-rho} has codimension $e-1$ on the lifts,
because the map to $\operatorname{Hom}(T(\Lambda_1),F_p/(H_2+F_a))$ is
surjective. This again gives $D-1$. In III the following stronger
condition is needed.

Let $\alpha$ denote the limiting fixed inner one-dimensional subspace. Work along a
normalized curve through the marked limit with generic point in
the exact-rank locus. Let $v_t$ generate the fixed inner one-dimensional subspace and
reduce to a nonzero $v_1\in\alpha$. Choose a complement $H''$ to $\Lambda_1$
in $H_2$. Projection to $\Lambda_1$ along $H''$ is an isomorphism on $\Lambda_{2,t}$
over the local discrete valuation ring, so there is $u_t\in \Lambda_{2,t}$
with the same projection to $\Lambda_1$ as $v_t$. The vector
$v_t-u_t-tT(u_t)$ belongs to the tautological plane, with
$v_t-u_t\in H''$. If the order of $v_t-u_t$ were smaller than that
of $t$, division by its order would give a nonzero vector in
$H''\cap\Lambda$, which is impossible since $\Lambda\cap F_p=\Lambda_1$.
Division is legitimate because the tautological plane has locally
free quotient. Dividing by $t$ now proves that $\Lambda$ contains a
vector whose $H'$-coordinate generates $T(\alpha)$ and whose
$F_p$-coordinate lies in $H_2$. In other words the graph lift
must send the specified one-dimensional subspace $T(\alpha)\subset T(\Lambda_1)$ into $H_2/\Lambda_1$.
This costs $\epsilon$ dimensions instead of the $\epsilon-1$
from \eqref{nr:two-row-rho} alone. Together with
\eqref{nr:two-row-focal-bases}, it gives $D-1$ in III.

The remaining focal bounds are recorded as deficits from $D$.
A dash denotes an empty stratum and $\delta=a-b$ in column II.
\[
\begin{array}{l|c|c|c}
 \text{Focal stratum} & \mathrm I & \mathrm {II} & \mathrm {III}\\ \hline
 r=1,\ \Lambda_3\subset H_2,\ \dim T(\Lambda_3)=3 & \epsilon+1&\delta+2&1\\
 r=1,\ \Lambda_3\subset H_2,\ \dim T(\Lambda_3)=2 & \epsilon+2&\delta+3&2\\
 r=1,\ \Lambda_3\not\subset H_2,\ \Lambda_1\subset H_2 &2&2&1\\
 r=1,\ \Lambda_1\not\subset H_2,\ \dim T(\Lambda_2)=2 &1&1&\text{--}\\
 r=1,\ \Lambda_1\not\subset H_2,\ \dim T(\Lambda_2)=1 &2&2&\text{--}\\
 r=0,\ \Lambda_1\subset H_2 &5&5&4\\
 r=0,\ \Lambda_1\not\subset H_2 &3&3&\text{--}
\end{array}
\]
For $r=1$ and $\Lambda_3\subset H_2$, choose $\Lambda_3/\Lambda_1$ in dimension
$p-\epsilon-3$ and the projected one-dimensional subspace in $T(\Lambda_3)$ in dimension at
most two when $T|_{\Lambda_3}$ is injective. At rank two, choose $\Lambda_3/\Lambda_1$ in
dimension $p-\epsilon-q-1$ and allow an arbitrary projected one-dimensional subspace
in $H'$, in dimension $q-1$. In both cases the lift adds $p-3$.
When $\Lambda_3\not\subset H_2$ but $\Lambda_1\subset H_2$, one has $\Lambda_2=\Lambda_1$;
the projected one-dimensional subspace lies in $T(\Lambda_1)$, and the choices of $\Lambda_3/\Lambda_1$ and
the lift normally add $2(p-3)$. If $e>0$, this bound decreases by
at least $e-1$ by \eqref{nr:two-row-rho}: represent the latter
choices by a nonzero vector $v_1\in F_p/\Lambda_1$ and a lift of a fixed
generator of the projected one-dimensional subspace. The linear map of pairs to
$(F_p/(H_2+F_a))^2$ is surjective, and the rank-at-most-one
condition has codimension $e-1$. The presentation fibers, which
rescale $v_1$ and add its multiples to the lift, have dimension two.
When $\Lambda_1\not\subset H_2$, set $L=\Lambda_1\cap H_2$; then $\Lambda_3=\Lambda_1+\Lambda_2$.
Choose $\Lambda_2$ through $L$ in dimension $p-\epsilon-2$ and a projected
one-dimensional subspace in $T(\Lambda_2)$ in dimension one; at rank-one $T(\Lambda_2)$ use
$p-\epsilon-q-1$ and $q-1$ instead. The lift still adds $p-3$.
Finally, at $r=0$, if $\Lambda_1\subset H_2$, extensions inside $F_p$ cost
$2(p-4)$, with a saving of at least $e-1$ for $e>0$ by applying the
same rank condition to ordered bases of $\Lambda/\Lambda_1$.
Otherwise choose $\Lambda_2$ through $L$ and extend $\Lambda_1+\Lambda_2$ inside $F_p$,
for a total of $(p-\epsilon-2)+(p-4)$ extra parameters.

All exceptional strata have dimension less than $D$. The nonzero
pure special cycle therefore has reduced support $X$ equal to the
closure of the image of \eqref{nr:two-row-main}. Its multiplicity is
one: the sorted union of the four parts is a coefficient-one
Littlewood--Richardson term, by transposing the componentwise-sum
term. It fits in the $4\times m$ rectangle.

\smallskip
\noindent\emph{Intrinsic recovery when $p\ge\dim A_++\epsilon+2$.}
Let $\mathcal K$ be the closure of the nonfocal kernel family.
For a general nonfocal $\Lambda_1$, choose a general $(q+3+\epsilon)$-plane
$F_{q+3+\epsilon}\supset \Lambda_1$. We have $F_{q+3+\epsilon}\cap A_+=\alpha$ and
$F_{q+3+\epsilon}\cap(A_++T(\alpha))=\Lambda_1$. Thus \emph{every} $\Lambda\in X$ inside $F_{q+3+\epsilon}$
contains $\Lambda_1$: a focal kernel is impossible, and any nonfocal kernel
in $F_{q+3+\epsilon}$ must have the same $\alpha$ and lie in $A_++T(\alpha)$.

In $V/\Lambda_1$ set $U_1=(F_p+\Lambda_1)/\Lambda_1$ and $U_2=(H_2+\Lambda_1)/\Lambda_1$, and let $D_i=(F_{q+3+\epsilon}/\Lambda_1)\cap U_i$.
The dimensions of $D_2,D_1$ are $2,2+\epsilon$, and $F_{q+3+\epsilon}/\Lambda_1$ surjects
onto $H'/T(\alpha)$. The induced map $U_2\simeq H_2/\alpha
\to H'/T(\alpha)$ is surjective, and its kernel avoids general $D_2$,
as $q-1\ge2$. For a one-dimensional subspace $L\subset D_2$ take its image
under this map as the projection to $H'/T(\alpha)$ of $\Lambda/\Lambda_1$.
The lifts modulo $L$ vary in an affine space of dimension
$\dim D_1-1=1+\epsilon$. They all give completions in
\eqref{nr:two-row-main}, and their common intersection modulo $\Lambda_1$
is $L$. Varying $L$ shows
\[
 \Lambda_1=\bigcap_{\Lambda\in X,\,\Lambda\subset F_{q+3+\epsilon}}\Lambda .
\]
This recovers $\mathcal K$ intrinsically: the proper incidence of
$F_{q+3+\epsilon}$ containing a member of $\mathcal K$ maps onto the sweep of the
$F_{q+3+\epsilon}$ containing a member of $X$. One inclusion follows because each
$\Lambda\in X$ has a marked kernel, and the other holds on a dense
open of the irreducible incidence by the displayed completions,
hence everywhere by closedness. Its good open maps to a dense
constructible set in the sweep and recovers a dense subset of
$\mathcal K$. In particular the family obtained by taking the closure
of the recovered kernels on a dense open is independent of that open.

The linear point support of $\mathcal K$ is $R=A_++T(A_-)$.
For a general $v\in R$, the unique $\Lambda_1\in\mathcal K$ containing
$v$ is $\langle v,Nv\rangle$, where $N(A_+)=0$ and
$N(Tu)=u$ for $u\in A_-$. Its rank is $\dim A_-\ge2$.
Lemma~\ref{nr:two-row-nilpotent} applies.

\smallskip
\noindent\emph{Intrinsic recovery when $p<\dim A_++\epsilon+2$.}
This can occur only in I or II: in III the inequality
$p-\epsilon-b\ge2$ was already checked. Thus $A_+=F_a$.
Set $g=\lambda_1-\lambda_2$, so $p-a=g+1$ and $1\le g\le\epsilon$.
Recover instead the family $\mathcal J$ of three-planes
$\Lambda'=\Lambda_1+\Lambda_3$ from \eqref{nr:two-row-main}, taking its closure.
Every $\Lambda\in X$ contains some $\Lambda'\in\mathcal J$ by properness.
For general $\Lambda'$ choose a general $(q+g+2)$-plane $F_{q+g+2}\supset \Lambda'$.
In $V/\Lambda'$ the excess dimensions against $(F_a+\Lambda')/\Lambda'$ and
$(H_2+\Lambda')/\Lambda'$ are respectively $a+g+1-p=0$ and
$g-\epsilon\le0$. Thus $F_{q+g+2}\cap F_a=\alpha$, $F_{q+g+2}\cap H_2=\Lambda_3$,
and $\pi(F_{q+g+2})=H'$. Every $\Lambda\in X$ inside $F_{q+g+2}$ has the unique
possible marks $\Lambda_1$ and $\Lambda_2=\Lambda_3$: the argument for $\Lambda_1$ is the same
as above, and $\Lambda_2$ is a two-plane in $F_{q+g+2}\cap H_2$. It contains $\Lambda'$.

Conversely the one-dimensional subspaces of $(F_{q+g+2}\cap\pi^{-1}T(\Lambda_3))/\Lambda'$ projecting
nontrivially to $T(\Lambda_3)/T(\alpha)$ form an affine space of dimension
$g$, and give completions in \eqref{nr:two-row-main}. As $g\ge1$,
their common intersection is exactly $\Lambda'$. The same proper-incidence
argument, now over $\mathcal J$, recovers $\mathcal J$ intrinsically
from the sweep of $F_{q+g+2}$.

Set $\Gamma=H_2+F_a$ and $R=\Gamma+T(F'_b)$. For general $v\in R$,
write $v=v_2+v_3+T(v_1)$ with $v_2\in F_a$, $v_3\in H_2\setminus H$,
and $\alpha=\langle v_1\rangle\subset F'_b$. Every $\Lambda'\in\mathcal J$
containing $v$ contains $\alpha$: on the main incidence one has
$\alpha\subset \Lambda'$ and $\pi(\Lambda')\subset T(\alpha)$, and the incidences
survive in the proper graph of the one-dimensional subspace mark. The nonzero projection
of $v$ fixes that one-dimensional subspace. For $u_1=v_3+u_2$ with $u_2\in H$ and
$T(u_1)\notin T(\alpha)$, the three-plane $\langle v_1,v,u_1\rangle$
belongs to the main family, with $\Lambda_3=\langle v_1,u_1\rangle$ and
$\Lambda_1=\langle v_1,v-u_1\rangle$. Such $u_2$ fill a nonempty open, since
$T$ is injective on $H$ and $h\ge2$. Varying $u_2$ modulo $\alpha$
gives distinct $\Lambda_3$ because $v_3\notin H$. Therefore two such
three-planes already intersect in $\langle v_1,v\rangle$.
This also proves that $R$ is the linear point support of
$\mathcal J$. Thus the intrinsic map
\[
 [v]\longmapsto
 \bigcap_{\Lambda'\in\mathcal J,\,v\in \Lambda'}\Lambda'
\]
is $[v\wedge Nv]$ for $N(\Gamma)=0$ and $N(Tu)=u$ for $u\in F'_b$.
Its rank is $b\ge2$, so Lemma~\ref{nr:two-row-nilpotent} applies
in this case as well.
\end{proof}

\begin{Ex}
In $G(4,12)$ the square
 $\sigma_{5,3}^2$ is non-rigid by Proposition~\ref{nr:two-row-nested-collision}.
 Here $m=8$ lies in the interval $6\leq m\leq9$. The collision gives a
 nonprojected representative of this $31$-term class.
\end{Ex}

We next use the matroid of a $k$-plane in a fixed coordinate basis.
Its ground set is the coordinate index set, its bases are the
$k$-element sets $I$ for which $p_I\ne0$, and its rank function
$\operatorname{rk}(J)$ is the dimension of the coordinate projection
onto the indices in $J$. For a family of planes its generic matroid
is the matroid at a general point. An independent set has rank equal
to its cardinality, a circuit is a minimally dependent set, and a
circuit is spanning if its rank equals the rank of the ground set.
A flat is an index set whose rank increases when any outside index
is added. Restriction to a subset keeps the rank function on that
subset. A matroid is connected if it is not a direct sum of
restrictions to two nonempty sets; a connected flat has connected
restriction. A loop is an index of rank zero, and a uniform matroid of
rank $j$ has every $j$-element subset as a basis.

A lattice-path matroid is specified by two increasing sequences,
an upper bound $a_1<\cdots<a_k$ and a lower bound
$\bar b_1<\cdots<\bar b_k$, with $\bar b_i\leq a_i$.
Its bases are the increasing sequences $(i_1,\ldots,i_k)$ with
$\bar b_j\leq i_j\leq a_j$ for all $j$. For the row supports in the proof
below, the transversal matroid is the matroid whose bases are
the sets of coordinates admitting a matching to the rows, using
only coordinates in each row's support.

\begin{Lem}[Bonin--de Mier {\cite[Corollary~5.4(a)]{nrBoninDeMier}}]
\label{nr:two-row-fundamental}
A connected lattice-path matroid has no two incomparable intersecting
fundamental flats whose union is a proper subset of the ground set.
Here a proper nontrivial connected flat is fundamental if there is a spanning
circuit whose intersection with the flat is a basis of the flat.
\end{Lem}

\begin{Prop}\label{nr:two-row-stable-checker}
Let $m=n-4$, and let $\lambda=(\lambda_1,\lambda_2)$ and
$\mu=(\mu_1,\mu_2)$ be strict partitions with two positive parts
and $\lambda_1,\mu_1<m$. If
\[
 m\geq \min(\lambda_1+\mu_2,\mu_1+\lambda_2)+1,
\]
then $\sigma_\lambda\sigma_\mu$ in $G(4,n)$ has an integral
representative that is not a Richardson variety.
\end{Prop}
\begin{proof}
Exchange the factors so that $\lambda_1+\mu_2\le \mu_1+\lambda_2$.
Let $a_i=m+i-\lambda_i$ and $b_i=m+i-\mu_i$ for $i=1,2$.
Fix a basis $e_1,\ldots,e_n$ and let $F_\bullet,G_\bullet$ be the
opposite complete flags spanned by the first and last basis vectors,
respectively. We take $F_{a_2}$ and $G_{b_2}$ as the outer steps:
these are the subspaces that $\Lambda$ must meet in dimension at least
two. Since $a_2+b_2\geq n$, we have
\[
 V=F_{n-b_2}\oplus(F_{a_2}\cap G_{b_2})\oplus G_{n-a_2}.
\]
The dimensions of these summands are $\mu_2+2$,
$s=m-\lambda_2-\mu_2$, and $\lambda_2+2$, respectively.

The inner steps are the smaller subspaces in the two outer steps
that $\Lambda$ must meet in dimension at least one. Choose them as
\[
 F'_{a_1}=H^{(1)}\oplus P\subset F_{a_2},\qquad
 G'_{b_1}=H^{(2)}\oplus Q_0\subset G_{b_2},
\]
where $H^{(1)}\subset F_{n-b_2}$ and $H^{(2)}\subset G_{n-a_2}$
are the parts in the two complementary summands, and
$P,Q_0\subset F_{a_2}\cap G_{b_2}$ are the parts in the common
summand. Write $p_0=\dim P$, $q_0=\dim Q_0$, and
$r_0=\dim(P\cap Q_0)$. All these subspaces are coordinate subspaces
in the chosen basis. Each pair of inner and outer steps extends to
a complete flag; unlike the reference flags, these resulting flags
need not be opposite. Let $Z$ be the intersection of the Schubert
varieties given by the two pairs of steps.

Mark the two-planes $\Lambda_1\subset\Lambda\cap F_{a_2}$, $\Lambda_2\subset\Lambda\cap G_{b_2}$
meeting $F'_{a_1},G'_{b_1}$, respectively. The disjoint marked pairs form an
integral open of dimension
\[
 N=a_1+\dim F_{a_2}+b_1+\dim G_{b_2}-6=4m-|\lambda|-|\mu|.
\]
Their image has dimension $N$ as soon as a general marked pair is
recovered by intersection with $F_{a_2}$ and $G_{b_2}$. This
holds for our choices: the marked two-planes can project with
full rank to $F_{n-b_2}$ and $G_{n-a_2}$, respectively. For pairs sharing a one-dimensional subspace $L$ in $F_{a_2}\cap G_{b_2}$,
the extension from $\Lambda_1+\Lambda_2$ to $\Lambda$ adds $m$ parameters.
The upper bounds obtained by choosing $L,\Lambda_1,\Lambda_2$ give deficits from $N$
of at least
\[
 \begin{cases}
 1,&L\not\subset P,\ L\not\subset Q_0,\\
 \dim H^{(1)}-\mu_2,&L\subset P,\ L\not\subset Q_0,\\
 \dim H^{(2)}-\lambda_2,&L\subset Q_0,\ L\not\subset P,\\
 m+1-\lambda_1-\mu_1-r_0,&L\subset P\cap Q_0.
 \end{cases}
\]
Indeed, choosing $L$ takes at most $s-1$, $p_0-1$, $q_0-1$, or
$r_0-1$, respectively. A marked two-plane through $L$ costs the
dimension of its inner step minus one if $L$ is not inside the
inner step, and the dimension of its outer step minus two if
it is. If $\Lambda_1=\Lambda_2$, then this plane lies in $F_{a_2}\cap G_{b_2}$ and meets $P,Q_0$.
Its dimension bound is the maximum of $p_0+q_0-2$ (distinct
marked one-dimensional subspaces) and $r_0+s-3$ (a common one-dimensional subspace), disregarding empty
cases. Extensions to $\Lambda$ add $2m$.

If $\lambda_1+\mu_2+1\le m\le \lambda_1+\mu_1$, take
\[
 p_0=m-\lambda_1-\mu_2,\quad q_0=\max(0,m-\mu_1-\lambda_2-1),\quad r_0=0.
\]
Choose $P,Q_0$ disjoint with complement $Z_0$ in $F_{a_2}\cap G_{b_2}$.
This complement has positive dimension: it is $\lambda_1+\mu_1+1-m$
if $q_0>0$ and $\lambda_1-\lambda_2$ otherwise. Choose $\dim H^{(1)}=\mu_2+1$ and
$\dim H^{(2)}=b_1-q_0\ge2$. The deficits for the shared one-dimensional subspace are
positive (when $q_0>0$, $\dim H^{(2)}=\lambda_2+2$), and coincident planes
are absent if $q_0=0$ and otherwise have deficit at least three.

If $m\ge \lambda_1+\mu_1+1$, instead take $H^{(1)}=F_{n-b_2}$, $H^{(2)}=G_{n-a_2}$, and
\[
 p_0=m-\lambda_1-\mu_2-1,\qquad q_0=m-\mu_1-\lambda_2-1,\qquad
 r_0=\max(0,m-\lambda_1-\mu_1-2)+1.
\]
These integers give $p_0,q_0\ge1$, $r_0\le\min(p_0,q_0)$
and a positive-dimensional complement $Z_0$ to $P+Q_0$.
The deficits for the shared one-dimensional subspace are positive and the coincident-plane
deficits are at least three.

In both ranges the image of the disjoint marked pairs has the
expected dimension, and every other marked stratum has smaller
dimension. Every component of the intersection has dimension
at least $N$, so the reduced intersection is integral. On the
general locus with exact inner and outer intersections and
$\Lambda_1\cap \Lambda_2=0$, the two Schubert varieties are smooth and their
tangent conditions are independent: in
$\operatorname{Hom}(\Lambda,V/\Lambda)$ the first tests only
the restriction to $\Lambda_1$ and the second only the restriction to
$\Lambda_2$. More explicitly, the two conditions of the first flag
test the images of $\Lambda_1$ and of its inner one-dimensional subspace modulo that flag
step plus $\Lambda$; those of the other flag use $\Lambda_2$ and its
inner one-dimensional subspace. Hence the intersection is transverse there and
represents the stated product with multiplicity one.

It remains to exclude every Richardson presentation.
In the chosen basis, the generic
Pl\"ucker matroid of the intersection is the transversal matroid
with four row supports $F'_{a_1},F_{a_2},G'_{b_1},G_{b_2}$: rows are general vectors in
those supports, and a basis minor is generically nonzero exactly
when its columns can be matched to the four rows. We give two
intersecting incomparable fundamental flats with proper union.

In the first range take the coordinate set of $F_{n-b_2}$ and the
complement of the coordinate set of $F'_{a_1}$. These are flats of
ranks two and three, since outside each set a column supplies
a row unavailable inside. The first restriction is uniform
and connected. In the second there is a spanning four-circuit
consisting of one coordinate in $F_{n-b_2}\setminus H^{(1)}$, one in $Z_0$,
and two in $H^{(2)}$. Indeed each deletion has a matching on the
three available rows. All other nonloop elements are in the
same component as that circuit, since it spans the restriction.
In the ambient matroid, two coordinates in $H^{(1)}$, two in
$H^{(2)}$, and one in $Z_0$ form a spanning five-circuit, by the
same deletion test. It meets both flats in bases. The two flats
meet in $F_{n-b_2}\setminus H^{(1)}$ and their union misses $P$.

In the second range take the coordinate complements of $F'_{a_1}$ and
$G'_{b_1}$, flats of rank three. If $\dim Z_0\ge2$, two coordinates
in $Z_0$ and two in $G_{n-a_2}$ give a spanning four-circuit in the
first restriction, and use $F_{n-b_2}$ instead of $G_{n-a_2}$ for the second.
If $\dim Z_0=1$, both $P$ and $Q_0$ have coordinates outside
their intersection. Use one coordinate in $Q_0$ outside $P$,
one in $Z_0$, and two in $G_{n-a_2}$ for the first circuit, and the
symmetric choice for the second. These circuits prove
connectedness as above. Two coordinates from each of $F_{n-b_2},G_{n-a_2}$
and one from $Z_0$ give an ambient spanning circuit meeting
both flats in bases. They are incomparable, meet in $Z_0$,
and their union misses $P\cap Q_0$.

In both ranges the ambient matroid is connected since it has a
spanning circuit and has no loops. Lemma~\ref{nr:two-row-fundamental}
excludes a lattice-path matroid. For a Richardson variety in a
coordinate opposite pair, the nonzero Pl\"ucker bases are just
the increasing sequences between its two pivot sequences, which
form a lattice-path matroid. Finally, if our $Z$ were Richardson
for another opposite pair, the adapted diagonal torus for that
pair and the present diagonal torus would both be maximal tori of
the connected linear stabilizer. They are conjugate there. After
conjugation their one-dimensional coordinate subspaces agree up to permutation, so
the existence of the indicated fundamental flats would contradict
the lattice-path criterion for that presentation as well.
\end{proof}

\begin{Ex}
At width $7$ in $G(4,11)$, the class $\sigma_{4,2}^2$
 is non-rigid by Proposition~\ref{nr:two-row-stable-checker}, since
 $7=4+2+1$.
\end{Ex}

\begin{Lem}\label{nr:two-row-ordinary-lift}
Let $Y\subset G(4,H)$ be integral, where $\dim H=n-k+4$, and suppose
all Schubert terms of its class have at most four parts. For
$V=H\oplus H'$ with $\dim H'=k-4$, let $Z$ be the image of the
incidence of $\Lambda'\in Y$ and $\Lambda'\subset\Lambda\in G(k,V)$.
If $Y$ is not Richardson, neither is $Z$. If
$[Y]=\sigma_\lambda\sigma_\mu$ for two partitions with at most
two parts, then $[Z]=\sigma_\lambda\sigma_\mu$ at the same width.
\end{Lem}
\begin{proof}
By Lemma~\ref{nr:transfers}, the lift keeps the partition labels,
appending zero parts. By Theorem~\ref{nr:lr}, no other labels occur
in the larger-rank product since the lengths of the two input partitions sum to at most
four.

If $Z$ were a Richardson variety, both of its defining
partitions would have at most four positive parts. Indeed each
nonzero Littlewood--Richardson term contains both factors, and
all terms of $[Z]$ have at most four positive parts. Choose a
general complement $H''$ to $H$ in $V$. The locus in $Z$ of planes
containing $H''$ maps in $G(4,V/H'')$ to exactly $Y$, under the
identification $V/H''\simeq H$: such a plane meets $H$ in its
unique marked four-plane.

On the other hand, for general $H''$ the two defining opposite
flags project to opposite flags on $V/H''$. For example, the image
of each sum of flag steps has dimension the minimum of its
dimension and $\dim(V/H'')$, so the projected initial steps have
the opposite cross-intersection dimensions. The essential steps
for both partitions occur at rows at most four and project
injectively; their incidences with a plane containing $H''$ are
exactly the quotient incidences. Thus the projected locus is
Richardson, a contradiction.
\end{proof}

\begin{Ex}
At width $10$, the class
 $\sigma_{6,4}\sigma_{7,4}$ is non-rigid in $G(4,14)$ by
 Proposition~\ref{nr:two-row-nested-collision}. Lemma~\ref{nr:two-row-ordinary-lift}
 then gives non-rigidity of the same product in $G(5,15)$.
\end{Ex}

\begin{proof}[Proof of Theorem~\ref{nr:two-row-products}]
A unit factor gives only one Schubert term. If a factor has one positive part, apply
Theorem~\ref{nr:pieri}. If a two-row factor is rectangular,
apply Theorem~\ref{nr:tall-rectangle}. Rank three is covered by
Theorem~\ref{nr:rank-three}. In rank two the two last incidence
steps force every plane of a Richardson representative to lie in
their common support. Inside that support the two factors are
one-row classes, obtained by subtracting each last part from its
factor. The fixed-support pushforward preserves distinct terms,
so Theorem~\ref{nr:pieri} and Lemma~\ref{nr:transfers} apply.
In rank one there is no multiple-term product.

It remains to prove the result for two strict two-row factors.
By Lemma~\ref{nr:two-row-ordinary-lift} it suffices to work in
$G(4,m+4)$ at the same width $m$. If a first part is $m$, then
its first step forces a one-dimensional subspace. Quotienting by it drops that
first part: the rank-two condition on its second step becomes
rank one, and the essential steps of the opposite flag avoid the
one-dimensional subspace and induce the same partition. The quotient flags are
opposite. The pushforward under the inclusion with a fixed one-dimensional subspace prepends $m$ to each Schubert
term, so Theorem~\ref{nr:rank-three} and Lemma~\ref{nr:transfers}
apply.

Assume both first parts are less than $m$, and write the factors
as $(u,v),(w,v+\epsilon)$ with $\epsilon\ge0$. If
$m\ge\min(u+v+\epsilon,w+v)+1$, use
Proposition~\ref{nr:two-row-stable-checker}. In the remaining
range with $m\ge2v+\epsilon$, use
Proposition~\ref{nr:two-row-nested-collision}.

Finally let $m<2v+\epsilon$ and set $t=2v+\epsilon-m>0$.
The opposite outer incidence subspaces are disjoint, and any
four-plane meeting each in dimension at least two lies in their
sum, of codimension $t$. In that fixed support the same flags
define the product of $(u-t,v-t)$ and $(w-t,v+\epsilon-t)$,
with width $m-t$. Both shapes remain strict and their second
parts remain positive: $m>v+\epsilon$ implies $t<v$.
Their second parts sum to $m-t$, so this is the lower endpoint
of Proposition~\ref{nr:two-row-nested-collision}. Its pushforward
has the desired class by Lemma~\ref{nr:transfers}. It is still not
Richardson: a full ambient diagonal torus stabilizing
the image would preserve the linear span of all its members and
induce a full diagonal torus there. Extending this torus across a
complement in the fixed support would contradict the torus
obstruction established by the collision construction.
\end{proof}

\begin{Ex}
The collision in Proposition~\ref{nr:two-row-nested-collision}
gives nonprojected representatives of
\[
 \sigma_{6,4}\sigma_{7,4},\quad
 \sigma_{6,4}\sigma_{7,5}
 \quad\text{in }G(4,14),
 \qquad
 \sigma_{7,4}\sigma_{7,5}\quad\text{in }G(4,15).
\]
The last product uses Case II, with equal first parts and unequal
second parts. A Case III example is
$\sigma_{9,5}\sigma_{8,6}$ in $G(4,17)$. The product
$\sigma_{8,5}\sigma_{10,8}$ in $G(4,17)$ uses the three-plane
recovery from the proof of Proposition~\ref{nr:two-row-nested-collision},
where its parameters $g$ and $\epsilon$ both equal $3$.
For reference the following pairs of distinct Littlewood--Richardson
terms verify the multiple-term condition directly. In each row the
first displayed factor is the base partition. The reading words,
separated by rows, are read from right to left in each skew row.
\[
\begin{array}{c|l|l}
\text{Factors} & \text{First term and reading word}
 & \text{Second term and reading word}\\ \hline
(6,4),(7,4) & (10,10,1):\,1^4|2^4 1^2|1
             & (10,9,2):\,1^4|2^3 1^2|21\\
(6,4),(7,5) & (10,10,2):\,1^4|2^4 1^2|21
             & (10,10,1,1):\,1^4|2^4 1^2|1|2\\
(7,4),(7,5) & (11,11,1):\,1^4|2^4 1^3|2
             & (11,10,2):\,1^4|2^3 1^3|2^2\\
(9,5),(8,6) & (13,13,2):\,1^4|2^4 1^4|2^2
             & (13,12,3):\,1^4|2^3 1^4|2^3\\
(8,5),(10,8) & (13,13,5):\,1^5|2^5 1^3|2^3 1^2
             & (13,13,4,1):\,1^5|2^5 1^3|2^2 1^2|2
\end{array}
\]
\end{Ex}


\subsection{Moving an inner mark}

We conclude with a construction for two longer partitions.
We move an inner marked subspace in one partial flag while keeping
the outer incidence conditions fixed.

\begin{Prop}\label{nr:moving-inner-mark}
Let $k=p+r$, where $p,r\ge2$, and set $m=n-k$. Consider the partitions
\[
 \lambda=(a,b^{p-1},e^{r-1},0),\qquad
 \mu=(c,d^{r-1},g^{p-1},0),
\]
where $a>b\ge e>0$ and $c\ge d\ge g>0$. Suppose
\[
 m\ge\max(a+g,c+e),
 \qquad a-b+p-2\ge g.
\]
Then $\sigma_\lambda\sigma_\mu$ has an integral representative which
is not a projected Richardson variety in any basis.
\end{Prop}
\begin{proof}
Set $w=m+k-2-e-g$ and write $V=F_w\oplus H_1\oplus H_2$ with dimensions $w$, $g+1$, and
$e+1$, respectively. In $F_w$ choose general subspaces $F_\beta,F'_{\gamma}$ of
dimensions $\beta=m+p-1-b-g$ and $\gamma=m+r-1-d-e$.
Set $S=F_\beta\cap F'_{\gamma}$ and $h=\dim S=\max(0,m-b-d)$.
Choose general $F_\alpha\subset F_\beta$ and $F'_{\eta}\subset F'_{\gamma}$ of dimensions
$\alpha=m-a-g$ and $\eta=m-c-e$.

Set $A=F_\alpha+H_1$ and $\delta=a-b+p-2-g$. Choose a general injection
$f:A\to F_\beta$ fixing $F_\alpha$, possible since $\beta=\dim A+\delta$.
Write $f_t=f+t\,\mathrm{pr}_{H_1}$. For $t\ne0$ the two partial flags
\[
 f_t(A)\subset F_\beta+H_1\subset F_w+H_1,\qquad
 F'_{\eta}+H_2\subset F'_{\gamma}+H_2\subset F_w+H_2
\]
are opposite. In fact their outer spaces sum to $V$; the
intersections of an outer space with the opposite intermediate or
inner space have dimensions $\beta,\alpha$ or $\gamma,\eta$,
respectively (with $\alpha$ paired with $\beta$ and $\eta$ with
$\gamma$). The two intermediate spaces meet in $S$. The remaining crossings
are $F_\alpha\cap F'_{\gamma}$, $F_\beta\cap F'_{\eta}$, and $F_\alpha\cap F'_{\eta}$, respectively.
By generality inside $F_w$ they have dimensions
\[
 \max(0,\alpha+\gamma-\dim F_w),\quad
 \max(0,\beta+\eta-\dim F_w),\quad
 \max(0,\alpha+\eta-\dim F_w).
\]
These are the minimum dimensions for the corresponding pairs of
steps in $V$. The required incidence ranks in
these flags are $(1,p,k-1)$ and $(1,r,k-1)$, respectively, including
any redundant conditions.

Over the affine $t$-line, mark one-dimensional subspaces $x\subset H_1$, $y\subset H_2$,
$L\subset F_\alpha+x$, $M\subset F'_{\eta}+y$. Mark a $p$-plane
$N\subset F_\beta+x$ containing $f_t(L)$ and an $r$-plane
$D\subset F'_{\gamma}+y$ containing $M$. This smooth projective tower has
relative dimension
\[
 (m-a)+(p-1)(\beta+1-p)+(m-c)+(r-1)(\gamma+1-r)
 = km-|\lambda|-|\mu|.
\]
In the Grassmann bundle of $k$-planes $\Lambda\subset F_w+x+y$, impose
$N+D\subset\Lambda$. Write $q=m-e-g>0$. This is the zero
scheme of the section $N\oplus D\to(F_w+x+y)/\Lambda$ of a bundle of
rank $kq$ on a smooth space of relative dimension
$km-|\lambda|-|\mu|+kq$.

When $N\cap D=0$ there is exactly one last choice, $\Lambda=N+D$.
If $s=\dim(N\cap D)>0$, the last fiber is a Grassmannian of dimension
$sq$. We bound the dimension of this locus by marking an $s$-plane
$K\subset N\cap D\subset S$. If $h=0$ there is no such stratum.
Otherwise, when neither $f_t(L)$ nor $M$ is in $K$, the conditions
$K\subset N$ and $K\subset D$ cost $s(\beta+1-p)$ and
$s(\gamma+1-r)$ parameters, respectively. Varying $K$ costs back
$s(h-s)$, so the net codimension in the tower is at least $sq+s^2$,
using $\beta+\gamma+2-k-h=q$.

When $K$ contains a marked one-dimensional subspace, specifying it imposes
restrictions on $K$ and on the original marks, but saves the cost of
one incidence in choosing the corresponding intermediate plane.
Here are the possibilities. In each nonempty row, $z$ is the codimension
in $S$ of the subspace where the specified one-dimensional subspace can lie.
The cost of fixing the indicated mark is measured before choosing
either intermediate plane.
\[
\begin{array}{c|c|c|c}
\text{mark contained in }K & z & \text{fixing cost}
  & \text{saving}\\ \hline
f_t(L)\subset F_\alpha & \beta-\alpha & \alpha & \beta+1-p\\
f(L)\not\subset F_\alpha,\ t=0 & \delta & \beta-1-\delta & \beta+1-p\\
M & \gamma-\eta & \eta & \gamma+1-r
\end{array}
\]
Indeed, these one-dimensional subspaces belong to $F_\alpha\cap S$, $f(A)\cap S$, and
$F'_{\eta}\cap S$, respectively. When $t\ne0$, $f_t(L)\subset F_w$
implies $L\subset F_\alpha$. In the second row, fixing $f(L)$ also
fixes $x$ because its inverse image is outside $F_\alpha$. In the
other rows the outer mark is free.

For exactly one specified one-dimensional subspace drawn from a subspace of codimension
$z$ in $S$, its choices and the choices of $K$ containing it have
dimension $(h-z-1)+(s-1)(h-s)$. Relative to freely choosing $K$,
this costs $z+1-s$ parameters. Thus the net adjustments to the
baseline $sq+s^2$ from the three rows are $p-s$, $p-s-1$, and $r-s$.
For two distinct specified one-dimensional subspaces the adjustments add, since one
chooses each one-dimensional subspace and then extends their two-plane to $K$.
If the two marks coincide, the allowable common one-dimensional subspace is
restricted by both subspaces. These restrictions have additive
codimension whenever the intersection contains a one-dimensional subspace: conditional
on $F_\beta,F'_{\gamma}$, the right subspace $F'_{\eta}\cap S$ is independently general
in $S$ relative to each of the two left subspaces. In this case
choosing the common subspace and then extending it to $K$ gives a cost
$z_{\mathrm{left}}+z_{\mathrm{right}}+1-s$ instead of the sum
$z_{\mathrm{left}}+z_{\mathrm{right}}+2-2s$. The net adjustment is
therefore the sum of the individual ones plus $s-1$.

All bounds are strictly greater than $sq$: when $s=1$ the individual
adjustments are nonnegative, and when $s\ge2$ the sum is at least
$-1$ since $s\le\min(p,r)$. Empty strata require no estimate.

In every fiber the boundary has dimension strictly smaller than
$km-|\lambda|-|\mu|$. Every component of a zero scheme of $kq$
equations has at least that dimension. The independent locus is
smooth and integral, since there it is isomorphic to an open
subset of the marked tower. It is nonempty: choose $M$ projecting
to $y$ and $D\cap F_w$ disjoint from $F_\beta$, which is possible because
$\gamma-h\ge r-1$. The zero scheme consequently has pure expected
codimension and is a local complete intersection; generic
reducedness and the absence of embedded components give integrality.
The same argument over the affine line gives an integral total
space. It is flat over the affine line since its local rings are
torsion-free over the corresponding base rings.

For $t\ne0$ the image is the Richardson variety above.
Indeed the flags' outer conditions put the $H_1,H_2$ projections in
one-dimensional subspaces; their other conditions give the required marks within
$\Lambda$. Conversely every marked point satisfies the flags'
conditions.

The proper map forgetting the marks is birational onto its image,
also at $t=0$. On a dense open, the nonzero outer projections of
$\Lambda$ recover $x,y$. One can require $D\cap F_w$ to miss $F_\beta$
and $N\cap F_w$ to miss $F'_{\gamma}$, since $\gamma-h\ge r-1$ and
$\beta-h\ge p-1$. For $t=0$ choose $f(L)$ outside $F'_{\gamma}$ first,
possible since the general $f(A)$ is not contained in $S$.
Then $\Lambda\cap(F_\beta+H_1)=N$ and $\Lambda\cap(F'_{\gamma}+H_2)=D$. The
intersection with $f_t(F_\alpha+x)$ recovers $f_t(L)$, and similarly
the intersection with $F'_{\eta}+y$ recovers $M$. These intersections
are generically one-dimensional: the respective codimensions of the inner
spaces in the marked intermediate spaces are
$\beta-\alpha=a-b+p-1\ge p-1$ and
$\gamma-\eta=c-d+r-1\ge r-1$. A general plane containing the
marked subspace therefore intersects the corresponding inner space
exactly in that subspace. The recovery conditions are nonempty open
conditions in the same integral tower. By flat specialization and
proper pushforward, the reduced image $Z$ at $t=0$ has class
$\sigma_\lambda\sigma_\mu$.

It remains to show $Z$ is not projected Richardson. On
$\bigwedge^k V$, keep the component of $H_1$-degree one, replace
its $H_1$ factor by its image under $f$, and project the resulting
exterior vector modulo $F_\alpha$. This linear map vanishes on $Z$:
on the dense locus $\Lambda=N+D$ the only possible $H_1$ direction
comes from $N$, which contains $f(L)$. After projection modulo
$F_\alpha$ the replaced $H_1$ factor is proportional to $f(L)$ if
$L\not\subset F_\alpha$; if $L\subset F_\alpha$ the retained wedge vanishes
already.

Choose independent $v_1,v_2\in H_1$ and set $u_i=f(v_i)$. Choose an
$(r-1)$-plane $C'\subset F'_{\gamma}$ disjoint from $F_\beta$, a one-dimensional subspace
$y\subset H_2$, and an $(p-2)$-plane $P\subset F_\beta$ independent
of $u_1,u_2$ modulo $F_\alpha$. The last choice is possible because
$\beta-\alpha\ge p$. Set $D=C'+y$, $M=y$, and $T=P+D$.
All four planes in Lemma~\ref{nr:skew}, summed with $T$, lie
in $Z$: for each, take $N$ to be the indicated two-plane plus $P$,
using as $L$ the span of $v_1$, $v_2$, or $v_1+v_2$ prescribed by
the test (for the plane spanned by $u_1,u_2$ use $L=\langle v_1\rangle$ and
$x=L$). But the exterior map is nonzero on the Pl\"ucker vector
of $T+\langle v_1,u_2\rangle$, because $T,u_1,u_2$ remain
independent modulo $F_\alpha$. Some scalar component of the map is
therefore an equation not in the span of decomposable equations by
Lemma~\ref{nr:skew}. Theorem~\ref{nr:positroid} finishes the proof.
\end{proof}

\begin{Ex}
For $k=4$ and $m=9$, take $p=r=2$ and $(a,b,e)=(c,d,g)=(6,4,2)$.
This gives a nonprojected representative of $\sigma_{6,4,2}^2$
in $G(4,13)$, a class with 30 distinct Schubert terms.
For $k=5$ and $m=9$, taking $(p,r)=(2,3)$ with the same parameters
gives a representative of
$\sigma_{6,4,2,2}\sigma_{6,4,4,2}$ in $G(5,14)$, a class
with 57 distinct Schubert terms. There is no upper width bound:
the same square has a witness in every $G(4,n)$ for $n\ge12$,
and the same rank-five product has a witness in every $G(5,n)$
for $n\ge13$. For each $k\ge4$ one may also use
$p=2$, $r=k-2$, and the same width and row lengths; the hypotheses
of Proposition~\ref{nr:moving-inner-mark} hold uniformly.
\end{Ex}

\section{Grassmannian of planes}\label{nr:rank-three-section}

In this section, we show that a Richardson class in rank three with
at least two Schubert terms has a representative that is not a
projected Richardson variety. For a representative $X$, we use its linear Pl\"ucker equation
space $I_1(X)$ as in Section~\ref{sec:projected-richardson}. It suffices to show that $I_1(X)$ is not spanned by decomposable forms.
By Lemma~\ref{nr:equations} and Theorem~\ref{nr:positroid}, this shows
that the representative is not projected Richardson for any choice of basis.

\subsection{Local algebra and specialization}

The ruled construction below is obtained from a family of
incidence schemes. We first record the local algebra and
specialization arguments used to check the special fiber.

\begin{Lem}[Complete intersections and flatness over a curve]
\label{nr:r3-commutative-algebra}
Let $M$ be a smooth variety and let $Z\subset M$ be the zero scheme of a
section of a vector bundle of rank $r$.  Suppose that $Z$ has a smooth
irreducible open subset of dimension $\dim M-r$ and that its complement
has dimension strictly smaller than $\dim M-r$.  Then $Z$ is integral
and is a local complete intersection.
Moreover, an integral scheme dominating a nonsingular curve is flat over
that curve.
\end{Lem}
\begin{proof}
Every irreducible component of a scheme cut out by $r$ equations has
codimension at most $r$. Thus the given open subset meets every
component of $Z$. Since it is irreducible, its closure is the only
component. The equations
have the expected codimension in a regular local ring and hence form a
regular sequence; see \cite[Tag 02JN]{nrStacks}.  A local complete
intersection is Cohen--Macaulay
\cite[Tag 00SB]{nrStacks}, and a Cohen--Macaulay ring has no embedded
associated primes \cite[Tag 0BUS]{nrStacks}.  Generic reducedness
therefore implies reducedness.  For the last assertion, the local rings of the integral scheme are
torsion free over the discrete valuation ring of the base. Hence they
are flat by \cite[Tag 0AUW]{nrStacks}.
\end{proof}

\begin{Lem}[Specializing a graph blowup]
\label{nr:r3-rees-base-change}
Let $R$ be a flat algebra over a discrete valuation ring with uniformizer
$s$, and let $I\subset R$ be an ideal. Write
$(I^j:s)=\{x\in R:sx\in I^j\}$. If
\[
 (I^j:s)=I^j\qquad\text{for every }j\geq1,
\]
then, with $I_0=I(R/sR)$, there is an isomorphism
\[
 \left(\bigoplus_{j\geq0}I^j\right)\otimes_R R/sR
       \simeq \bigoplus_{j\geq0}I_0^j.
\]
Consequently the blowup specializes to $\operatorname{Bl}_{I_0}
\operatorname{Spec}(R/sR)$.  If $R/sR$ is a domain and $I_0\ne0$, this
special fiber is integral. The saturation condition and the graded
isomorphism persist under localization and flat base change.
\end{Lem}
\begin{proof}
The saturation hypothesis is equivalent to
$I^j\cap sR=sI^j$.  Thus the image of $I^j/sI^j$ in $R/sR$ is exactly
$I_0^j$, and the map onto that image is injective. Taking relative
$\operatorname{Proj}$ gives the statement about blowups by
\cite[Tag 01OF]{nrStacks}. The Rees algebra of an ideal in a domain is
a subring of a polynomial ring, so it is again a domain. Finally,
the saturation condition says that multiplication by $s$ on $R/I^j$
is injective. This is preserved by flat base change.
\end{proof}

\begin{Lem}[The coincidence ideal]
\label{nr:r3-coincidence-ideal}
In a polynomial ring over $\mathbb C$, with independent variables
$r,\lambda,x,Z_1,\ldots,Z_h,w_1,\ldots,w_v$ and any additional
independent variables, set
\[
 J=(Z_1,\ldots,Z_h,(r+\lambda x)w_1,\ldots,(r+\lambda x)w_v).
\]
Every power of $J$ is $r$-saturated, meaning $(J^j:r)=J^j$
for every $j\geq1$.  The same holds after localization
and flat \'etale base change.
\end{Lem}
\begin{proof}
Write a polynomial as a sum of homogeneous terms in the $Z$ variables.
For a term of degree $d$, membership in $J^j$ is equivalent to each
coefficient belonging to
\[
 (r+\lambda x)^u(w_1,\ldots,w_v)^u,
 \qquad u=\max\{j-d,0\}.
\]
Since $r$ and $r+\lambda x$ are relatively prime and
$(w_1,\ldots,w_v)^u$ is $r$-saturated, each of these coefficient
ideals is $r$-saturated. This proves the first assertion. The second
follows as in Lemma~\ref{nr:r3-rees-base-change}.
\end{proof}

\begin{Lem}[Specialization of image cycles]\label{nr:r3-specialization}
Let $S\subset\mathbb A^1$ be a nonempty open set, let
$\pi:\mathcal T\to S$ be an integral projective flat family, and
let $F:\mathcal T\to Y$ be a morphism to a projective variety.
Suppose that the fibers $\mathcal T_{s_0},\mathcal T_{s_1}$ are
integral and that their maps onto their reduced images $Y_0,Y_1$
are generically finite of degrees $d_0,d_1$, respectively.
Then
\[
 d_0[Y_0]=d_1[Y_1]\quad\text{in }A_*(Y).
\]
\end{Lem}
\begin{proof}
Choose a projective embedding of $\mathcal T$ over $S$ and take the
reduced closure of the graph of its map to $Y$ in
$\mathbb P^M\times\mathbb P^1\times Y$. Denote this closure by
$\overline{\mathcal T}$. It is integral and proper, agrees with
$\mathcal T$ over $S$, and maps to $Y$.
For the affine coordinate $s$, the rational function
$(s-s_0)/(s-s_1)$ has divisor
\[
 [\mathcal T_{s_0}]-[\mathcal T_{s_1}]
 \quad\text{on }\overline{\mathcal T}.
\]
The function has neither zeros nor poles on the omitted fibers,
including the fiber over infinity. Since the two indicated fibers
are integral, their multiplicities are one. Pushing forward this
principal divisor gives the asserted rational equivalence by
\cite[\S\S1.3--1.4]{nrFulton}.
\end{proof}

\subsection{The ruled construction}

We first construct a representative of
$\sigma_{a,b}\sigma_{c,d}$ for two-row partitions satisfying
\begin{equation}\label{nr:r3-interior-range}
 1\leq b\leq a<m,\qquad 1\leq d<c<m,
 \qquad e:=m+1-b-d\geq2.
\end{equation}
Let $V$ be a vector space of dimension $m+3$. For this construction set
\begin{equation}
 \begin{gathered}
 p=\max\{0,m-a-d\},\qquad q=\max\{0,m-c-b\},\\
 A_0=m+1-a,\qquad C_0=m+1-c,\\
 N=A_0+C_0+e-3=3m-a-b-c-d.
 \end{gathered}
\end{equation}

\begin{Lem}[Choice of the linear data]\label{nr:r3-linear-data}
There exist a decomposition $V=U\oplus E\oplus W$, subspaces
$U_0\subset U$, $W_0\subset W$, $P,Q\subset E$, and a linear map
\[
 f:C:=Q\oplus W_0\longrightarrow E
\]
with the following properties:
\begin{enumerate}
\item
$\dim U=d+1$, $\dim E=e$, $\dim W=b+1$,
$\dim P=p$, $\dim Q=q$, and
$\dim(P\cap Q)=\max(0,p+q-e)$.
\item
For $A=P\oplus U_0$, one has $\dim A=A_0$, $\dim C=C_0$,
and $\dim U_0,\dim W_0\geq2$.
\item
There is a complement $F$ to $Q$ in $E$ such that
$f|_Q=\operatorname{id}_Q$ and $f(W_0)\subset F$.
One may require $P\subset F$ when $P\cap Q=0$, and $F\subset P$
when $P+Q=E$.
\item
Writing $D=f(C)$, $r_f=\dim D$ and $\delta=\dim\ker f$, one has
\[
 r_f=\min\{e,C_0\},\qquad
 \dim(P\cap D)=\max\{0,p+r_f-e\},\qquad
 \delta=C_0-r_f.
\]
The map $g=f|_{W_0}:W_0\to F$ has rank at least two.
\end{enumerate}
\end{Lem}
\begin{proof}
The dimensions in the first assertion add to $m+3$.  If $p>0$, then
$e-p=a-b+1\geq1$; similarly, if $q>0$, then $e-q=c-d+1\geq2$.
In particular $p,q<e$.  Choose $P,Q$ in minimal relative position.
Either they are disjoint or their sum is $E$, so the indicated choice
of $F$ is possible.  Take
\[
 \dim U_0=A_0-p=\min\{A_0,d+1\},\qquad
 \dim W_0=C_0-q=\min\{C_0,b+1\}.
\]
Both dimensions are at least two.  Choose a maximal-rank map
$g:W_0\to F$ whose image meets $P\cap F$ minimally, and extend it by
the identity on $Q$.  This gives the stated formulas for $D$ and
$P\cap D$.  Finally,
\[
 \operatorname{rank}g=\min\{\dim W_0,e-q\}\geq2;
\]
when $q=0$ the second quantity is $e$, and otherwise it is $c-d+1$.
\end{proof}

We now construct the family. Fix the data of Lemma~\ref{nr:r3-linear-data}
and write $B=U\oplus E$, $H=E\oplus W$. Let $\iota_C:C\hookrightarrow V$
be the inclusion, and set $S=\mathbb A^1\setminus\{-1\}$, with
coordinate $s$. Over $\mathbb P(A)\times\mathbb P(C)\times S$, let
$\mathcal L_A$ and $\mathcal L_C$ be the two tautological line bundles.
Let $\mathcal M$ be the relative Grassmannian of two-planes
\[
 \Lambda'\subset E\otimes\mathcal O\oplus\mathcal L_C.
\]
Write $L\in\mathbb P(A)$ and $t\in\mathbb P(C)$ for the two
projective points. We use the formal direct sum even when $t\subset Q$.
Its evaluation
in the ambient space is given by
\begin{equation}\label{nr:r3-physical-map}
 \iota_t:E\oplus t\longrightarrow V,
 \qquad (v,u)\longmapsto v+\iota_C(u).
\end{equation}
It is injective precisely when $t\not\subset Q$.
Let $\mathcal Z\subset\mathcal M$ be the zero scheme of the section
\begin{equation}\label{nr:r3-incidence-section}
 v_s\bmod \Lambda'\in
 \operatorname{Hom}\bigl(\mathcal L_C,
       (E\otimes\mathcal O\oplus\mathcal L_C)/\Lambda'\bigr),
 \qquad v_s(t)=(f(t),st).
\end{equation}
Thus $\mathcal Z$ parametrizes $(L,t,\Lambda',s)$ with $v_s(t)\subset \Lambda'$.
On its domain of definition there is a span map
\begin{equation}
 \rho:\mathcal Z\dashrightarrow G(3,V),
 \qquad (L,t,\Lambda',s)\longmapsto L+\iota_t(\Lambda').
\end{equation}
Let $\Gamma\subset\mathcal Z\times G(3,V)$ be its schematic graph
closure.

\begin{Lem}[The marked incidence]\label{nr:r3-marked-incidence}
The scheme $\mathcal Z$ is integral and projective over $S$, and is a
local complete intersection.  Each fiber $\mathcal Z_s$ is integral
of dimension $N$.
\end{Lem}
\begin{proof}
The smooth ambient tower has relative dimension $N+e-1$, and the
section in \eqref{nr:r3-incidence-section} has rank $e-1$.
For $s\ne0$, its vector never vanishes in the formal direct sum;
therefore the incidence is a $\mathbb P^{e-1}$-bundle over
$\mathbb P(A)\times\mathbb P(C)$.
For $s=0$ the same description holds off $\mathbb P(\ker f)$.
If the kernel is nonzero, Lemma~\ref{nr:r3-linear-data} implies that
$f$ is surjective.  The locus over the kernel has dimension
\[
 (A_0-1)+(\delta-1)+2(e-1)=N-1.
\]
Lemma~\ref{nr:r3-commutative-algebra} proves the assertion about the
special fiber.  The same argument on the total space proves that it
is an integral local complete intersection: its dense smooth locus
has dimension $N+1$, and the remaining kernel locus has dimension
$N-1$.  Projectivity follows from the construction.
\end{proof}

\begin{Lem}[The graph away from $Q$]\label{nr:r3-off-Q}
Over the open set $t\not\subset Q$, the special graph fiber
$\Gamma_0$ is integral of dimension $N$.
\end{Lem}
\begin{proof}
We first resolve the span map on $\mathcal M$, before imposing
\eqref{nr:r3-incidence-section}. On this open set
\eqref{nr:r3-physical-map} is injective. Thus the base scheme is
\[
 K=\{L\subset P,\ L\subset\iota_t(\Lambda')\}.
\]
Locally its ideal is generated by the $U_0$-coordinates of $L$
and the coordinates of its $P$-component modulo $\Lambda'$.  If $p=0$ it is
empty.  Otherwise it is a smooth relative Grassmann bundle over
$\mathbb P(P)\times(\mathbb P(C)\setminus\mathbb P(Q))\times S$.
Its codimension in $\mathcal M$ is $u+e-1$, where $u=\dim U_0$.
Consequently $\widetilde{\mathcal M}=\operatorname{Bl}_K\mathcal M$
is smooth over $S$, and its exceptional fibers are
$\mathbb P^{u+e-2}$.  This blowup is the graph of the unrestricted
span map, by the Rees construction \cite[Tag 01OF]{nrStacks}.

Let $\mathcal W\subset\widetilde{\mathcal M}$ be the zero scheme
of the pullback of \eqref{nr:r3-incidence-section}.  Away from the
exceptional divisor and the kernel locus it has a smooth irreducible
open subset of dimension $N$ in each fiber.  More precisely, over
the open set of marked points for which $v_s(t)\ne0$ and
$v_s(t)\not\parallel L$, it is an open subset of the
$\mathbb P^{e-1}$-bundle of planes containing $v_s(t)$.
We bound the remaining strata in a fiber.

Off the exceptional divisor, the locus $v_s(t)=0$ occurs only at
$s=0$, and its dimension is at most $N-1$ by the preceding lemma.
On the exceptional divisor, $L\subset P$ and $\Lambda'$ contains
$L$.  If $v_s(t)$ and $L$ are independent, then
$\Lambda'=L+v_s(t)$ is forced.  Including the exceptional fiber gives
\[
 (p-1)+(C_0-1)+(u+e-2)=N-1.
\]
If $v_s(t)$ is nonzero and lies in $L$, then $s=0$.
Writing $h_D=\dim(P\cap D)$, the marked points have dimension
$h_D+\delta-1$.  If this stratum is nonempty, then
$h_D=p+r_f-e$.  Its dimension, including the choice of $\Lambda'$ and the
exceptional fiber, is
\[
 (h_D+\delta-1)+(e-1)+(u+e-2)=N-1.
\]
Finally, when $v_s(t)=0$, the corresponding bound is
\[
 (p-1)+(\delta-1)+(e-1)+(u+e-2)=N-2.
\]
These last two strata are absent when their indicated loci of marked points
are empty.

Thus Lemma~\ref{nr:r3-commutative-algebra} makes every fiber
$\mathcal W_s$ integral and a complete intersection of the expected
codimension.  The same dimension bounds on the total space show
that $\mathcal W$ is integral.  On this open set, both $\mathcal W$ and $\Gamma$ are closed in
$\mathcal Z\times G(3,V)$ and are the reduced closure of the same
dense graph. Thus they coincide as closed subschemes, not just
birationally.
\end{proof}

\begin{Lem}[The graph near $Q$]\label{nr:r3-near-Q}
At every point over $t\subset Q$, formation of the graph blowup
commutes with restriction to $s=0$.  The corresponding part of
$\Gamma_0$ is integral and reduced.
\end{Lem}
\begin{proof}
Since $f|_Q$ is the identity, $\mathbb P(Q)$ is disjoint from
$\mathbb P(\ker f)$.  On a neighborhood of $\mathbb P(Q)$,
$\mathcal Z$ is therefore the smooth tower of planes containing
the one-dimensional image $v_s(t)$.  Its graph is the blowup of the Pl\"ucker
base ideal.  We check all powers of this ideal for $s$-saturation.
All coordinates below may be localized, and independent smooth
coordinates not occurring in the formulas are suppressed.

Write a local representative as $t=v_1+v_2$, where $v_1\in Q$ is
normalized by a functional $\xi$ with $\xi(v_1)=1$ and $\xi(F)=0$,
and $v_2\in W_0$.  Set $E'=\ker\xi\subset E$ and, in the formal
direct sum, set $v_3=t-v_1$.  Its image under evaluation is $v_2$.
Modulo $v_s(t)$, the spaces $E'$ and $\mathbb C v_3$ give a basis
of the quotient, since the $v_1$-coefficient of $v_s(t)$ is $1+s$.
Represent the extra marked projective point by $[u_1+x v_3]$, with $u_1\in E'$.
For a representative $u_2$ of $L$, set
\[
 r=\frac{s}{1+s},\qquad \alpha=\xi(u_2),\qquad
 u_3=u_2-\alpha v_1-\frac{\alpha f(v_2)}{1+s}\in U_0\oplus E'.
\]
Eliminate the $v_1$-pivot of $v_s(t)$. The Pl\"ucker base ideal is then
\begin{equation}\label{nr:r3-near-Q-ideal}
 I=I_2\bigl(u_3-\alpha r v_2,\ u_1+x v_2\bigr),
\end{equation}
where $I_2$ denotes the ideal of all two-column minors.
Indeed, the eliminated first and third columns have zero $v_1$
coordinate, so their two-minors are precisely the three-minors
containing the unit pivot; all remaining three-minors belong to
the same ideal.

If $P\cap Q=0$, choose $\xi$ to vanish on $P$ as well as on $F$.
Then $\alpha=0$ and \eqref{nr:r3-near-Q-ideal} is independent of
$s$.  The same choice applies at a point $v_1\notin P$ when
$P+Q=E$, since then $F\subset P$.
It remains to treat points with $v_1\in P\cap Q$; here $P+Q=E$.

First suppose that $u_3$ has a nonzero coordinate at the special point.
If this pivot is a $U_0$-coordinate, the corresponding coordinate of
$u_1$ is identically zero.  Row elimination gives $I=(u_1,x v_2)$; at a
base point over $Q$ one has $u_1=0$, hence $x$ is a unit.  Thus
$I=(u_1,v_2)$, independently of $s$.
If the pivot is an $E'$-coordinate, normalize it to one and write
the first column as $\zeta-\beta v_2$, where $\zeta_j=1$ and
$\beta=0$ at $s=0$.  If $(u_1)_j$ is a unit, normalize $(u_1)_j=1$.
The ideal is generated by the $U_0$-coordinates of $\zeta$, the
differences $(u_1)_i-\zeta_i$ for $i\ne j$ in $E'$, and
$(x+\beta)v_2$.  Translation of the independent $(u_1)_i$ and $x$
coordinates, and rescaling the $U_0$-coordinates by a unit, makes
this ideal independent of $s$.
If $(u_1)_j$ vanishes at the base point, the rank-one condition at
$v_2=0$ forces $u_1=0$ there, so normalize $x=1$.  The generators are
\[
 (u_1)_i-(u_1)_j\zeta_i\ (i\ne j\text{ in }E'),\qquad
 (u_1)_j\zeta_{U_0},\qquad (1+\beta (u_1)_j)v_2.
\]
The last coefficient is a unit.  Modulo the resulting generators
$v_2$, the vector $u_3$ is $u_2-\alpha v_1$, independent of $s$.
Translation of the $(u_1)_i$ coordinates again makes the ideal
independent of $s$.

Finally suppose $u_3=0$ at the special point.  Then
$u_2=v_1\in P\cap Q$ after normalizing $\alpha=1$.
The coordinates of $u_2-v_1$ in $U_0\oplus E'$ are independent
smooth local coordinates: their differential is surjective because
$P+Q=E$ and $\xi$ is nonzero on $P\cap Q$.
The shift by $f(v_2)/(1+s)$ preserves this property, so the coordinates
of $u_3$ are independent after adjoining unused coordinates and making
an \'etale localization.  If $x$ is a unit, normalize $x=1$ and add
$r$ times the second column to the first.  Replacing $u_3$ by $u_3+r u_1$
makes \eqref{nr:r3-near-Q-ideal} independent of $s$.
Otherwise choose a nonzero coordinate of $u_1$ and normalize $(u_1)_j=1$.
Set $\tau=(u_3)_j$ and $Z_i=(u_3)_i-\tau(u_1)_i$ for $i\ne j$, including
the $U_0$-coordinates, where $(u_1)_i=0$. The ideal becomes
\[
 I=(Z_i,(r+\tau x)(v_2)_k).
\]
Its powers are $r$-saturated by
Lemma~\ref{nr:r3-coincidence-ideal}.  Since $r$ and $s$ differ by
a unit, they are also $s$-saturated.  This treats every special base point. Outside the base locus the
assertion is immediate.

Lemma~\ref{nr:r3-rees-base-change} now identifies the special graph
with the blowup of the integral special marked tower on each of these
opens.  It is consequently integral and reduced.
\end{proof}

\begin{Lem}[The global graph and its image cycles]\label{nr:r3-global-graph}
The morphism $\Gamma\to S$ is proper and flat, and its special fiber
$\Gamma_0$ is integral of dimension $N$.  Let $X_s$ be the reduced
image of its fiber in $G(3,V)$.  The special image map and the general
image map have generic degree one.  For general $s\ne0$,
\[
 X_s=\Sigma_{(a,b)}(A\subset B)\cap
     \Sigma_{(c,d)}(C_s\subset H),\qquad
 C_s=(f+s\iota_C)(C),
\]
is a Richardson variety, and
\begin{equation}\label{nr:r3-class}
 [X_0]=\sigma_{a,b}\sigma_{c,d}.
\end{equation}
\end{Lem}
\begin{proof}
We first show that the special fiber is integral. The graph closure
over the integral scheme of Lemma~\ref{nr:r3-marked-incidence} is
integral and proper over $S$. It dominates $S$, so it is flat by
Lemma~\ref{nr:r3-commutative-algebra}. On their respective open sets,
Lemmas~\ref{nr:r3-off-Q} and \ref{nr:r3-near-Q} describe the same
graph closure. In the charts near $Q$, the inverse image of
$t\not\subset Q$ is dense in the integral special blowup. It follows
that no component of $\Gamma_0$ is supported over $Q$. Together with
the integral part away from $Q$, these reduced integral charts show
that $\Gamma_0$ is integral of dimension $N$.

We next identify the images of the fibers. For $s\ne0,-1$, the map
$f+s\iota_C:C\to V$ is injective. The intersections between the two
essential partial flags have dimensions
\[
 \begin{gathered}
 \dim(A\cap H)=p,\quad \dim(B\cap C_s)=q,\quad
 \dim(B\cap H)=e,\\
 \dim(A\cap C_s)=\max\{0,m-a-c-1\}.
 \end{gathered}
\]
They are all minimal.  Consequently these partial flags extend to
opposite complete flags.  On the dense domain of the span map, each image plane satisfies
the two Schubert conditions. To see that the map has degree one, take
$L$ with nonzero $U_0$-projection, take $t$ with nonzero
$W_0$-projection, and take
$\iota_t(\Lambda')=\langle(f+s\iota_C)(t),v_1\rangle$ with
$v_1\in E\setminus(P\cup Q)$.  This gives a nonempty open set on
which
\[
 L=\Lambda\cap A,\qquad (f+s\iota_C)(t)=\Lambda\cap C_s,
 \qquad \iota_t(\Lambda')=\Lambda\cap H.
\]
It follows that the image has dimension $N$. By
Lemma~\ref{nr:schubert-ranks}, the opposite intersection is
irreducible of this dimension, so it equals the image.

Now assume $s=0$. Choose $t=[v_1+v_2]$ with $g(v_2)\ne0$ and
$v_3=f(v_1+v_2)\notin P$, choose $L$ with nonzero $U_0$-projection,
and choose the second one-dimensional subspace modulo $\langle v_3\rangle$ with nonzero
$W$-component, normalizing its representative as $v_4+v_2$. These
choices form a nonempty open subset: $g$ has rank at least two,
and $D\not\subset P$ by Lemma~\ref{nr:r3-linear-data}.
The image determines
\[
 [v_3]=\Lambda\cap E,\qquad [v_2]=\operatorname{proj}_W\Lambda.
\]
Choose a representative $v_2$ of the second one-dimensional subspace.  Normalize the first
one-dimensional subspace so that its $F$-component equals $g(v_2)$; this is possible and
unique because $g(v_2)\ne0$.  Its $Q$-component then recovers $v_1$,
and hence $t=[v_1+v_2]$.  This argument does not require $f$ to be
injective.  Moreover $\Lambda'\cap P=0$, so
$L=\Lambda\cap A$, and $\iota_t(\Lambda')=\Lambda\cap H$.
Since $t\not\subset Q$, the formal lift of $\Lambda'$ is unique. Thus the
special image map also has generic degree one.

It remains to compute the rational equivalence class. Apply
Lemma~\ref{nr:r3-specialization} with $s_0=0$ and a general
$s_1\ne0,-1$. Since both image maps have generic degree one,
\eqref{nr:r3-class} follows from Lemma~\ref{nr:schubert-ranks}. We use
flatness of the graph, not of the image schemes $X_s$.
\end{proof}

\begin{Lem}[The special image has no ambient maximal torus]
\label{nr:r3-equation-obstruction}
Let $X_0$ be the reduced special image of
Lemma~\ref{nr:r3-global-graph}. The space $I_1(X_0)$ is not spanned by decomposable three-forms.
In particular, no ambient maximal torus stabilizes $X_0$.
\end{Lem}
\begin{proof}
Use the linear data of Lemma~\ref{nr:r3-linear-data}; in particular
$D=f(C)$, $F$ is a complement to $Q$ in $E$, and $g=f|_{W_0}$.
We first consider the two-planes in the special image construction.
Set $H_0=E\oplus W_0$, and let $Y\subset G(2,H_0)$ be the closure of
these two-plane images. On a dense open set they have the form
\begin{equation}\label{nr:r3-two-plane-image}
 \langle v_3,v_4+v_2\rangle,
 \qquad v_3=v_1+g(v_2),\quad v_1\in Q,\quad v_4\in E,\quad v_2\in W_0.
\end{equation}
Taking the second vector in $E$ shows, in particular, that every
linear equation of $Y$ vanishes on $\bigwedge^2D$.
Choose $u_1,u_2\in W_0$ with linearly independent
$v_{4+i}=g(u_i)\in F$.  If $\psi\in I_1(Y)$, then
\eqref{nr:r3-two-plane-image}, applied to all linear combinations
of $u_1,u_2$, implies that
\[
 \bigl(\psi(v_{4+i},u_j)\bigr)_{1\leq i,j\leq2}
 \quad\text{is skew-symmetric}.
\]
If $\psi=\alpha\wedge\beta$ is decomposable, its restriction to
$\bigwedge^2\langle v_5,v_6\rangle$ is zero.  Thus the restrictions
of $\alpha,\beta$ to this two-dimensional space are linearly dependent,
and the displayed mixed matrix has rank at most one.  A skew-symmetric
$2\times2$ matrix of rank at most one is zero.

Choose $L_1,L_2\in F^*$ with $L_i(v_{4+j})=\delta_{ij}$.  Write $\operatorname{pr}_F:E=Q\oplus F\to F$ for the projection.
Extend the covectors $L_i\operatorname{pr}_F$ and $L_i g$ to $H_0$ by zero
on $W_0$ and $E$, respectively.  Then
\[
 \phi=(L_1\operatorname{pr}_F)\wedge(L_2g)
       -(L_2\operatorname{pr}_F)\wedge(L_1g)
\]
vanishes on every plane in \eqref{nr:r3-two-plane-image}, hence lies
in $I_1(Y)$.  Its mixed matrix is
$\left(\begin{smallmatrix}0&1\\-1&0\end{smallmatrix}\right)$.
Thus $I_1(Y)$ is not spanned by decomposable forms. The equation
also vanishes on the images of the kernel stratum, since $g(v_2)=0$
there. This also follows by taking closures.

Choose $0\ne u_1\in U_0$ and $\eta\in U^*$ with $\eta(u_1)=1$,
extending $\eta$ by zero on $E\oplus W$.  The variety $X_0$
contains $u_1\oplus Y$.  Therefore contraction by $u_1$, followed
by restriction to $H_0$, sends $I_1(X_0)$ to
$I_1(Y)$ and preserves decomposability or gives zero.
This map is surjective: extend $\psi\in I_1(Y)$ to $V$ by
zero on the complementary summands and use $\eta\wedge\psi$.
Its evaluation on $\langle u,T\rangle$ is
$\eta(u)\psi|_T=0$, so it belongs to $I_1(X_0)$.
It follows that if decomposable forms spanned $I_1(X_0)$, their
images would span $I_1(Y)$. This is a contradiction.
Lemma~\ref{nr:equations} proves the final assertion.
\end{proof}

\begin{Prop}[The interior two-row case]\label{nr:r3-interior}
Assume \eqref{nr:r3-interior-range}.  The class
$\sigma_{a,b}\sigma_{c,d}$ on $G(3,m+3)$ has an integral
representative $X$ for which $I_1(X)$ is not spanned by
decomposable forms.  In particular $X$ is not a projected Richardson
variety for any choice of opposite flags.
\end{Prop}
\begin{proof}
Let $X=X_0$ be the reduced image of the special graph fiber
$\Gamma_0$ of Lemma~\ref{nr:r3-global-graph}. It is integral since
$\Gamma_0$ is integral and proper. Its rational
equivalence class is given by \eqref{nr:r3-class}. By
Lemma~\ref{nr:r3-equation-obstruction}, its linear equations are not
spanned by decomposable forms. The last assertion follows from
Theorem~\ref{nr:positroid}.
\end{proof}

\subsection{Boundary cases and the rank-three theorem}

We now treat the cases not covered by the ruled construction.
We first remove common support conditions contributed by the
bottom parts, and then combine the remaining cases with the
constructions of Section~\ref{sec:nr-general}.

\begin{Lem}[Removing bottom rows]\label{nr:r3-bottom-rows}
Let $\lambda,\mu\subset 3\times m$, with third parts $h$ and $j$,
and assume $\sigma_\lambda\sigma_\mu\ne0$.  Set
\[
 \lambda'=(\lambda_1-h,\lambda_2-h,0),\qquad
 \mu'=(\mu_1-j,\mu_2-j,0),\qquad m'=m-h-j.
\]
These partitions fit in $3\times m'$.  For a suitable inclusion
$i:G(3,m'+3)\hookrightarrow G(3,m+3)$,
\[
 \sigma_\lambda\sigma_\mu
       =i_*\bigl(\sigma_{\lambda'}\sigma_{\mu'}\bigr),
 \qquad i_*\sigma_\nu=\sigma_{\nu+(h+j,h+j,h+j)}.
\]
In particular the two products have the same number of distinct
nonzero Schubert terms.
\end{Lem}
\begin{proof}
Fix opposite flags $F_\bullet$ and $G_\bullet$ in $V$, where $n=\dim V=m+3$. The last Schubert conditions require
$\Lambda\subset F_{n-h}\cap G_{n-j}=:V'$, where
$\dim V'=n-h-j$.  Restricting the two flags to $V'$ gives opposite
flags and the two indicated partitions. Let $a$ be the increasing sequence
of $\lambda$. For example,
\[
 \dim(F_{a_i}\cap V')=a_i-j=m'+i-(\lambda_i-h),
\]
for the first flag, and the calculation for the second flag is the
same. The opposite-flag nonemptiness inequalities give
$\lambda_1+j\leq m$ and $\mu_1+h\leq m$, so the reduced partitions
fit. The fixed-support formula of Lemma~\ref{nr:transfers} gives the
stated pushforward, which is injective on the Schubert basis.
\end{proof}

\begin{Lem}[A saturated first row]\label{nr:r3-saturated-row}
Suppose the two-row product
$\sigma_{a,b}\sigma_{m,d}$ on $G(3,m+3)$ is nonzero.
Under the inclusion with a fixed one-dimensional subspace, it is the pushforward of
$\sigma_{a,b}\sigma_d$ on $G(2,m+2)$, whose width is also $m$.
Under this pushforward a Schubert class $\sigma_{u,v}$ maps to
$\sigma_{m,u,v}$.  Distinct nonzero terms remain distinct.
\end{Lem}
\begin{proof}
Let $F_\bullet$ and $G_\bullet$ be the opposite flags for the first and second factors, respectively. The saturated inner condition forces every plane to contain the fixed
one-dimensional subspace $L=G_1$.  Quotient by $L$.  The first-flag incidence spaces do
not meet $L$, so their images in $V/L$ give the same partition
$(a,b)$.  The second outer condition becomes the special condition
$\sigma_d$, since its space loses one dimension in the quotient.
The induced flags are opposite.  The Schubert pushforward for this inclusion
is the one in Lemma~\ref{nr:transfers}.
\end{proof}

\begin{Lem}[The smallest middle support]\label{nr:r3-middle-line}
Let $1\leq b\leq a<m$, $1\leq d\leq c<m$.
If $e=m+1-b-d\leq0$, the product
$\sigma_{a,b}\sigma_{c,d}$ is zero.
If $e=1$, the Richardson variety in $G(3,V)$, where $\dim V=m+3$,
contains a fixed one-dimensional subspace $L$ in each of its planes. In the quotient
by $L$ it is the locus of direct sums of a one-dimensional subspace in $A$ and a one-dimensional subspace
in $C$, for disjoint subspaces $A,C\subset V/L$ of dimensions at
least two. This is the split product
$\mathbb P(A)\times\mathbb P(C)\subset G(2,V/L)$.
In the latter case the product has an integral representative whose
linear equations are not spanned by decomposable forms.
\end{Lem}
\begin{proof}
Let $F_\bullet$ and $G_\bullet$ be opposite flags for the two factors, and let $e=m+1-b-d$ as in the statement. The outer supports $F_{m+2-b}$ and $G_{m+2-d}$ have dimensions $m+2-b$ and $m+2-d$, respectively.
If $e\leq0$ their opposite intersection is zero, whereas two
2-planes in a 3-plane must intersect in a one-dimensional subspace.  Hence the intersection is empty.
If $e=1$, their intersection is a one-dimensional subspace $L$ contained in every
$\Lambda$.  Since $b+d=m$, one has
\[
 p=\max\{0,b-a\}=0,\qquad q=\max\{0,d-c\}=0.
\]
Thus the inner supports are disjoint from $L$, and their images $A,C\subset V/L$ are disjoint, and every plane is
the inverse image of $L_A\oplus L_C$, where
$L_A\subset A$ and $L_C\subset C$ are one-dimensional subspaces.
The dimensions of $A,C$ are
$m+1-a$ and $m+1-c$, both at least two.  Apply
Proposition~\ref{nr:splitlines} to this split product and then the
the inclusion with a fixed one-dimensional subspace of Lemma~\ref{nr:transfers}.
\end{proof}

\begin{Thm}[Rank three and corank three]\label{nr:rank-three}
Let $\lambda,\mu\subset3\times(n-3)$.
If $\sigma_\lambda\sigma_\mu$ has at least two distinct nonzero
Schubert terms, then it has an integral representative
$X\subset G(3,n)$ whose Pl\"ucker linear equation space is not
spanned by decomposable forms.  In particular $X$ is not a projected
Richardson variety, even after a change of basis of the ambient
vector space.  The same conclusion holds on $G(n-3,n)$.
\end{Thm}
\begin{proof}
We first remove the two bottom rows by Lemma~\ref{nr:r3-bottom-rows}.
The number of distinct Schubert terms is unchanged, and
Lemma~\ref{nr:transfers} preserves the obstruction given by the linear
equations. It therefore suffices to treat two-row factors
$(a,b),(c,d)$ in width $m$.

If either partition is empty, the product is a single Schubert class,
contrary to the hypothesis.  If $b=0$ or $d=0$, apply
Theorem~\ref{nr:pieri}.  If both factors are rectangles, apply
Theorem~\ref{nr:tall-rectangle}.  Otherwise exchange them so that $c>d$.

If either first part equals $m$, apply
Lemma~\ref{nr:r3-saturated-row}, exchanging the factors first if
necessary.  The resulting product in rank two still has at least
two distinct terms.  The rank-two special-product case of
Theorem~\ref{nr:pieri}, followed by Lemma~\ref{nr:transfers}, gives
the required representative.
Now assume $a,c<m$ and $b,d\geq1$. Set $e=m+1-b-d$.
If $e\leq1$, Lemma~\ref{nr:r3-middle-line} gives the result, since
the product is nonzero by hypothesis. If $e\geq2$, apply
Proposition~\ref{nr:r3-interior}.

Finally, identify $G(n-3,n)$ with the dual Grassmannian of rank three
by annihilator duality. This transposes the Schubert partitions and
takes projected Richardson varieties to projected Richardson varieties.
The induced exterior duality also preserves decomposability of
Pl\"ucker forms, so the corank-three assertion follows.
\end{proof}

\begin{Prop}
In \(G(3,n)\) for every \(n\geq6\), the classes
\(\sigma_2\sigma_{2,1}\) and \(\sigma_2\sigma_{3,1}\)
have integral representatives which are not projected Richardson.
The same holds for \(\sigma_{4,2}^2\) in \(G(3,10)\).
\end{Prop}
\begin{proof}
The first two products have, respectively, the distinct terms
\(\sigma_{3,2},\sigma_{3,1,1}\) and
\(\sigma_{3,3},\sigma_{3,2,1}\) by Theorem~\ref{nr:lr}.
Thus Theorem~\ref{nr:pieri} gives the representatives.
For \(\sigma_{4,2}^2\), the two terms indexed by \((6,6)\) and
\((4,4,4)\) are witnessed by the reading word \(11\mid2211\)
in the two nonempty skew rows of each shape, using
\((4,2)\) as both the base and the content. The rank-three
construction above applies.
\end{proof}

\section{A finite non-rigidity result in rank four}\label{nr:rank-four-section}

In this section, we combine the rank-three theorem with the general
constructions and two constructions in rank four. Our aim is to show
that every class in the range below with at least two Schubert terms
has a representative that is not a Richardson variety.
We count classes, not unordered pairs of partitions.

\begin{Thm}\label{nr:rank-four-finite}
Let $4\leq n\leq12$. Every class $\sigma_\lambda\sigma_\mu$ in
$A^*(G(4,n))$ whose Schubert expansion has at least two distinct
nonzero terms has an integral representative that is not a Richardson variety for any opposite pair of flags.
\end{Thm}

Before giving the finite check, we treat products of a strict
two-row partition and a partition of length three. This result
holds in rank four without an upper bound on $n$.

\begin{Cor}\label{nr:4-strict-two-by-three}
Let \(\lambda=(\lambda_1,\lambda_2)\) and
\(\mu=(\mu_1,\mu_2,\mu_3)\) be partitions for \(G(4,n)\) with
\(\lambda_1>\lambda_2\geq1\) and \(\mu_3\geq1\). If
\(\sigma_\lambda\sigma_\mu\) has at least two nonzero Schubert terms,
then it is not rigid.
\end{Cor}
\begin{proof}
Set \(m=n-4\). Nonvanishing gives \(\lambda_2+\mu_3\leq m\).
If \(\lambda_2+\mu_3=m\), the two corresponding steps of the
opposite flags meet in a one-dimensional subspace that is contained
in every plane of the Richardson variety. Quotienting by it deletes
the second part of \(\lambda\) and the third part of \(\mu\), giving
\(\sigma_{\lambda_1}\sigma_{\mu_1,\mu_2}\) in \(G(3,n-1)\).
If \(\lambda_1=m\), the first flag step for \(\lambda\) is a fixed
one-dimensional subspace. Quotienting by it gives
\(\sigma_{\lambda_2}\sigma_\mu\) in \(G(3,n-1)\).

In either case, the inclusion with a fixed one-dimensional subspace
prepends the part \(m\) to each Schubert index, by
Lemma~\ref{nr:transfers}. The quotient product therefore still has
at least two nonzero Schubert terms. Theorem~\ref{nr:rank-three}
gives a representative whose linear Pl\"ucker equations are not
spanned by decomposable forms, and Lemma~\ref{nr:transfers}
preserves this obstruction under the inclusion. The remaining case,
\(\lambda_1<m\) and \(\lambda_2+\mu_3<m\), follows from
Proposition~\ref{nr:narrow-two-row-nested} with \(k=4\) and \(l=3\).
\end{proof}

\begin{Ex}
By Corollary~\ref{nr:4-strict-two-by-three}, $\sigma_{4,2}\sigma_{6,4,2}$ in
 $G(4,11)$ is non-rigid.
 It has $17$ Schubert terms.
\end{Ex}

\subsection{The finite screen}\label{nr:rank-four-screen}

Set $m=n-4$. We first enumerate the partitions in the $4\times m$
rectangle. For each unordered pair, we compute the Littlewood--Richardson
coefficients for partitions in the rectangle. If
$\lambda_i+\mu_{5-i}>m$ for some $i$, the opposite intersection
is empty, and we omit the pair. Otherwise, read the boxes of
$\nu/\lambda$ from right to left in each row, starting with the top
row. At each box, consider the entries allowed by the remaining content
$\mu$, the right and upper neighbors, and the lattice-word inequalities
for the prefix. This gives $c_{\lambda,\mu}^{\nu}$ with its
multiplicity. We retain pairs with at least two nonzero coefficients.
Two pairs give the same class precisely when their full coefficient
vectors agree, including coefficients larger than one. It suffices
to find a construction for one factorization of each class.

We use the following reductions and tests. When a test distinguishes
the two factors, we apply it in both orders.
\begin{enumerate}
\item \textit{Smaller rank or width.} If the rank or corank is
three, apply Theorem~\ref{nr:rank-three}. If it is two, remove the
bottom rows and apply Theorem~\ref{nr:pieri}. There are no classes
with more than one term when the rank or corank is at most one.
If the factors have bottom parts $a,b$ with $a+b>0$, subtract
$a,b$ from their respective parts and decrease the width by
$a+b$. This is the fixed-support transfer of
Lemma~\ref{nr:transfers}: the two top support spaces of the
opposite flags meet in codimension $a+b$, and their induced flags
on the intersection are opposite. The inverse Chow map adds
$a+b$ to each part.

\item \textit{Fixed one-dimensional subspace.} If $\lambda_i+\mu_{k+1-i}=m$,
the two rank steps meet in a one-dimensional subspace and their required ranks sum
to $k+1$. Every plane contains that subspace. Quotienting by it
deletes row $i$ from $\lambda$ and row $k+1-i$ from $\mu$ at
unchanged width. In each flag the steps before the deleted
row avoid the fixed one-dimensional subspace, and the later steps contain it and
lose one dimension. The condition at the deleted row is
implied by the preceding rank in the quotient. The
inclusion with a fixed one-dimensional subspace in Lemma~\ref{nr:transfers} prepends a part
equal to the width.

\item \textit{Direct tests.} The following table lists the
constructions used in the computation:
\begin{center}
\begin{tabular}{@{}ll@{}}
\textnormal{Route label} & \textnormal{Geometric input}\\
Pieri & Theorem~\ref{nr:pieri}\\
two-row products & Theorem~\ref{nr:two-row-products}\\
rectangle of sufficient length & Theorem~\ref{nr:tall-rectangle}\\
adjacent two-row factor & Theorem~\ref{nr:adjacent}\\
strict $2+3$ & Corollary~\ref{nr:4-strict-two-by-three}\\
constant-tail $3+3$ & Proposition~\ref{nr:constant-tail-arbitrary-partner}\\
constant block & Theorem~\ref{nr:constant-block}\\
constant block with rank drop & Proposition~\ref{nr:block-drop}\\
four-space flexible pair & Proposition~\ref{nr:strict-flexible}
\end{tabular}
\end{center}
For the constant-tail test, take factors of length three with
$\lambda_2=\lambda_3$, and require $m>\lambda_1>\lambda_2>0$ and
$\lambda_2+\mu_3<m$. For the flexible pair, we use only the four-dimensional
slice case. The successive parts must satisfy
$\lambda_i=\lambda_{i+1}+1$ and $\lambda_{i-1}>\lambda_i$
($\lambda_0=m$), with $\lambda_{i+1}+\mu_{k-i}\leq m-2$. The last inequality
implies the two strict opposite inequalities of the cited result.

\item \textit{Split.} Let $a,b$ be the increasing sequences of
$\lambda,\mu$, and write $\bar b_i=n+1-b_{k+1-i}$ for the lower
pivot bounds. Cut between $i$
and $i+1$ when $a_i<\bar b_{i+1}$. The two complementary incidence
ranks at such a cut force a direct sum of planes in disjoint
coordinate intervals. For a block of indices $s,\ldots,t$,
subtract $\bar b_s-1$ from all its pivots and use the smaller width
$a_t-\bar b_s+1-(t-s+1)$. If one of the resulting factors
has multiple terms, it is handled by the lower-rank theorem;
taking its direct sum with the other factors preserves the
cycle class and the equation obstruction. For the latter,
contract along fixed planes of the other factors. Extending
equations by wedging with their volume forms gives a right
inverse, as in Lemma~\ref{nr:transfers}.
If there are two positive-dimensional blocks, one a
projective space and the other a Schubert variety, apply
Proposition~\ref{nr:splitlines} to them and keep any other
blocks fixed. In the screen a projective block is recognized
by rank or corank one. To recognize a Schubert block, discard
its fixed pivots and check that the remaining pivots are
consecutive as indices and that one of the two lists of
offsets $\bar b_i-i$ and $a_i-i$ is constant on them. In this
case, after removing the fixed one-dimensional subspaces and unused coordinates,
one of the two flags has vacuous rank conditions.

\item \textit{Duality.} Transpose both partitions and apply the
tests in the dual Grassmannian. Duality interchanges rank and
width and takes Richardson varieties to Richardson varieties. We transpose at most once before decreasing
rank or width.
\end{enumerate}

Lemma~\ref{nr:transfers} preserves the obstruction given by the
Pl\"ucker equations. For the two-row theorem, it suffices to show
that the same transfers preserve non-rigidity. Suppose that
the image has a Richardson presentation. The span of its
planes and their common intersection are intrinsic, so both are
coordinate spaces in a basis adapted to the opposite flags. Restricting to the intrinsic span gives opposite coordinate
flags there. Adjoining the unused coordinates at one end of an
ordered basis for the intrinsic span leaves the allowed increasing
pivot sets unchanged, so the presentation extends to any larger
prescribed support. For a one-dimensional subspace in the common
intersection, first move it to a one-dimensional coordinate subspace within that
intersection by an automorphism fixing the quotient by the common
intersection. This automorphism preserves every plane of the variety.
In the resulting presentation, again let $a$ and $\bar b$ be the
upper and lower pivot bounds. The coordinate of this one-dimensional subspace is
$j=\bar b_i$, which must occur among the lower pivots. If $a_i>j$,
the coordinate plane with bounds chosen as $\bar b_h$ for $h<i$ and
$a_h$ for $h\ge i$ omits $j$, a contradiction. Thus $\bar b_i=a_i=j$.
All other intervals avoid $j$. Deleting that interval and that
coordinate in Lemma~\ref{lem:richardson-interval-model} exhibits the
quotient as a Richardson variety.

\subsection{A mixed incidence representative in $G(4,12)$}

The finite screen leaves a width-eight class with one two-row and
one three-row factor that requires a separate construction. We
construct it by a mixed incidence and use the two-planes contained
in its members to exclude projected Richardson varieties.

\begin{Prop}\label{prop:rank-four-mixed-642-33}
Over an algebraically closed field of characteristic zero, the class
$\sigma_{6,4,2}\sigma_{3,3}$ in $G(4,12)$ has an integral representative that is not a projected Richardson variety.
\end{Prop}

\begin{proof}
Choose a basis $e_1,\ldots,e_{12}$ of $V$, and let $F_\bullet$ and $G_\bullet$
be the opposite flags with
\[
 F_i=\langle e_1,\ldots,e_i\rangle,\qquad
 G_i=\langle e_{13-i},\ldots,e_{12}\rangle.
\]
For every vector $v\in V$, write $v=\sum_{i=1}^{12}v_i e_i$.
We first construct the representative and compute its rational equivalence
class. We then use the two-planes contained in its members to show that it
is not projected Richardson.

\smallskip\noindent
\emph{The construction.}
Set $K_1=F_6\cap G_9$ and $K_2=F_9\cap G_5$. Let
$A:F_3\to K_1$, $B:F_3\to K_2$, and $C:F_3\to G_3$ be the linear maps
given by
\[
 A(v)=v_2e_5+v_3e_6,\qquad B(v)=v_2e_8+v_3e_9,\qquad
 C(v)=v_1e_{10}+v_2e_{11}+v_3e_{12}.
\]
Choose a one-dimensional subspace $P=\langle p\rangle\subset F_3$ with
$P\ne F_1$. Write $p=p_1e_1+p_2e_2+p_3e_3$ and let $r=[p_2:p_3]$ be the
point of $\mathbb P(F_3/F_1)$ corresponding to $(F_1+P)/F_1$. Set
$F_{8,r}=F_7+\langle B(p)\rangle$.

Let $Q$ be a one-dimensional subspace of
$(F_3+\langle e_4,A(p)\rangle)/P$ whose projection onto the direction of
$A(p)$ is nonzero. Normalize its generator to have representative
$q=u+\beta e_4+A(p)$, where $u\in F_3$. Set
\[
 w_1=-(\beta+2p_1)e_7+B(p).
\]
For $\tau\in\mathbb C\setminus\{0\}$ and $u_6\in F_6$, set
\[
 w_2=u_6+\tau w_1,\qquad
 \Lambda'=P+\langle q,w_2\rangle.
\]
Since $P+\langle q\rangle\subset F_6$ and $w_2\notin F_6$, the subspace
$\Lambda'$ has dimension three. Let $g:F_6\to K_2$ send $e_5,e_6$ to $e_8,e_9$, respectively, and vanish
on $F_4$. Let $\omega$ denote the determinant pairing on $F_3/F_1$ in
the basis induced by $e_2,e_3$, and write $\omega(p,u)$ for the pairing
of their images. Define $F'_9(\Lambda')\supset F_{8,r}$ by the
one-dimensional subspace of $V/F_{8,r}$ generated by the image of
$u_0+\tau(\beta e_{10}+C(p))$, where $u_0\in K_2$ is determined modulo
$\langle B(p)\rangle$ by
\[
 \det(B(p),u_0)=\det(B(p),g(u_6))+\tau\omega(p,u).
\]
Here the determinants on $K_2$ are taken in the basis $e_8,e_9$.
Adding a multiple of $p$ to $u$ does not change the formula.
Adding an element of $P+\langle q\rangle$ to $u_6$ changes $g(u_6)$
only by a multiple of $B(p)$. Scaling $w_2$ scales both $u_6$ and $\tau$,
and therefore scales the vector defining $F'_9(\Lambda')/F_{8,r}$.
Finally, if $p$ is scaled by $c\ne0$, then the normalized representative
$q$ and the vector $w_1$ are scaled by $c$, up to the choice of lift of $q$.
Replacing $\tau$ by $\tau/c$ keeps $w_2$ and the ruling unchanged.

Let $X$ be the reduced closure of the resulting four-planes
$\Lambda'\subset\Lambda\subset F'_9(\Lambda')$. The projective spaces
of choices for $P$, $Q$, $(\Lambda'/P)/Q$, and $\Lambda/\Lambda'$ on the
generic locus have dimensions $2,3,4,5$, respectively. These choices
are recovered from a general $\Lambda$: one has $\Lambda'=\Lambda\cap F_9$,
$P=\Lambda'\cap F_3$, and $Q=(\Lambda'\cap F_7)/P$. Thus $X$ is integral
and has dimension fourteen. We next give proper birational models of this
construction.

\smallskip\noindent
\emph{A proper model for the kernels.}
All projectivizations in the proof parametrize one-dimensional subspaces, and their hyperplane classes are the first Chern classes of the dual tautological line bundles. Let $S$ be the blow-up of $\mathbf P(F_3)$ at $F_1$. Write $x$ for the pullback of the hyperplane class and $E_S$ for the exceptional divisor; set $f=x-E_S$. The class $f$ is pulled back from the parameter line for $r$. On this surface,
\[
 \int_S x^2=1,\qquad xE_S=0,\qquad\int_S E_S^2=-1.
\]
Near the exceptional divisor, choose a lift $p_r\in\langle e_2,e_3\rangle$
of the direction $r$ and take $p=e_1+\epsilon p_r$, where $\epsilon$
vanishes along the exceptional divisor. Set $u_r=A(p_r)$ and $v_r=B(p_r)$,
so $A(p)=\epsilon u_r$ and $B(p)=\epsilon v_r$. To include the boundary
where the normalization of $q$ is not available, mark the image $\bar Q$
of $Q$ modulo $F_3/P$ on
$J=\mathbf P(\mathcal O\oplus\mathcal O(-f))\to S$ and let
$j=c_1(\bar Q^*)$. Write $[\beta_0:\gamma_0]$ for its homogeneous
coordinates in the basis $e_4,u_r$. For $\epsilon\gamma_0\ne0$ the
normalized coefficient is $\beta=\epsilon\beta_0/\gamma_0$. Thus in the
basis $e_7,v_r$ the direction of $w_1$ has homogeneous coordinates
\[
 [-(\epsilon\beta_0+2\gamma_0):\epsilon\gamma_0],
\]
and these coordinates also define the rational map on the boundary.
Indeed, before normalization, if the lift of a generator of $Q$ is
$u+\beta' e_4+\gamma' A(p)$, then the companion vector is
$-(\beta'+2p_1\gamma')e_7+\gamma'B(p)$. On $\gamma'\ne0$ this is
$\gamma' w_1$ for the normalized generator. Thus the normalized $\tau$
is $\gamma'$ times the coefficient of the unnormalized companion vector,
and the formula for $F'_9(\Lambda')$ agrees on the common open set.
Blow up the curve $E_S\cap\{\bar Q=\langle e_4\rangle\}$; let $D$ be the total transform of its exceptional divisor. The residual companion center is a smooth curve isomorphic to $E_S$; in the chart $\beta_0=1,\ \gamma_0=\epsilon \xi$ it is $\epsilon=0,\ \xi=-1/2$. Blow it up, with exceptional divisor $G$, and denote the resulting threefold by $R$. Both blow-up centers are complete intersections: the first has divisor classes $E_S,j-f$, and the second has classes
\[
 q_0=j+E_S-D,\qquad q_0-f .
\]
Indeed, before the first blow-up the two companion coordinates are sections of line bundles of classes $j+E_S$ and $j+E_S-f$. Factoring the first exceptional equation leaves the two residual coordinates, which generate the ideal of the indicated smooth section. The resolved companion line subbundle has dual class $q_{mathrm c}=q_0-G$.

On $R$, the actual marked one-dimensional subspace $Q$ is chosen on $\mathbf P((F_3/P)\oplus\bar Q)$. Write $y=c_1(Q^*)$ and $D_Q=y-j$ for the divisor $Q\subset F_3/P$. The kernel is then marked by a one-dimensional subspace in the rank-five bundle
\[
 M=((F_6/P)/Q)\oplus\text{(resolved companion line subbundle)} .
\]
Here the companion line subbundle is in the rank-two subbundle generated locally by $e_7$ and $v_r$, whose
intersection with $F_6/P$ is zero. The sum is therefore a subbundle of $(F_{8,r}/P)/Q$ everywhere. Write $N=\mathbf P(M)$ and $z=c_1(((\Lambda'/P)/Q)^*)$; this is a proper nine-dimensional model with a regular map to $G(3,F_9)$.

\smallskip\noindent
\emph{The ruling map and its base scheme.}
On $N$, consider the rational map giving the one-dimensional subspace
$F'_9(\Lambda')/F_{8,r}$ in $V/F_{8,r}$. The internal coordinate lies in the line
bundle $K_2/\langle v_r\rangle$ of first Chern class $f$. The exterior vector
lies in $\langle e_{10},C(p_r)\rangle$. As $r$ varies,
$\langle C(p_r)\rangle$ defines a rank-one subbundle
of the trivial bundle with fiber $G_3$, of first Chern class $-f$. A reference line bundle for the ruling coordinates has first Chern class
\[
 L_0=z+D_Q+G.
\]
We compute the base scheme of the ruling map. In a local
trivialization, let $d$ be the projection coefficient of $Q$ onto
$\bar Q$, and let $\tau_0$ be the coefficient of a generator of $(\Lambda'/P)/Q$
along the resolved companion direction. In these coordinates a lift of a
generator of $Q$ is $u+d\beta_0 e_4+d\gamma_0u_r$. Its coefficient of $A(p)$
is $d\gamma_0/\epsilon$. Before imposing the normalization of $q$, the
companion coefficient is $\epsilon\tau_0/(DGd)$, where exceptional
divisors in local expressions stand for their defining equations. The
two exterior coefficients from this lift of $Q$ are
$d(\beta_0+\gamma_0/\epsilon)$ and $d\gamma_0$. Clearing $dG$ therefore
gives exterior coordinates
\[
 d\tau_0\big((\epsilon\beta_0+\gamma_0)/D,\; \epsilon\gamma_0/D\big).
\]
The residual pair cuts out a smooth curve $Y_0\subset R$, which we
call the exterior center. In the first blow-up chart it is given by
$\epsilon=0$, $\xi=-1$. Thus it is disjoint from the companion center. Its pullback $Y_N\subset N$ is smooth of codimension two and has class $q_0(q_0-f)$. For the internal coordinate, dividing the determinant by the exceptional factor in $B(p)=\epsilon v_r$ and using $\omega(p,u)=\epsilon\omega(p_r,u)$ gives the normalized scalar
\[
 I_{\mathrm{in}}=dGk_0+(\epsilon/D)\tau_0\chi,
 \qquad
 k_0=\det(v_r,g(u_6)),\qquad\chi=\omega(p_r,u).
\]
These formulas define regular sections globally. Away from the exceptional charts they are the original homogeneous formulas, with the factor $d$ along $D_Q$ where the $\bar Q$ coordinate disappears. Along the first exceptional divisor $\epsilon/D$ is regular; the remaining possible pole was cleared by $G$. On the complement of these divisors the only exterior zero (apart from $\tau_0=0$) is the residual center just described. Thus the full base ideal is locally $(I_{\mathrm{in}},d\tau_0 l_1,d\tau_0 l_2)$, where $l_1,l_2$ cut out $Y_N$.

Blow up $Y_N$ and denote its exceptional divisor by $H_Y$. On this blow-up the pulled-back ruling ideal is the complete intersection of divisors of classes $P_1$ and $P_0+H_Y$, where
\[
 P_0=D_Q+z-q_{\mathrm c},\qquad P_1=f+L_0 .
\]
In fact the second divisor is given by $d\tau_0 H_Y$. The first equation is not identically zero on any of its components: at a general point of $d=0$ use the nonzero alternating residue $\chi$, at a general point of $\tau_0=0$ use $k_0$, and above the exterior center use the free $k_0$ coordinate. Hence these equations form a regular sequence. In the formulas below all classes except $H_Y$ are pulled back from $N$.

Let $S_2$ and $S_3$ be the codimension-two and codimension-three parts of the Segre class of the ruling base scheme, pushed to $N$. By the complete-intersection formula and proper birational invariance of this pushforward, using $\rho_*H_Y=0$ and $\rho_*H_Y^2=-[Y_N]$ for the blow-up $\rho$, one obtains
\[
 S_2=P_1P_0,\qquad
 S_3=-P_1(P_1+P_0)P_0+P_1[Y_N].
\]
Equivalently, if $B_U$ is the exceptional divisor on the blow-up of the full ruling base ideal, its pushed first, second, and third powers are $0,-S_2,S_3$, respectively, by the definition of the Segre class.

\smallskip\noindent
\emph{The Chow calculation.}
On the full ruling graph let $t=c_1((\Lambda/\Lambda')^*)$. The last bundle of choices has rank six. Its Segre polynomial, whose degree-$i$ term pushes $t^{5+i}$, is
\[
 \frac{(1-x)(1-y)(1-z)}{(1-f)(1-L_0+B_U)}.
\]
Here $c(F_{8,r})=1-f$, and the dual first Chern class of $F'_9(\Lambda')/F_{8,r}$ on the graph is $L_0-B_U$. With $a_1=x+y+z$, $a_2=xy+xz+yz$, $a_3=xyz$, $b_1=f+L_0$, and $b_2=fL_0$, the four pushed moments on $N$ are
\begin{align*}
 M_0&=1,\\
 M_1&=b_1-a_1,\\
 M_2&=b_1^2-b_2-a_1b_1+a_2-S_2,\\
 M_3&=b_1^3-2b_1b_2-a_1(b_1^2-b_2)+a_2b_1-a_3
            +P_1P_0(f+D-G)-P_1[Y_N].
\end{align*}
For the last identity the correction is $-S_3-(3L_0+f-a_1)S_2$, which simplifies using $q_{\mathrm c}=j+E_S-D-G$. Higher moments are not needed because the largest part of a test partition is at most eight.

The term $P_1[Y_N]$ pushes to the Schubert cycle
\[
 \Gamma=\{\Lambda'\subset F_7:\ F_1\subset\Lambda',\ \dim(\Lambda'\cap F_4)\ge2\}
 \quad\text{in }G(3,F_9).
\]
Indeed, on the exterior center one has $P=F_1$, $\bar Q=\langle e_4\rangle$, and the resolved companion one-dimensional subspace is $\langle e_7\rangle$. For a general $\Lambda'$ satisfying these incidences the mark $Q=(\Lambda'\cap F_4)/P$ and the one-dimensional subspace $(\Lambda'/P)/Q$ are fixed, and the remaining parameter is the full pencil $\mathbf P^1$ of $r$'s. On that fiber $z,D_Q,G$ have degree zero, whereas $f$ has degree one. Thus the pushforward is $[\Gamma]=\sigma_{6,4,2}$, since the three flag steps have dimensions $1,4,7$ in $F_9$.

It remains to compute the numerical pairings. We use the following
pushforwards. Push $z^{4+i}$ by taking the degree-$i$ part of $(1-x)(1-y)/(1-q_{\mathrm c})$, then push $y^{2+i}$ by taking the degree-$i$ part of $(1-x)/(1-j)$; powers below $4$ and $2$, respectively, push to zero. These follow from the Chern classes of $M$ and $(F_3/P)\oplus\bar Q$. For the blow-ups, push the first power of an exceptional divisor to zero; for a codimension-two complete-intersection center with divisor classes $B_1,B_2$, push its $m$-th exceptional power, $m\ge2$, to
\[
 -B_1 B_2\sum_{i=0}^{m-2}B_1^i B_2^{m-2-i}.
\]
Use the pairs $(q_0,q_0-f)$ for $G$ and $(E_S,j-f)$ for $D$, in that order, with $q_0=j+E_S-D$. Finally use $j^2=fj$, push $j$ to $1$, and integrate on $S$ by the three surface intersections above.

If $\mu$ has size fourteen in the $4\times8$ box, for each triple $\nu$ with $\mu_j\ge\nu_j\ge\mu_{j+1}$ for $1\le j\le3$, set $i=9-|\nu|$. One-variable Schur branching and the projective pushforward give
\[
 \int_X s_\mu(\mathcal S^*)=
 \sum_{\substack{\mu_i\ge\nu_i\ge\mu_{i+1}\text{ for }1\le i\le3\; ;\; 0\le 9-|\nu|\le3}}
   \int_N s_\nu(x,y,z)M_{9-|\nu|},
\]
where $\mathcal S$ is the tautological four-plane bundle. In evaluating the last term of $M_3$, the contribution of $P_1[Y_N]$ is one for $\nu=(4,2,0)$ and zero for the other triples of size six. The Schur polynomial in three variables is obtained by the determinant $\det(h_{\nu_i-i+j}(x,y,z))_{1\le i,j\le3}$, with $h_m=\sum_{i+j+l=m}x^iy^jz^l$ for $m\ge0$ and $h_m=0$ otherwise.
Writing the test partitions as four-digit strings, we obtain:
\[
\begin{array}{c|rrrrrrrr}
\mu&4433&4442&5333&5432&5441&5522&5531&5540\\
\int_Xs_\mu&0&0&0&1&1&1&1&1\\ \hline
\mu&6332&6422&6431&6440&6521&6530&6611&6620\\
\int_Xs_\mu&1&1&2&1&2&2&1&1\\ \hline
\mu&7322&7331&7421&7430&7511&7520&7610&7700\\
\int_Xs_\mu&1&1&2&2&1&2&1&0\\ \hline
\mu&8222&8321&8330&8411&8420&8510&8600&\\
\int_Xs_\mu&0&1&1&1&1&1&0&
\end{array}
\]
By Schubert duality we compare these pairings with
$c^{\mu^\vee}_{(6,4,2),(3,3)}$, where $\mu^\vee$ is the complement
of $\mu$ in the $4\times8$ box. To compute the coefficient, remove
$(6,4,2)$ from the complementary shape and fill the remaining boxes
with three entries $1$ and three entries $2$. Require weakly increasing
rows and strictly increasing columns. Read from right to left in each
row, starting with the top row, and retain a word if each prefix has
at least as many $1$'s as $2$'s. A shape not containing $(6,4,2)$ gives
zero. This gives the same values for all 31 partitions of size
fourteen in the box. Thus $[X]=\sigma_{6,4,2}\sigma_{3,3}$.

\smallskip\noindent
\emph{The two-plane sweep.}
Identify $F_9/F_7$ with $K_2$ using $e_8,e_9$, and identify $V/F_{10}$
with $K_2$ by sending the images of $e_{11},e_{12}$ to $e_8,e_9$,
respectively. Let $Y_2$ be the family of two-planes contained in members of $X$.
We claim that
\[
 Y_2=\overline{\left\{\Lambda''=\langle v',u'\rangle:\ 
 v'\notin F_9,\ u'\in F_9,\ 
 \det\big(u'\bmod F_7,\ v'\bmod F_{10}\big)=0
 \right\}} .
\]
A general $\Lambda$ meets $F_9$ in a three-plane contained in $F_{8,r}$.
Its image in $V/F_{10}$ corresponds to $\langle B(p)\rangle$ under
the identification above. Therefore the two-planes in it satisfy
the asserted condition. If a two-plane lies in $F_9$, perturb one
direction by a suitable exterior vector to see that it belongs to
the closure as well.

For the converse, take a general pair $v',u'$ in the displayed
incidence. Their images in $V/F_{10}$ and $F_9/F_7$, respectively,
give the same direction in $K_2$. Fix a lift $p_r\in\langle e_2,e_3\rangle$
of the corresponding $r$ and scale $v'$ and $u'$ so that both images
correspond to $B(p_r)$. Write $p=p_r+p_1e_1$ and take $\tau=1$.
Matching the $e_{10}$-coefficient of $v'$ fixes $\beta+p_1$, and
matching the $e_7$-coefficient of $u'$ fixes $-\beta-2p_1$. These two
conditions determine $\beta$ and $p_1$. We can then take $u_6=u'-w_1\in F_6$,
so that $w_2=u'$. Varying $u\in F_3$ matches the internal coordinate
of $v'$ modulo $F_{8,r}$, since $\omega(p,-)$ is nonzero.
Thus $\Lambda'$ contains $u'$ and $F'_9(\Lambda')$ contains $v'$.
A four-plane between them can be chosen to contain both vectors,
which gives the reverse inclusion.

The space $F_9$ is intrinsic to this incidence: it is the union of the
one-dimensional subspaces $L$ for which the two-planes of $Y_2$ containing $L$
span a subspace of dimension at least eleven in $V$. The span has dimension
twelve if $L\subset F_7$ and eleven if $L\subset F_9$ but $L\not\subset F_7$.
If $L\not\subset F_9$, the other directions lie either in $F_{8,r}$ of rank eight, or in $F_9$ of rank nine if the exterior one-dimensional subspace is radical. The span then has rank at most ten.

A projected Richardson variety is invariant under the full diagonal torus for a suitable basis, since a Richardson variety for opposite flags is invariant under their common diagonal torus and projection is equivariant. If such a torus preserved $X$, it would preserve $Y_2$ and its intrinsic space $F_9$. It would also preserve the one-dimensional subspace spanned by the mixed tensor in $F_9^*\otimes(V/F_9)^*$: the incidence for each exterior direction determines the kernel of its corresponding linear functional on $F_9$, and the collection of these kernels determines the rank-two bilinear pairing up to scalar. In a diagonal eigenbasis adapted to $F_9$, the weights on $F_9^*\otimes(V/F_9)^*$ are distinct, and every one-dimensional weight space is spanned by a rank-one tensor. This contradicts the rank two of the pairing. Therefore $X$ is not projected Richardson in any basis.
\end{proof}

\begin{Ex}
In $G(4,12)$, the class $\sigma_{3,3}\sigma_{6,4,2}$ is not rigid by Proposition~\ref{prop:rank-four-mixed-642-33}. Its Schubert expansion has $25$ distinct terms.
\end{Ex}

\subsection{A shared-pivot construction in width nine}

We next consider one of the classes in $G(4,13)$ that is not
covered by the preceding tests. In this case we use a shear at a
pivot shared by the two sets of incidence conditions.

\begin{Prop}[A shear at a shared pivot]\label{nr:width-nine-shared-pivot}
In $G(4,13)$, the class $\sigma_{7,4,2}\sigma_{4,4}$ has an
integral representative that is not projected Richardson in any basis.
\end{Prop}

\begin{proof}
Choose a basis $e_1,\ldots,e_{13}$ of $V$. To keep track of the marks before
projection, extend this basis by $e_{14}$ in a vector space $\widetilde V$
containing $V$. Let $\pi:\widetilde V\to V$ be the identity on $V$ and send
$e_{14}$ to $-e_7$. Set
\[
 \begin{aligned}
 F_3&=\langle e_1,e_2,e_3\rangle,&
 F_6&=\langle e_1,\ldots,e_6\rangle,&
 A&=\langle e_1,\ldots,e_6,e_{14}\rangle,\\
 F'_4&=\langle e_7,\ldots,e_{10}\rangle,&
 B&=\langle e_7,\ldots,e_{13}\rangle .
 \end{aligned}
\]
The kernel of $\pi$ is $\langle e_{14}+e_7\rangle$. Let $f:A\to F'_4$
send $e_1,e_2,e_3$ to zero and $e_4,e_5,e_6,e_{14}$ to
$e_9,e_{10},e_7,e_8$, respectively. Thus $f$ induces an isomorphism
$A/F_3\to F'_4$.

Mark a one-dimensional subspace $R\subset F_3$ and a two-plane $\Lambda'\subset A$ containing $R$.
The space of marks has dimension seven. Let $t\in\mathbb A^1$ be a
parameter and view $f+t\,\mathrm{id}$ as the map $A\to\widetilde V$,
$v\mapsto tv+f(v)$. In $E=\Lambda'+B$, consider four-planes
$\widetilde\Lambda$ satisfying
\begin{equation}
 R+(f+t\,\mathrm{id})(\Lambda')\subseteq\widetilde\Lambda,
 \qquad \dim(\widetilde\Lambda\cap(\Lambda'+F'_4))\geq3.                 \label{eq:shared-pivot-incidence}
\end{equation}
On the open where the prescribed subspace in \eqref{eq:shared-pivot-incidence} has dimension two,
the quotient incidence is a relative Schubert variety of class
$\sigma_2$ in $G(2,7)$, of dimension eight in each fiber. The open
family is integral and locally, after trivializing the quotient flag,
a product over the marks and the parameter. The rank can drop only
at $t=0$ with $\Lambda'\subset F_3$. This locus of marks has dimension three.
There one quotients by $R$ alone and the incidence is $\sigma_{2,2}$
in $G(3,8)$, of dimension eleven. Thus the rank-drop stratum has
dimension $14$, strictly below the main dimension $15$.
The reduced closure of the main family is integral and flat over the
parameter line; its central cycle has just the main component, with
multiplicity one.

We next show that the graph of the projection
$\widetilde\Lambda\mapsto\pi(\widetilde\Lambda)$ has no additional
central component of the expected dimension. The center of projection
can occur only when $e_{14}\in\Lambda'$, hence it does not meet the rank-drop
stratum. Locally near such a mark, choose a complement $C'$ to $R$ in $F_6$
and write
\[
 \Lambda'=R+\langle v_2\rangle,\qquad v_2=e_{14}+v_3,\quad v_3\in C',
 \qquad u_3=v_2+e_7.
\]
Then $\pi(u_3)=v_3$.
Locally choose a covector on $E$ with $\phi|_R=0$, $\phi(u_3)=0$
and $\phi(f(v_2))=1$. This is possible because $f(v_2)$ is a nonzero
vector in $B$ and $u_3$ has a nonzero $e_{14}$-coordinate. The automorphism
$T_t=1+t v_2\otimes\phi$ of $E$ near $t=0$ preserves $\Lambda'+F'_4$, fixes
$u_3$, and sends $R+\langle f(v_2)\rangle$ to
$R+\langle f(v_2)+t v_2\rangle$. The vectors in bases of $R$ and $C'$,
together with $e_7,\ldots,e_{13}$, form a basis of $V$. Define an
endomorphism of $V$ by $\pi\circ T_t$ on the basis vectors in $R$ and $B$,
and by the identity on the basis vectors in $C'$. It is invertible near
$t=0$. It also sends $\pi(u_3)=v_3$ to $\pi(T_tu_3)=v_3$, so it
intertwines $\pi$ and $T_t$ on $E$, which is spanned by $R$, $B$ and $u_3$.
Thus, locally near every possible center in the central fiber,
the family of projection graphs is a product with the parameter.
Away from the center the projection is regular. It follows that
the proper graph closure has only the main central component in
dimension $15$, with multiplicity one.

For $t\ne0$, let $A_t\subset V$ be the image of the graph of $f/t$
over $A$. Its intersection with $B$ is the one-dimensional subspace generated by
$e_8-t e_7$, contained in $F'_4$.
The flag steps
\[
 F_3\subset A_t\subset A_t+F'_4
\]
have dimensions $3,7,10$ and meet $B$ in the minimum
dimensions $0,1,4$. The images of the planes satisfying \eqref{eq:shared-pivot-incidence} satisfy the rank conditions
at these three steps and the rank-two condition at $B$.
On the open where the two marked two-planes are disjoint, the
image is the sum of the sheared $\Lambda'$ and a two-plane in $B$
meeting $F'_4$. On the exact-rank open these two planes are
recovered by intersection with $A_t$ and $B$, and $R$ is
their first plane's intersection with $F_3$. This open is
nonempty: choose $\Lambda'$ avoiding $e_{14}$ and choose the plane in $B$
meeting $F'_4$ but avoiding the shared one-dimensional subspace. The pushforward for
$t\ne0$ is therefore the Richardson cycle with
upper bounds $a=(3,7,10,13)$ and lower bounds
$\bar b=(1,2,7,8)$, namely
$\sigma_{7,4,2}\sigma_{4,4}$.

Now assume $t=0$. Project $V$ onto the first six basis coordinates.
For a general image $\Lambda$, its projection to $F_6$ is two-dimensional
and meets $F_3$ in $R$, while $\Lambda\cap F'_4=f(\Lambda')$.
These exact ranks occur by choosing $\Lambda'=R+\langle v_2\rangle$
off $F_3$ and $\widetilde\Lambda=R+\langle v_2,f(v_2),u_4\rangle$ for
$u_4\in B\setminus F'_4$. Once the projection to $F_6$ and $R$ are known,
the missing $e_{14}$-coefficient of a second direction is determined
by requiring its $f$-image to lie in $f(\Lambda')$: the images of that
direction in $F_6$ and of $e_{14}$ are independent by the isomorphism
$A/F_3\to F'_4$. This recovers $\Lambda'$ and then $\widetilde\Lambda$, because
$\pi$ is injective on $\Lambda'+B$ if $e_{14}\notin \Lambda'$.
The central component maps generically with degree one, so
specialization and proper pushforward give the desired rational
equivalence class.

It remains to show that the image is not projected Richardson.
Pass to $V/\langle e_8\rangle$. In the induced basis, retain the terms of the
fourth exterior power with two factors from the first six basis vectors
and two from the image of $B$. Apply the exterior derivation induced by the
map that sends $v\in F_6$ to $f(v)$ modulo $e_8$ and kills the image of $B$.
This composite vanishes on the central image. Indeed, on the dense open
the first two factors span the projection of $\Lambda'$ to $F_6$, with
one in $R$. The other two span a two-plane in the image of $B$ that
already contains $f(\Lambda')$ modulo $e_8$.

To see that a component of this composite obstructs projected
Richardson, fix a one-dimensional subspace $R_0\subset F_3$ and a vector
$u_4\in B\setminus F'_4$, and take
$v_4,v_5\in F_6$ such that $u_5=f(v_4)$ and $u_6=f(v_5)$ are
independent modulo $\langle e_8\rangle$.
The central image contains the four test planes obtained by
adjoining
\[
 \langle u_5,u_6\rangle,\quad
 \langle v_4,u_5\rangle,\quad
 \langle v_5,u_6\rangle,\quad
 \langle v_4+v_5,u_5+u_6\rangle
\]
to $R_0+\langle u_4\rangle$. Each satisfies \eqref{eq:shared-pivot-incidence} at a full-rank
mark at $t=0$, for the corresponding choice of $\Lambda'$.
The composite above is nonzero on the crossed plane
$R_0+\langle u_4,v_4,u_6\rangle$: it detects
$R_0\wedge u_4\wedge u_5\wedge u_6$ modulo $e_8$.
A linear functional detecting this value gives an equation with
nonzero alternating mixed block after contraction. By
Lemmas~\ref{nr:skew} and~\ref{nr:equations}, the central image
is not projected Richardson.
\end{proof}

\begin{Ex}
For the class in Proposition~\ref{nr:width-nine-shared-pivot},
the partitions $(9,8,4)$ and $(9,8,3,1)$ are two of its distinct
Schubert terms. The proposition shows that this multi-term class
in $G(4,13)$ is not rigid.
\end{Ex}

\subsection{The counts and the remaining width-nine classes}

We assemble the finite counts and finish the proof of
Theorem~\ref{nr:rank-four-finite}. We then apply the same tests in
width nine and list the classes that remain unresolved.

\begin{proof}[Proof of Theorem~\ref{nr:rank-four-finite}]
If $n\leq7$, the corank is at most three, and the result follows
from the lower-rank results above. For the remaining values of $n$,
we obtain the following counts by applying the reductions and
constructions, including the width-eight mixed-incidence construction:
\[
\begin{array}{c|rrrrr}
 n & 8 & 9 & 10 & 11 & 12\\ \hline
 \text{nonzero unordered factor pairs} &900&2676&6980&16410&35505\\
 \text{one-term unordered factor pairs}&411&931&1875&3460&5965\\
 \text{distinct multiple-term classes}&174&524&1336&3022&6249\\
 \text{covered multiple-term classes}&174&524&1336&3022&6249 .
\end{array}
\]
The two supplementary width-eight classes are
$\sigma_{3,3}\sigma_{6,4,2}$ and $\sigma_{5,3}^2$.
The former uses the mixed-incidence construction
(Proposition~\ref{prop:rank-four-mixed-642-33}); the latter is an
instance of Theorem~\ref{nr:two-row-products}.
Appendix~\ref{app:rank-four-verification} describes the finite check
underlying the table and gives instructions for running the
supplementary Python files. The check finds a covered factorization
for each class in the stated range, which proves the theorem.
\end{proof}

\begin{Ex}
In $G(4,12)$, the class $\sigma_{4,2}\sigma_{7,5,3,1}$
  is non-rigid by Theorem~\ref{nr:rank-four-finite}.
  Its fixed-support reduction is $\sigma_{4,2}\sigma_{6,4,2}$
  in $G(4,11)$, which has $17$ distinct Schubert terms.
\end{Ex}

\begin{Rem}\label{nr:rank-four-width-nine}
In $G(4,13)$ the same procedure, with the moving-inner-mark
construction of Proposition~\ref{nr:moving-inner-mark} for $\sigma_{6,4,2}^2$ and the shared-pivot
construction of Proposition~\ref{nr:width-nine-shared-pivot} covers
$12{,}035$ of the $12{,}038$ distinct multiple-term classes.
Two applications of the fixed-support route are
$\sigma_{5,3}\sigma_{6,4,1,1}$ and
$\sigma_{3,3}\sigma_{7,5,3,1}$; these reduce to
$\sigma_{5,3}^2$ and $\sigma_{3,3}\sigma_{6,4,2}$ in $G(4,12)$.
The only classes not covered by these constructions are
\[
 \sigma_{3,3}\sigma_{6,4,2},\qquad
 \sigma_{3,3}\sigma_{7,5,3},\qquad
 \sigma_{4,4}\sigma_{6,4,2} .
\]
They have $33$, $27$, and $36$ Schubert terms and cycle dimensions $18$, $15$, and $16$, respectively. Each has only the indicated unordered factorization. The first of the three is the same
formal product as the width-eight mixed-incidence class, but
the expansion has eight additional terms of width nine.
This computation does not determine whether any of these three
classes is rigid.
\end{Rem}

\section{Rigidity with respect to curve neighborhoods}
\label{sec:quantum-applications}

The preceding sections suggest that most Richardson classes are not
rigid in the usual sense. It is therefore natural to ask whether their
representatives belong to a larger, geometrically defined family.
Our starting point is the theorem of Buch, Chaput, Mihalcea, and
Perrin on two-point curve neighborhoods. This theorem identifies
nonempty two-point neighborhoods of opposite Schubert varieties as
projected Richardson varieties. However, many of the constructions in
the preceding sections give representatives that are not even projected
Richardson varieties. We expect this to be the case for most Richardson
classes with more than one Schubert term. We therefore consider
neighborhoods defined by three Schubert varieties and allow the degree
to vary.

Let $X=G(k,V)$, where $V$ is a complex vector space of dimension $n$.
For integers $d\geq0$ and $r\geq3$, a genus-zero $r$-pointed stable map
of degree $d$ to $X$ is a map $f:D\to X$ from a connected nodal curve
of arithmetic genus zero, with $r$ distinct smooth marked points
$x_1,\ldots,x_r$, such that $\deg f^*\mathcal O_X(1)=d$ and the
automorphism group preserving $f$ and the marks is finite. Here
$\mathcal O_X(1)$ is the Pl\"ucker line bundle. Equivalently, every
component contracted by $f$ has at least three special points, where a
special point is a mark or a node. We write $\overline M_{0,r}(X,d)$
for the moduli space and $\operatorname{ev}_i$ for evaluation at the
$i$th mark, so $\operatorname{ev}_i([f;x_1,\ldots,x_r])=f(x_i)$.

\begin{Def}
Let $d\geq0$ be an integer and let $A_1,\ldots,A_s\subset X$ be closed
subvarieties, where $s=2$ or $3$. Their \emph{$s$-point curve neighborhood}
of degree $d$ is the reduced image
\[
 \Gamma_d(A_1,\ldots,A_s)=
 \left(
 \operatorname{ev}_{s+1}\left(
 \bigcap_{i=1}^s\operatorname{ev}_i^{-1}(A_i)
 \right)\right)_{\mathrm{red}},
\]
where the incidence conditions are imposed in $\overline M_{0,s+1}(X,d)$.
Thus $\Gamma_d(A_1,\ldots,A_s)$ is the union of the images of
degree-$d$ stable maps meeting all the $A_i$. We include maps with
reducible domains and contracted components.
\end{Def}

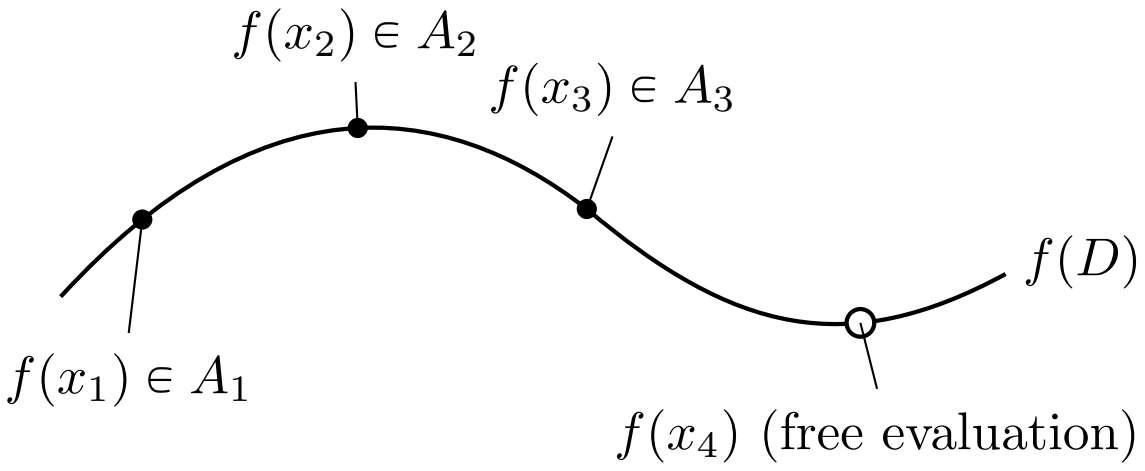
\begin{figure}[htbp]
\centering
\begin{tikzpicture}[x=1cm,y=1cm,font=\small]
  \draw[thick] (0,0) .. controls (1.3,1.42) and (2.5,1.34) ..
    coordinate[pos=.14] (mone) coordinate[pos=.53] (mtwo) (3.48,.58)
    coordinate (mthree)
    .. controls (4.45,-.24) and (5.2,-.42) ..
    coordinate[pos=.67] (mfree) (6.25,.15);
  \fill (mone) circle (1.9pt);
  \fill (mtwo) circle (1.9pt);
  \fill (mthree) circle (1.9pt);
  \draw[fill=white,thick] (mfree) circle (2.6pt);
  \draw[thin] (mone) -- (.45,-.24)
    node[below] {$f(x_1)\in A_1$};
  \draw[thin] (mtwo) -- (1.95,1.42)
    node[above] {$f(x_2)\in A_2$};
  \draw[thin] (mthree) -- (3.65,1.06)
    node[above] {$f(x_3)\in A_3$};
  \draw[thin] (mfree) -- (5.4,-.61)
    node[below] {$f(x_4)$ (free evaluation)};
  \node[anchor=west] at (6.23,.23) {$f(D)$};
\end{tikzpicture}
\caption{Three constrained evaluations and one free evaluation.
The reduced neighborhood $\Gamma_d(A_1,A_2,A_3)$ collects the
values $f(x_4)$ over all degree-$d$ stable maps satisfying the
three incidence conditions. The drawing shows one irreducible
image; reducible domains and contracted components are also allowed.}
\label{fig:three-input-neighborhood}
\end{figure}

Figure~\ref{fig:three-input-neighborhood} shows the three incidence
conditions and the free evaluation in the case $s=3$.

\begin{Thm}[Buch--Chaput--Mihalcea--Perrin, {\cite[Theorem~4.1(a)]{nrProjectedGW}}]
Let $A,B\subset X$ be Schubert varieties defined by opposite complete
flags. For every integer $d\geq0$, if $\Gamma_d(A,B)$ is nonempty, then
it is a projected Richardson variety.
\end{Thm}

\begin{Def}\label{pw:definition}
Let $\gamma$ be a cohomology class on $X$ with an integral
representative. We call $\gamma$ \emph{curve-neighborhood rigid} if
for every integral representative $Z\subset X$ of $\gamma$ there exist
an integer $d\geq0$, partitions $\lambda,\mu,\nu$ indexing Schubert
varieties in $X$, and pairwise opposite complete flags
$F_\bullet,G_\bullet,H_\bullet$ in $V$ such that
\[
 Z=\Gamma_d\bigl(\Sigma_\lambda(F_\bullet),
                 \Sigma_\mu(G_\bullet),
                 \Sigma_\nu(H_\bullet)\bigr).
\]
Here pairwise opposite means that each pair is opposite in the sense
of Definition~\ref{transverse flag}. The degree, the partitions, and
the flags may depend on $Z$.
\end{Def}

\begin{Rem}
The definition applies to every nonzero Schubert or Richardson class.
Since degree-zero stable maps are constant, their three-point
neighborhood is the reduced intersection of the three inputs.
In particular, a Schubert variety $A$ is $\Gamma_0(A,X,X)$, and a
Richardson variety $A\cap B$ is $\Gamma_0(A,B,X)$. The full
Grassmannian is a Schubert variety for any flag. To choose its flag
in the latter expression, note that the flags opposite to either
of the two given flags form nonempty open subsets of the irreducible
complete flag variety. Hence a flag opposite to both exists. For
$\Gamma_0(A,X,X)$, the two additional flags can be chosen in the
same way, one at a time.

Thus the new notion is weaker than the usual notion of Schubert or
Richardson rigidity: a class rigid in the usual sense is
curve-neighborhood rigid. The converse does not hold, as shown by
Theorem~\ref{pw:positive}. Equality in Definition~\ref{pw:definition}
is equality with the full reduced neighborhood, not merely equality
of classes or equality with one irreducible component. The flags need
only be opposite in pairs, not jointly general.
\end{Rem}

We give examples in both directions among Richardson classes with
more than one Schubert term. In $G(2,5)$, every integral representative
of $\sigma_1\sigma_2$ is a three-point curve neighborhood, even though
one of its representatives is not projected Richardson. In $G(3,7)$,
a general codimension-two Pl\"ucker linear section represents
$\sigma_1^2$ but is not a three-point neighborhood for any degree,
even without the condition on the flags.

\subsection{Preliminaries for the examples}

We recall the results needed for the examples. For nonnegative
integers $a_1,\ldots,a_s$, the rational normal scroll
$S(a_1,\ldots,a_s)$ is the image of
$\mathbb P_{\mathbb P^1}(\bigoplus_i\mathcal O(a_i))$ under the
complete linear system of its tautological quotient line bundle
(using the convention that this projective bundle parametrizes
one-dimensional quotients). Parts equal to zero can give a
vertex in the image.

\begin{Thm}[Properness of stable maps, {\cite[Theorem 1]{pwFP}}]
\label{pw:properness}
For a complex projective variety $X$ and a fixed curve class, the
coarse moduli space of stable maps is projective and has evaluation
morphisms.  Consequently the evaluation image of a closed incidence
condition is closed.  The same assertion holds relative to an
algebraic parameter space of incidence conditions.
\end{Thm}

\begin{Thm}[Varieties of minimal degree, {\cite[Introduction and Theorem 0.1]{pwEGHP}}]
\label{pw:minimal-degree}
For an integral projective variety $Y$, write $\langle Y\rangle$
for its projective linear span and $\deg Y$ for its projective degree.
Then $Y$ satisfies
$\deg Y\geq1+\operatorname{codim}(Y,\langle Y\rangle)$.
If equality holds, $Y$ is a linear space, a quadric hypersurface, a
rational normal scroll, or a cone over the Veronese surface.
In particular, an integral cubic threefold spanning $\mathbb P^5$
is a rational normal scroll, possibly singular.  Its ruling by
planes is parametrized by $\mathbb P^1$, and the associated
projective bundle maps birationally to the scroll.
\end{Thm}

\begin{Lem}[Span bounds]\label{pw:spans}
For a genus-zero stable map $f:C\to G(k,V)$ of degree $d$, write
$\langle f(C)\rangle_{\mathrm{Pl}}$ for the projective span
of its image in the Pl\"ucker embedding. Then
\[
 \dim\left(\sum_{x\in C}f(x)\right)\leq k+d,
 \qquad \dim\langle f(C)\rangle_{\mathrm{Pl}}\leq d.
\]
In particular, a degree-two image in $G(2,5)$ lies in $G(2,F_4)$ for
some $4$-space $F_4\subset V$.  If it contains three noncollinear
Pl\"ucker points, its projective span is their plane.
\end{Lem}
\begin{proof}
For an irreducible domain, write
$f^*\mathcal S^*=\bigoplus_{j=1}^k\mathcal O(a_j)$, where
$a_j\geq0$ and $\sum a_j=d$.  Restriction of linear functionals gives
a map $V^*\to H^0(f^*\mathcal S^*)$ whose kernel annihilates the
vector-space span of the image.  Its rank is at most $k+d$.
This is the usual Grassmannian span argument; see
\cite[\S2.1]{pwBKT}.  For a tree of components, add one component
at a time.  Its span meets the preceding span in the $k$-plane at
the attaching node, so it adds at most its degree to the dimension.
For the projective bound, the line bundle $f^*\mathcal O(1)$ has
nonnegative multidegree and $h^0=d+1$ on a genus-zero tree, by
induction using the normalization sequence at an end component.
The Pl\"ucker linear series is a subspace of this space of sections.
\end{proof}

\begin{Lem}[Degree-two images in a quadric]\label{pw:conics}
Let $F_4$ be a four-dimensional vector space. Let $\Lambda_1,\Lambda_2,\Lambda_3$ be three
noncollinear points of $G(2,F_4)$, and let $\Pi$ be their plane in its
Pl\"ucker projective space, with $\Pi\not\subset G(2,F_4)$.
If a degree-two stable map passes through these points, its reduced
image is the plane conic $\Pi\cap G(2,F_4)$.  This conic is reduced.
Conversely, every point of this conic occurs as the fourth evaluation
of a degree-two stable map through the three prescribed points.
\end{Lem}
\begin{proof}
Since $G(2,F_4)$ is a smooth quadric, its intersection with $\Pi$ is a
conic. It contains three noncollinear points and hence is not a double
line. By Lemma~\ref{pw:spans}, the image of the map lies in $\Pi$.
A connected image of degree at most two containing these three points
must be the whole conic.  A smooth conic is parametrized by
$\mathbb P^1$; a reduced reducible conic is the image of two
components mapped isomorphically to its two lines.  If several marks have the same smooth image point, place them
on a contracted component attached there. If any marks have image
at the node, place them on a contracted bridge with its two attaching
nodes.  These insertions give stable marked
maps without changing the degree or image.
\end{proof}

\begin{Lem}[Completing the pencil flags]\label{pw:flag-completion}
Let $V$ have dimension five and let $F^{(i)}_1\subset F^{(i)}_3\subset V$,
$i=0,1,+$, where the subscripts give the dimensions.  If, for $i\ne j$,
\[
 F^{(i)}_1\not\subset F^{(j)}_3,\qquad \dim(F^{(i)}_3\cap F^{(j)}_3)=1,
\]
then the three partial flags extend to pairwise opposite complete
flags.  Each pencil
$L_i=\{\Lambda:F^{(i)}_1\subset\Lambda\subset F^{(i)}_3\}$ is a Schubert
variety of type $(3,2)$ for the corresponding complete flag.
\end{Lem}
\begin{proof}
For each pair of partial flags, the displayed conditions say that
their specified steps intersect in the minimum dimensions.  An adapted basis therefore completes that pair oppositely.
For each $i$, the variety of complete extensions of $F^{(i)}_1\subset F^{(i)}_3$
is irreducible.  On the product of the three extension varieties,
opposition of a given pair is a nonempty open condition.  The three
such opens intersect.  The Schubert conditions for $(3,2)$ are
$F_1\subset\Lambda\subset F_3$, as asserted.
\end{proof}

\subsection{A curve-neighborhood rigid Richardson class}

We first give a Richardson class that is rigid in the new sense.
We recall its two integral representatives and realize each as a
three-point curve neighborhood, using different degrees.

\begin{Lem}[The integral cubic representatives]\label{pw:cubic-classification}
Every integral representative of
$\gamma=\sigma_1\sigma_2=\sigma_3+\sigma_{2,1}$ in $G(2,V)$,
where $\dim V=5$, is,
up to $\operatorname{GL}(V)$, one of the following two varieties:
\begin{enumerate}
\item the Segre threefold
$Z_{\mathrm{sm}}=\{L\oplus q:L\in\mathbb P(F_2),\
q\in\mathbb P(H_A)\}$, where $V=F_2\oplus H_A$ and
$\dim F_2=2$, $\dim H_A=3$;
\item the scroll $Z_{\mathrm{sing}}=F_4(0,1,2)$ defined, in a basis
$e_1,e_2,e_3,e_4,e_5$ of $V$ and homogeneous coordinates
$t=[t_0:t_1]$ on $\mathbb P^1$, by
\[
 \begin{gathered}
 F_2=\langle e_1,e_2\rangle,\qquad F_3=F_2+\langle e_3\rangle,\\
 v(t)=t_0e_1+t_1e_2,\qquad u(t)=t_0e_4+t_1e_5,\\
 Z_{\mathrm{sing}}=\bigcup_{t\in\mathbb P^1}R_t,\qquad
 R_t=\{\Lambda:\langle v(t)\rangle\subset\Lambda
                         \subset F_3+\langle u(t)\rangle\}.
 \end{gathered}
\]
\end{enumerate}
Both varieties represent $\gamma$.
\end{Lem}
\begin{proof}
The two Schubert summands have Pl\"ucker degrees $1$ and $2$,
respectively, so an integral representative $Z$ has dimension three
and degree three.  Theorem~\ref{pw:minimal-degree} bounds its span
by $\mathbb P^5$.  It cannot span $\mathbb P^3$, since it would be
that linear space.  If it spanned $\mathbb P^4$, it would be a cubic
hypersurface there.  Every Pl\"ucker quadric would then vanish on
the whole $\mathbb P^4$, forcing that linear space into $G(2,5)$,
which is impossible.  Indeed, a linear family of decomposable
bivectors corresponds either to $2$-planes with a common one-dimensional subspace or
to $2$-planes in a fixed $3$-space; its projective dimension is at
most three.  To see the dichotomy, start with two distinct members
$\langle u_1,u_2\rangle$ and $\langle u_1,u_3\rangle$.  Any member
not containing $u_1$ lies in their $3$-dimensional sum, and then no
member containing $u_1$ can leave that sum.

Thus $Z$ is a cubic scroll in $\mathbb P^5$.  A linear plane in
$G(2,5)$ is either
\[
 \{F_1\subset\Lambda\subset F_4\},\quad \dim(F_1,F_4)=(1,4),
 \qquad\text{or}\qquad G(2,F_3),\quad \dim F_3=3.
\]
The two families are closed and disjoint. Since the ruling is
parametrized by an irreducible curve, all its planes have the same type.
Let $\mathcal E$ be the rank-three subbundle of
$\bigwedge^2V\otimes\mathcal O_{\mathbb P^1}$ that spans the ruling
planes.  The projective bundle formula and birationality give
$-\deg\mathcal E=\deg Z=3$.
In the second type, $\mathcal E=\bigwedge^2\mathcal T$ for a
rank-three subbundle $\mathcal T\subset V\otimes\mathcal O$, so
$\deg\mathcal E=2\deg\mathcal T$, a contradiction.

In the first type there are subbundles $\mathcal K\subset\mathcal S$
of ranks one and four and
$\mathcal E=\mathcal K\otimes(\mathcal S/\mathcal K)$.
Set $a_0=-\deg\mathcal K$ and $b_0=-\deg\mathcal S$.
Both are nonnegative and $2a_0+b_0=3$.
If $a_0=0$, the common one-dimensional subspace is fixed and $Z$ lies in a linear
$\mathbb P^3$, already excluded.  Hence $a_0=b_0=1$.
Consequently, after coordinates on $\mathbb P^1$,
\[
 F_1(t)=\langle t_0v_1+t_1v_2\rangle,\qquad
 F_4(t)=\ker(t_0h_0+t_1h_1),
\]
where each displayed pair is independent.  The identities
$F_1(t)\subset F_4(t)$ say that $(h_i(v_{j+1}))$ is skew-symmetric.
Set $F_2=\langle v_1,v_2\rangle$ and $F_3=\ker h_0\cap\ker h_1$.
If this matrix is nonzero, then $V=F_2\oplus F_3$ and $F_4(t)=F_1(t)+F_3$,
giving the Segre model.  If it is zero, then $F_2\subset F_3$;
choosing complementary coordinates gives the second displayed
model.  Its ruling bundle has degrees $0,-1,-2$, since its
Pl\"ucker generators are
$e_1\wedge e_2$, $v(t)\wedge e_3$, and $v(t)\wedge u(t)$.
It is therefore $F_4(0,1,2)$.

The Segre model is the opposite intersection of the conditions
$\Lambda\cap F_2\ne0$ and $\Lambda\cap H_A\ne0$, of classes
$\sigma_2$ and $\sigma_1$.  For the singular model replace
$F_1(t)=\langle v(t)\rangle$ by $F_1(t)(s)=\langle v(t)+s u(t)\rangle$
and keep $F_4(t)=F_3+\langle u(t)\rangle$ fixed.
The ruling image is the Segre model for $s\ne0$ and the singular
model for $s=0$. The relative ruling projective bundle is proper over
$\mathbb A^1$, and the map on each fiber has generic degree one.
The proper pushforwards of the fiber cycles are rationally equivalent:
compactify over $\mathbb P^1$ and push the divisor of
$s/(s-1)$, as in the definition of rational equivalence
\cite[\S\S1.3--1.4]{nrFulton}.  Thus the singular model also has
class $\gamma$.
\end{proof}

\begin{Lem}[Three pencils for the smooth model]\label{pw:smooth-pencils}
The variety $Z_{\mathrm{sm}}$ of Lemma~\ref{pw:cubic-classification}
is the reduced degree-two neighborhood of three Schubert pencils
with pairwise opposite complete flags.
\end{Lem}
\begin{proof}
Use the decomposition $V=F_2\oplus H_A$ of the smooth model in
Lemma~\ref{pw:cubic-classification}. Choose a basis $v_1,v_2$ of $F_2$
and coordinates $(x,y,z)$ on $H_A$.
For $i=0,1,+$ set
\[
 \begin{array}{lll}
 F^{(0)}_1=\langle v_1\rangle,&F^{(1)}_1=\langle v_2\rangle,
   &F^{(+)}_1=\langle v_1+v_2\rangle,\\
 Q_0=(x=0),&Q_1=(y=0),&Q_+=(z=0),
 \end{array}
\]
and let $F^{(i)}_3=F^{(i)}_1\oplus Q_i$ and
$L_i=\{F^{(i)}_1\subset\Lambda\subset F^{(i)}_3\}$.
The hypotheses of Lemma~\ref{pw:flag-completion} hold.

Every degree-two map meeting the pencils has vector-space span
contained in a $4$-space $F_4\supset F_2$, by Lemma~\ref{pw:spans}.
Write $F_4=F_2\oplus H'$, where $\dim H'=2$.
Its three marked images $\Lambda_i$ have the form $F^{(i)}_1\oplus q_i$, with
$q_i\subset H'\cap Q_i$.  They cannot be collinear: a line in
the Segre surface $\mathbb P(F_2)\times\mathbb P(H')$ fixes one
factor, and distinct $F^{(i)}_1$ would force all $q_i$ to be the same,
contrary to $Q_0\cap Q_1\cap Q_+=0$.
Their plane lies in the span $\mathbb P^3$ of the smooth quadric
surface, but it is not contained in the Grassmannian. By
Lemma~\ref{pw:conics}, the image of the map is contained in the
Segre surface and hence in $Z_{\mathrm{sm}}$.

Conversely, for general nonzero constants $u,v,w$, the formula
\[
 [t_0:t_1]\longmapsto
 \bigl([t_0:t_1],
       [u t_1:v t_0:w(t_0-t_1)]\bigr)
 \in\mathbb P(B)\times\mathbb P(A')
\]
defines an embedded conic of bidegree $(1,1)$ meeting the three
pencils at $[1:0]$, $[0:1]$, and $[1:1]$.
Given a general output point, choose $u,v,w$ by dividing its three
$A'$-coordinates by $t_1,t_0,t_0-t_1$.
These conics sweep a dense open of the Segre threefold.
Theorem~\ref{pw:properness} makes the neighborhood closed, proving
the claimed equality.
\end{proof}

\begin{Lem}[Three pencils for the singular model]\label{pw:singular-pencils}
The variety $Z_{\mathrm{sing}}$ of Lemma~\ref{pw:cubic-classification}
is the reduced degree-two neighborhood of three Schubert pencils
with pairwise opposite complete flags.
\end{Lem}
\begin{proof}
Use the basis $e_1,e_2,e_3,e_4,e_5$ of the singular model in
Lemma~\ref{pw:cubic-classification} and set
\[
 \begin{aligned}
 F^{(0)}_3&=\langle e_1,e_3,e_4\rangle,&F^{(0)}_1&=\langle e_1\rangle,\\
 F^{(1)}_3&=\langle e_2,e_3,e_5\rangle,&F^{(1)}_1&=\langle e_2\rangle,\\
 F^{(+)}_3&=\langle e_1+e_2,e_3+e_2,e_4+e_5\rangle,
     &F^{(+)}_1&=\langle e_1+e_2\rangle.
 \end{aligned}
\]
Let $L_i=\{F^{(i)}_1\subset\Lambda\subset F^{(i)}_3\}$.
Since $F^{(i)}_3\cap F_2=F^{(i)}_1$ and $\dim(F^{(i)}_3\cap F^{(j)}_3)=1$ for $i\ne j$,
Lemma~\ref{pw:flag-completion} again applies.
Every anchored degree-two map lies in $G(2,F_4)$ for a $4$-space
$F_4\supset F_2$.  We treat all such spaces, including the exceptional
ones, to control the stable-map boundary.

First suppose $F_4\cap F_3=F_2$.  Then, modulo $F_2$, the space $F_4$ is the
graph of a functional $\ell:\langle e_4,e_5\rangle\to\langle e_3\rangle$;
we regard $\ell$ as scalar-valued.  Set
\[
 Q=e_1\wedge e_2,\qquad
 P_t=v(t)\wedge\bigl(u(t)+\ell(u(t))e_3\bigr).
\]
The slice $Z_{\mathrm{sing}}\cap G(2,F_4)$ is the quadric cone
parametrized by $[P_t+vQ]$ and its vertex $[Q]$.
Indeed, the coefficients of $P_t$ modulo $Q$ are three independent
quadratic coefficients in $(t_0,t_1)$; their image is a smooth
conic, and varying $v$ joins it to the vertex.
Each $L_i$ meets $G(2,F_4)$ in a single point.  These three points $\Lambda_0,\Lambda_1,\Lambda_+$ are
\[
 [P_0],\qquad [P_1],\qquad
 [P_++\ell(e_4+e_5)Q].
\]
Their projections away from $[Q]$ are independent, so their plane
avoids the vertex and cuts the cone in a smooth conic.
The same plane section is its intersection with $G(2,F_4)$.
Lemma~\ref{pw:conics} therefore identifies every anchored image
in this slice with that conic.  Its parametrization is
\begin{equation}\label{pw:singular-conic}
 [P_t+t_0t_1\ell(e_4+e_5)Q].
\end{equation}
For fixed $t$ with $t_0t_1\ne0$ and $t\ne[1:1]$, the two values
$\ell(u(t))$ and $\ell(e_4+e_5)$ vary independently.
Thus \eqref{pw:singular-conic} sweeps a dense open of $R_t$,
and these conics sweep a dense open of $Z_{\mathrm{sing}}$.

It remains to exclude extra images in spaces containing $F_3$.
Write $F_4^{(t)}=F_3+\langle u(t)\rangle$ and set $E=G(2,F_3)\subset Z_{\mathrm{sing}}$.
If $t\notin\{0,1,+\}$, the three anchors are
\[
 \Lambda_0=\langle e_1,e_3\rangle,\quad
 \Lambda_1=\langle e_2,e_3\rangle,\quad
 \Lambda_+=\langle e_1+e_2,e_3+e_2\rangle.
\]
They are noncollinear in the Pl\"ucker plane $E$; hence every
anchored degree-two image lies in $E$ by Lemma~\ref{pw:spans}.
If $t=i\in\{0,1,+\}$, the other two anchors remain $\Lambda_j,\Lambda_k$,
while the $i$th moves along $L_i$.  At $\Lambda_i$ the preceding argument
applies.  For an anchor $\Lambda'\in L_i\setminus E$, its plane with
$\Lambda_j,\Lambda_k$ cuts $G(2,F_4^{(i)})$ in two lines: the line
$\overline{\Lambda_j\Lambda_k}\subset E$ and the line $\overline{\Lambda'\Lambda''}$, where
\[
 \Lambda''=\overline{\Lambda_j\Lambda_k}\cap
       \{\Lambda\in G(2,F_3):F^{(i)}_1\subset\Lambda\}.
\]
The latter two projective lines in $E$ are distinct since neither
$\Lambda_j$ nor $\Lambda_k$ contains $F^{(i)}_1$.
Moreover, a line joining $\Lambda'$ to an $E$-point lies in the
Grassmannian exactly when that point contains $F^{(i)}_1$, because
$\Lambda'\cap F_3=F^{(i)}_1$.  Hence the plane is not contained in the
Grassmannian and its residual conic line is precisely
$\overline{\Lambda'\Lambda''}\subset R_i$.
Lemma~\ref{pw:conics} now shows that every image also in these
exceptional slices stays in $E\cup R_i\subset Z_{\mathrm{sing}}$.
This proves containment for all stable maps, not just smooth conics.
The conics constructed above sweep a dense open subset of the scroll.
Since the neighborhood is closed by Theorem~\ref{pw:properness},
we obtain equality of the reduced subvarieties.
\end{proof}

\begin{Thm}[A non-Schubert rigid class]\label{pw:positive}
The Richardson class
$\sigma_1\sigma_2=\sigma_3+\sigma_{2,1}$ on $G(2,5)$ is
curve-neighborhood rigid. In fact one may take $d=2$ and take all
three Schubert inputs to have type $(3,2)$.
\end{Thm}
\begin{proof}
Apply Lemma~\ref{pw:cubic-classification} and then
Lemmas~\ref{pw:smooth-pencils} and \ref{pw:singular-pencils}.
The constructions commute with ambient changes of basis.
\end{proof}

\begin{Prop}
The singular representative $Z_{\mathrm{sing}}$ of
Lemma~\ref{pw:cubic-classification} is not
preserved by any ambient maximal torus.  In particular it is not a projected Richardson variety.
\end{Prop}
\begin{proof}
Let $e_1^*,e_2^*,e_3^*,e_4^*,e_5^*$ be dual to the basis of $V$
used to define $Z_{\mathrm{sing}}$ in Lemma~\ref{pw:cubic-classification}.
The space of linear Pl\"ucker equations of $Z_{\mathrm{sing}}$ is
\[
 \left\langle
 e_3^*\wedge e_4^*,\ e_3^*\wedge e_5^*,\ e_4^*\wedge e_5^*,\
 e_1^*\wedge e_5^*-e_2^*\wedge e_4^*
 \right\rangle.
\]
In the square of a form in this space, the coefficient of
$e_1^*\wedge e_2^*\wedge e_4^*\wedge e_5^*$ is a nonzero scalar
multiple of the square of its last coefficient.  Every decomposable
form therefore has last coefficient zero.  Thus the equation space
is not spanned by decomposable forms.  For an ambient maximal torus,
the weight spaces of $\bigwedge^2 V^*$ are distinct coordinate
wedges; any invariant subspace is spanned by these decomposable
weight vectors.  This contradiction excludes such a torus.
A Richardson variety in the full flag variety is invariant under
the common maximal torus of its two opposite flags. The projection
to the Grassmannian is equivariant, so its image is invariant under
the same maximal torus.
\end{proof}

\subsection{A Richardson class that is not curve-neighborhood rigid}

Our second example shows that allowing arbitrary degree does not
make every class curve-neighborhood rigid. We first bound the
degrees that need to be considered, and then compare the dimension
of the family of linear sections with that of the neighborhoods.

\begin{Thm}[Bertini and Kodaira vanishing]
\label{pw:bertini-kodaira}
A general hyperplane section of a smooth integral complex projective
variety of dimension at least two is smooth and integral.
If $L$ is an ample line bundle on a smooth complex projective
variety $Y$, then $H^i(Y,K_Y\otimes L)=0$ for $i>0$, where $K_Y$
is the canonical line bundle of $Y$.
See \cite[Chapter III]{pwHartshorne} for Bertini and
\cite{pwKodaira} for the vanishing theorem.
\end{Thm}

\begin{Thm}[Chevalley, {\cite[Tag 054K]{nrStacks}}]
\label{pw:chevalley}
The image of a constructible subset under a morphism of complex
algebraic varieties is constructible.
\end{Thm}

\begin{Lem}[Recovering a linear section]\label{pw:sections}
Let $X=G(3,7)$ and $E=H^0(X,\mathcal O_X(1))$, the
$35$-dimensional vector space of linear Pl\"ucker equations on the
ambient projective space. For a pencil $\Lambda\in G(2,E)$, let $Z_{\Lambda}$ be
the common zero scheme of its sections on $X$. There is a nonempty
open set $\mathcal B\subset G(2,E)$ of dimension $66$ on which
$Z_{\Lambda}$ is smooth and integral of codimension two.
Each such $Z_{\Lambda}$ has class $\sigma_1^2$ and determines $\Lambda$ uniquely.
\end{Lem}
\begin{proof}
Here $h^0(X,\mathcal O_X(1))=\binom73=35$ and $\dim X=12$.
Theorem~\ref{pw:bertini-kodaira} gives the required nonempty open
set of pencils.  A section there is a complete intersection of
two hyperplanes, and therefore has class $\sigma_1^2$.
Twisting its Koszul resolution by $\mathcal O_X(1)$ gives
\[
 0\longrightarrow\mathcal O_X(-1)
 \longrightarrow \Lambda\otimes\mathcal O_X
 \longrightarrow\mathcal I_{Z_{\Lambda}/X}(1)\longrightarrow0.
\]
The tangent bundle formula gives $K_X=\mathcal O_X(-7)$.
Thus $\mathcal O_X(-1)=K_X\otimes\mathcal O_X(6)$ has vanishing
$H^1$ by Theorem~\ref{pw:bertini-kodaira}; also $H^0(\mathcal O_X(-1))=0$.
It follows that
$H^0(\mathcal I_{Z_{\Lambda}/X}(1))=\Lambda$, recovering the pencil.
Finally $\dim G(2,35)=2(35-2)=66$.
\end{proof}

\begin{Lem}[Large degrees]\label{pw:large-degree}
Let $X=G(k,n)$ with $0<k<n$, and set $h=\min\{k,n-k\}$. For any three
nonempty closed subvarieties $A_1,A_2,A_3\subset X$,
\[
 \Gamma_d(A_1,A_2,A_3)=X\qquad\text{for }d\geq 3h.
\]
\end{Lem}
\begin{proof}
Any two $k$-planes can be joined by a chain of at most $h$
Grassmannian lines: extend a basis of their intersection to bases
of the two planes and replace the remaining basis vectors one at a time.
Fix an arbitrary output $\Lambda\in X$ and points $U_i\in A_i$ for
$i=1,2,3$. Join $\Lambda$ to each $U_i$ by such a chain. Mapping a
central contracted component to $\Lambda$ and attaching the chains
gives a genus-zero map of total degree $e\leq3h$ through the four
points. The fourth mark is on the central component; if $U_i=\Lambda$,
place the $i$th mark there as well. The central component has four
special points, counting the attaching nodes. If $d>e$, attach another
component at an unmarked smooth point and map it with degree $d-e$
to a Grassmannian line through the image of the attaching point.
The incidence conditions and the fourth evaluation are unchanged.
Thus every $\Lambda$ belongs to $\Gamma_d(A_1,A_2,A_3)$.
\end{proof}

\begin{Lem}[The dimension of the equality locus]\label{pw:parameter-bound}
Fix $d$ and three Schubert types on $G(3,7)$.
Use the pencils $\Lambda\in\mathcal B$ and their linear sections $Z_{\Lambda}$
from Lemma~\ref{pw:sections}. The pencils for which $Z_{\Lambda}$ equals the reduced
neighborhood of inputs of these types, with arbitrary complete
flags, form a constructible subset of dimension at most $63$.
\end{Lem}
\begin{proof}
Set $X=G(3,V)$ for $V=\mathbb C^7$. Let
$\mathcal F=\operatorname{Fl}(V)^3$ be the parameter space of three
complete flags, of dimension $3\cdot21=63$.
In $\mathcal F\times\overline M_{0,4}(X,d)$ impose the three
universal Schubert incidence conditions.  This is a closed
subscheme proper over $\mathcal F$.
By Theorem~\ref{pw:properness}, its image under
$(\operatorname{pr}_{\mathcal F},\operatorname{ev}_4)$ is a closed
subset $\mathcal Y\subset\mathcal F\times X$, whose fiber supports
are exactly the required neighborhoods.

Pull $\mathcal Y$ and the universal linear section back to
$\mathcal F\times\mathcal B\times X$.
Their set-theoretic symmetric difference is constructible.
By Theorem~\ref{pw:chevalley}, its projection to
$\mathcal F\times\mathcal B$ is constructible; its complement
$\mathcal R$ is precisely the equality relation between the two
reduced fiber supports.
For a fixed flag triple there is at most one point $\Lambda$ in this
relation, by Lemma~\ref{pw:sections}.
Decomposing $\mathcal R$ into finitely many locally closed strata
and applying the fiber-dimension theorem gives
$\dim\mathcal R\leq\dim\mathcal F=63$.
The image of $\mathcal R$ in $\mathcal B$ is therefore
constructible by Theorem~\ref{pw:chevalley} and has dimension at
most $63$.
\end{proof}

\begin{Thm}[A non-Schubert non-rigid class]\label{pw:negative}
Set $X=G(3,7)$. A general smooth codimension-two Pl\"ucker
linear section $Z\subset X$ represents the Richardson class
\[
 \sigma_1^2=\sigma_2+\sigma_{1,1},
\]
but is not $\Gamma_d(A_1,A_2,A_3)$ for any $d\geq0$ and any
three Schubert varieties, even with arbitrary defining flags.
In particular this class is not curve-neighborhood rigid.
\end{Thm}
\begin{proof}
There are finitely many triples of Schubert types.
Lemma~\ref{pw:large-degree} excludes all $d\geq9$, since $Z$ is a
proper subvariety.  For each remaining degree $0\leq d\leq8$ and
each triple of types, Lemma~\ref{pw:parameter-bound} gives an
exceptional subset of dimension at most $63$ in the
$66$-dimensional irreducible variety $\mathcal B$ of pencils
from Lemma~\ref{pw:sections}.
The union of the closures of these finitely many subsets is proper.
Every section parametrized by its nonempty open complement has the
asserted property.  The class identity follows from Pieri's rule.
\end{proof}

\appendix
\section{Verification of the rank-four cases}\label{app:rank-four-verification}

We describe the finite check used in Theorem~\ref{nr:rank-four-finite}
and in Remark~\ref{nr:rank-four-width-nine}. Set $m=n-4$, and let
$\mathcal P_m$ be the set of partitions in the $4\times m$ rectangle.
For each unordered pair $\{\lambda,\mu\}$ from $\mathcal P_m$, allowing
$\lambda=\mu$, write
\[
  C_m(\lambda,\mu)=(c_{\lambda,\mu}^{\nu})_{\nu\in\mathcal P_m}
\]
for its Schubert coefficient vector. In the program, only the nonzero
entries and their indices are stored. In particular, two vectors
with the same support but different coefficients are kept separate.

\begin{enumerate}
\item \textit{Enumerate the classes.}
Omit pairs for which $\lambda_i+\mu_{5-i}>m$ for some
$1\leq i\leq4$. For every remaining pair, compute $C_m(\lambda,\mu)$
by the Littlewood--Richardson rule. For a candidate output partition
$\nu$ of size $|\lambda|+|\mu|$ containing $\lambda$, fill the boxes
of $\nu/\lambda$ from right to left in each row, starting at the top.
Keep a partial filling only if it respects the row and column
inequalities, the available content $\mu$, and the lattice-word
condition on the prefix. Each complete filling contributes one
to $c_{\lambda,\mu}^{\nu}$. Discard vectors with fewer than two
nonzero entries, and group the remaining pairs by equality of vectors.

\item \textit{Test each group.}
Test the factorizations in the group using the criteria in
Subsection~\ref{nr:rank-four-screen}, checking both orders of the factors
when the criterion is asymmetric. The program also tests the smaller
products obtained by restriction to a fixed support, quotient by a
fixed one-dimensional subspace, and duality. In these three reductions,
it checks equality of the full coefficient vectors under the
corresponding change of Schubert indices. The separately constructed
width-eight and width-nine products are included as exact tests
at their respective widths.

\item \textit{Record the outcome.}
Count a vector as covered as soon as one of its factorizations passes a
test. Otherwise, record the vector and all its unordered
factorizations. One successful factorization suffices because the
resulting non-Richardson representative represents the class of
the entire group.
\end{enumerate}

The output gives full coverage for $4\leq m\leq8$ and the three
remaining classes in Remark~\ref{nr:rank-four-width-nine} for $m=9$.
For reproducibility, the supplementary files
\texttt{finite\_rank\_four.py} and \texttt{finite\_rank\_four\_final.py}
contain the coefficient and reduction routines and the final check,
respectively. Save both files in the same directory and run
\begin{verbatim}
python3 finite_rank_four_final.py 4 5 6 7 8 9
\end{verbatim}
The arguments are the widths, not the ambient dimensions. The scripts
require Python 3.8 or later and use only the standard library. They
check the enumeration and the numerical hypotheses of the constructions;
the geometric implications are proved in the cited results.

\section*{Declaration of AI use}

The core ideas and proof strategies of this paper grew out of the
authors' series of works on Schubert rigidity and were developed
further here in the setting of Richardson varieties. In preparing
this article, the authors used ChatGPT to explore examples and
possible constructions, to check and refine arguments, and to develop
and test the computations in the rank-four cases. ChatGPT also
assisted with drafting, revising, and proofreading parts of the
manuscript. The authors take full responsibility for the mathematical
results and the final text.

\end{document}